\documentclass[11pt,reqno]{amsart}
\usepackage[T1]{fontenc}
\usepackage{lmodern}
\usepackage{amsmath,amssymb,amsthm,mathtools,mathrsfs}
\usepackage[expansion=false]{microtype}
\usepackage{enumitem}
\usepackage{booktabs,array,longtable}
\usepackage{needspace}
\usepackage[margin=1.12in]{geometry}
\usepackage{xcolor}
\usepackage[colorlinks=true,linkcolor=blue!50!black,
citecolor=green!38!black,urlcolor=blue!55!black]{hyperref}
\hypersetup{pdftitle={Hilbert Modularity of Finite-Field Hypergeometric Functions with Odd Denominators},pdfauthor={Mohit Tripathi}}
\allowdisplaybreaks[2]
\numberwithin{equation}{section}
\newtheorem{theorem}{Theorem}[section]
\newtheorem{proposition}[theorem]{Proposition}
\newtheorem{lemma}[theorem]{Lemma}
\newtheorem{corollary}[theorem]{Corollary}
\newtheorem{introtheorem}{Theorem}

\newtheorem*{introcor}{Corollary}

\theoremstyle{definition}
\newtheorem{definition}[theorem]{Definition}
\newtheorem{example}[theorem]{Example}
\theoremstyle{remark}
\newtheorem{remark}[theorem]{Remark}
\newcommand{\Q}{\mathbf Q}
\newcommand{\Z}{\mathbf Z}
\newcommand{\F}{\mathbf F}
\newcommand{\Gal}{\operatorname{Gal}}

\newcommand{\eps}{\varepsilon}
\newcommand{\OK}{\mathcal O}
\newcommand{\ssr}{\mathrm{ss}}
\newcommand{\eff}{\mathrm{eff}}
\newcommand{\Frob}{\operatorname{Frob}}

\title[Hilbert modularity of finite-field hypergeometric functions]{Hilbert Modularity of Finite-Field Hypergeometric Functions with Odd Denominators}
\author{Mohit Tripathi}
\address{Department of Mathematics and Statistics, Texas Tech University, Lubbock, TX 79409, USA}
\email{mohit.tripathi@ttu.edu}
\email{mohittripathi411@gmail.com}
\date{1 November 2026}
\begin{document}

\begin{abstract}
Let $N\ge3$ be odd and $(m,N)=1$. We study Hilbert modularity of the rank-two hypergeometric motive attached to $HD_{N,m}=(\{m/N,1-m/N\};\{1,1\})$ over $\Q(\zeta_N)^+$. An integral Euler-sum congruence compares residual representations whose denominators differ by a complete prime-power factor. Combining this congruence with residual monodromy, quadratic descent and modularity lifting, we establish a block-lowering criterion for automorphy. We describe the exact edgewise residual failure loci by finite invariant-line covers of the lowered family. In particular, if $3\parallel N$ or $5\parallel N$, Hilbert modularity holds outside a thin set of rational parameters, which may be taken to be the intersection of the failure sets of all paths to these terminal levels. For $N=3\ell^a$ with $\ell>37$ prime, we prove modularity at every nonsingular rational parameter except three explicitly determined CM parameters. The prime-power terminal theorems of Paper~II further give infinitely many automorphic rational specializations for every odd denominator. For automorphic specializations we obtain exact finite-field hypergeometric identities in terms of Hilbert Hecke eigenvalues.
\end{abstract}
\maketitle
\section{Introduction and statement of the main results}\label{sec:paperintro}
The relation between finite-field hypergeometric functions and modular forms is closely connected with the automorphy of their associated Galois representations. We consider a symmetric rank-two family and ask how automorphy at a smaller denominator can be used to establish automorphy at a larger one. The central difficulty is to obtain an arithmetic residual comparison that is compatible with specialization and with the irreducibility hypotheses of modularity lifting.

Let $N\ge3$ be odd, let $(m,N)=1$, and set
\[
 HD_{N,m}=(\{m/N,1-m/N\};\{1,1\}),\qquad F_N=\Q(\zeta_N),\qquad K_N=F_N^+.
\]
For $\xi\in U(\Q)=\Q\setminus\{0,1\}$, write $\rho^{\eff}_{N,m,\xi,\lambda}$ for the effective cohomological compatible system, with the normalization of Definition~\ref{def:effective-normalization}. The motivic realization and Frobenius formula are those of Golfieri Madriaga--Pacetti--Rodriguez Villegas (GPRV) \cite{GPRV}.

Write $N=\prod_{i=1}^t p_i^{a_i}$ and choose a terminal complete block $p^a\parallel N$. Removing the other blocks in an arbitrary order gives a path $\mathcal P$ with denominators $N=N_0,N_1,\ldots,N_{t-1}=p^a$. At an edge $N_{j-1}=\ell_j^{b_j}N_j$, the numerator is transported by $\ell_j^{b_j}m_j\equiv m_{j-1}\pmod{N_j}$. Write $D_j=HD_{N_j,m_j}$ and fix common coefficient primes $\mathfrak L_j\mid\ell_j$ as in Section~\ref{sec:congruences}.

\begin{introtheorem}[Block lowering]\label{thm:intro-pointwise}
At a complete-block edge $N=\ell^aN'$ with $N'>1$ and $(\ell,N')=1$, choose $m'$ with $\ell^am'\equiv m\pmod{N'}$. With compatible character embeddings, at a common coefficient prime $\mathfrak L\mid\ell$ the normalized integral Euler sums for the two data are congruent modulo $\mathfrak L$, for $N\mid q-1$ and $t\in\F_q\setminus\{0,1\}$. For every $\xi\in U(\Q)$ the residual semisimplifications agree over $G_{F_N}$. If their common restriction is absolutely irreducible, the comparison over $G_{K_N}$ holds up to a quadratic character (possibly trivial).

For a fixed path $\mathcal P$ and $\xi\in U(\Q)$, suppose the terminal system $D_{t-1}(\xi)$ is Hilbert automorphic up to finite-order twist. If at every edge
\[
 \bar\rho^{\eff}_{D_{j-1},\xi,\mathfrak L_j}|_{G_{K_{N_{j-1}}(\zeta_{\ell_j})}}
 \quad\text{is absolutely irreducible},
\]
then $HD_{N,m}(\xi)$ is Hilbert automorphic over $K_N$, up to finite-order twist.
\end{introtheorem}
\noindent See Proposition~\ref{prop:Euler-direct-congruence}, Lemma~\ref{lem:edgebookkeeping}, and Theorem~\ref{thm:generalden}.

A subset of $\Q$ is thin if it is contained in a finite union of rational points of proper closed subsets and images $\varphi(Y(\Q))$ of dominant generically finite $\Q$-morphisms $\varphi:Y\to\mathbf A^1_{\Q}$ of degree at least two with $Y$ integral over $\Q$ \cite[Definition~3.1.1]{SerreTopics}.

\begin{introtheorem}[Exceptional sets]\label{thm:intro-generic}
For each fixed path and fixed coefficient primes, the exact locus $\mathcal T_j^{\mathrm{red}}$ in $U(\Q)$ where the residual condition in Theorem~\ref{thm:intro-pointwise} fails is thin. It is detected by finitely many invariant-line covers constructed from the lowered integral family. Thus
\[
 \mathcal T_{N,m,\mathcal P}=\bigcup_j\mathcal T_j^{\mathrm{red}}
\]
is thin, and outside it automorphy of the terminal system implies automorphy of $HD_{N,m}(\xi)$. No integral source-side specialization hypothesis is required.
\end{introtheorem}
\noindent See Theorem~\ref{thm:target-side-specialization}, Proposition~\ref{prop:rationalHilbert}, and Corollary~\ref{thm:generalgeneric}.

\begin{introtheorem}[Generic Hilbert modularity]\label{cor:intro-unconditional}
Suppose $3\parallel N$ or $5\parallel N$. Then $HD_{N,m}(\xi)$ is Hilbert automorphic over $K_N$ outside a thin subset of $U(\Q)$. More precisely, let $\mathscr P_{3,5}(N)$ be the collection of paths to $3$ or $5$, with fixed coefficient primes. For a path $\mathcal P$ let $B_{\mathcal P}$ be empty at terminal level $3$, and at level $5$ let it be the exact failure locus of auxiliary-characteristic-three cyclotomic absolute irreducibility for the terminal numerator. Then automorphy holds outside
\[
 \mathcal T^{\mathrm{all}}_{N,m}=
 \bigcap_{\mathcal P\in\mathscr P_{3,5}(N)}
 (\mathcal T_{N,m,\mathcal P}\cup B_{\mathcal P}).
\]
This intersection is thin. Neither companion prime-power theorem nor a deep-cusp condition is required.
\end{introtheorem}
\noindent See Corollary~\ref{cor:all-path-intersection}.

\begin{introtheorem}[Pointwise Hilbert modularity]\label{thm:intro-large-image}
Let $N=3\ell^a$, where $\ell>37$ is prime and $a\ge1$. The system $HD_{N,m}(\xi)$ is Hilbert automorphic over $K_N$ for every
\[
 \xi\in\Q\setminus\{0,1,-1/8,1/2,9/8\}.
\]
\end{introtheorem}
\noindent See Corollary~\ref{cor:large-image-3ell}.

\begin{introtheorem}[Finite-field trace identities]\label{thm:intro-hecke}
Suppose $HD_{N,m}(\xi)$ is Hilbert automorphic up to finite-order twist, and choose a parallel-weight-two cuspidal representation $\Pi$ absorbing this twist. Let $\mathfrak P$ of $F_N$ lie above $\mathfrak q$ of $K_N$, with $f=f(\mathfrak P/\mathfrak q)\in\{1,2\}$. At the good primes satisfying the hypotheses of Theorem~\ref{thm:finitefield-hilbert-hecke}, the normalized finite-field hypergeometric value satisfies
\[
 \mathcal F_{\mathfrak P}(HD_{N,m};\xi)=
 \begin{cases}a_{\mathfrak q}(\Pi),&f=1,\\
 a_{\mathfrak q}(\Pi)^2-2\delta_{\mathfrak q}(\Pi),&f=2,
 \end{cases}
\]
where $X^2-a_{\mathfrak q}(\Pi)X+\delta_{\mathfrak q}(\Pi)$ is the cohomological Hecke polynomial.
\end{introtheorem}
\noindent See Theorem~\ref{thm:finitefield-hilbert-hecke}, which also gives the comparison relative to an independently chosen automorphic representation.

\begin{introcor}
Assuming the prime-power terminal automorphy theorem of Paper~II \cite[Theorem~1.1]{TripathiPrimePower}, for every odd denominator $N\ge3$ and every primitive numerator $m$ there are infinitely many $\xi\in U(\Q)$ for which $HD_{N,m}(\xi)$ is Hilbert automorphic over $K_N$.
\end{introcor}
\noindent See Corollaries~\ref{cor:deepcusp-all-odd} and~\ref{cor:infinite-all-odd}.

 At level $15$ we prove modularity of $HD_{15,1}(2)$ by using split multiplicative inertia at $2$ and an exact Frobenius calculation at $181$; see Corollary~\ref{cor:n15xi2-automorphy}.

The proofs proceed by comparing integral Euler character sums term by term. At a complete-block edge, $\ell\mid q-1$, so one cannot simply divide a congruence of Gauss factors by $q-1$. The integral expression avoids this difficulty. On the lowered side the deck group has order prime to $\ell$, and its character projector defines an integral lisse family. Residual monodromy and Hilbert irreducibility then give the thin-set assertions, with the exact failure loci described by invariant-line covers. Quadratic descent, cyclic base change and Allen--Khare--Thorne lifting propagate automorphy from the terminal system. Total oddness follows from the real Betti realization (Theorem~\ref{thm:uniformodd}).

\subsection{Relation to previous work}
Katz's construction of hypergeometric sheaves and rigidity \cite[Chapter~8]{KatzESDE}\cite{KatzRigid} provide the geometric setting for these comparisons.
	The relation between hypergeometric functions and modular forms
	has both explicit and structural aspects. McCarthy's finite-field
	definition fixes the character-sum normalization used
	here~\cite{McCarthyFF}. His $p$-adic gamma-function trace formula
	for elliptic curves~\cite{McCarthyTrace} and the point-counting
	summation identities of Barman--Saikia--McCarthy
	\cite{BarmanSaikiaMcCarthy} illustrate how arithmetic information
	can be extracted from special values. Fuselier--McCarthy obtain
	identities and a supercongruence involving a weight-four
	form~\cite{FuselierMcCarthy}, while McCarthy--Papanikolas relate
	a finite-field hypergeometric value to eigenvalues of a degree-two
	Siegel eigenform~\cite{McCarthyPapanikolas}. The survey of
	Dawsey--McCarthy gives further context~\cite{DawseyMcCarthy}.
	
	Explicit construction of the automorphic target is a further
	achievement. Allen--Grove--Long--Tu develop a method using
	elliptic functions, formal groups, and supercongruences for
	certain length-three and length-four data~\cite{AGLT1}; their
	second paper applies well-poised identities to cyclotomic
	representations and automorphic extensions~\cite{AGLT2}.
	Grove--Long--Rosen--Tu broaden this framework and explicitly
	construct forms associated with nine rigid Calabi--Yau
	threefolds~\cite{AGLT3}. Maity--Barman obtain additional
	weight-two and weight-four coefficient identities from
	eta-quotient constructions and finite-field period
	functions~\cite{MaityBarman}.

Darmon's hypergeometric abelian schemes and conditional modularity theorem \cite{DarmonFibres,DarmonRigid} provide an earlier framework. The general congruence theorem of GPRV \cite[Theorem~11.3]{GPRV} motivates the comparison; the integral Euler-sum proof below treats the symmetric complete-block case directly. Paper~I \cite{TripathiPrime} gives a prime-level deep-cusp theorem, and Paper~II extends it to odd prime powers. The conditional Darmon--GPRV arithmetic comparison is treated separately in Proposition~\ref{prop:RMgeneral}; it is not needed for the block-lowering argument.

The exceptional sets here describe failure of prescribed residual conditions, not nonautomorphy. Their rational points are not determined in general, and no assertion of strict containment, finiteness or emptiness of the all-path intersection is made. The trace identity does not identify the conductor or a particular Hilbert newform. All citations to GPRV refer to the version specified in Section~\ref{sec:hgm}.

Section~\ref{sec:hgm} fixes notation and normalization. Sections~\ref{sec:congruences} and~\ref{sec:geometry} establish the residual comparison and specialization theorems; Section~\ref{sec:generalden} gives the lifting argument. Section~\ref{sec:three} supplies the terminal systems, Section~\ref{sec:consequences} proves the modularity consequences, and Sections~\ref{app:traces} and~\ref{sec:applications} give the trace identities and examples. The appendices contain the geometric oddness proof, arithmetic comparison, exact computations and details of the external inputs.
	\section{Preliminaries and compatible systems}\label{sec:hgm}
	
	\subsection{Notation and the symmetric datum}
	
	\paragraph{Notation inherited from Paper~I.}
	We use the notation of \cite{TripathiPrime}.  The denominator is $N$;
	prime powers are written $N=p^a$ with $a\ge1$.  The letter $\ell$
	denotes a rational coefficient or lowering prime, and $\lambda\mid\ell$
	is a place of a coefficient field $E$.  The variable of the family is
	$t$, and a nonsingular rational specialization is
	$\xi=A/B\in\Q\setminus\{0,1\}$ in lowest terms.  We write
	$F_N=\Q(\zeta_N)$, $K_N=F_N^+$, and
	$\rho^{\eff}_{N,m,\xi,\lambda}$ for the effective cohomological system.
	For a prime $\mathfrak P$ of $F_N$ above $\mathfrak q$ of $K_N$,
	$f=f(\mathfrak P/\mathfrak q)\in\{1,2\}$ is the residue degree.
	The finite-field value is denoted $\mathcal F_{\mathfrak P}$, in
	McCarthy's normalization, and the cohomological Hecke polynomial is
	$X^2-a_{\mathfrak q}(\Pi)X+\delta_{\mathfrak q}(\Pi)$.
	The symbols $H_q$ and $H_q^{\mathrm{BCM}}$, when used to reproduce
	source formulas, denote the corresponding normalized sums; their
	agreement with $\mathcal F_{\mathfrak P}$ is stated explicitly.
	When a Galois comparison character is paired with a Hecke character,
	we use $\nu$ and $\eta$, respectively, with geometric
	reciprocity as in Paper~I. We use the same Hecke constant term
	$\delta_{\mathfrak q}(\Pi)$ as in Papers~I and~II. For a quadratic
	extension $F/K$, $\delta_{F/K}:G_K\to\{\pm1\}$ is its
	characteristic-zero character and $\bar\delta_{F/K}$ its reduction
	in odd characteristic. At a prime-power vertex these are the
	$\delta_N$ and $\bar\delta_N$ of Paper~II. Additional local indices
	and distinct geometric factors are defined where they occur.

	Let $N\ge3$ be odd and choose $m$ with $1\le m<N$ and $(m,N)=1$; put $a_{\mathrm{HG}}=m/N$.  Write $F_N=\Q(\zeta_N)$ and $K_N=F_N^+$. For a number field $F$, let $G_F=\Gal(\overline F/F)$. For a coefficient prime $\lambda$, we write $\bar\rho_\lambda$ for the semisimplified residual representation of a $G_F$-stable lattice, unless a non-semisimple reduction is explicitly indicated.  The classical hypergeometric series
	\[
	{}_2F_1(a_{\mathrm{HG}},1-a_{\mathrm{HG}};1;t)
	=\sum_{j\ge0}\frac{(a_{\mathrm{HG}})_j(1-a_{\mathrm{HG}})_j}{(j!)^2}t^j
	\]
	converges for $|t|<1$. We use its analytic continuations along paths in
	$\mathbf P^1(\mathbf C)\setminus\{0,1,\infty\}$.
	Each branch satisfies
	\begin{equation}\label{eq:hgde}
		t(1-t)y''+(1-2t)y'-a_{\mathrm{HG}}(1-a_{\mathrm{HG}})y=0.
	\end{equation}
	Its local exponents at $0,1,\infty$ are respectively
	\[
	(0,0),\qquad(0,0),\qquad(a_{\mathrm{HG}},1-a_{\mathrm{HG}}).
	\]
	Thus the local monodromies at $0$ and $1$ are nontrivial unipotents and the semisimple local monodromy at infinity has eigenvalues $\zeta_N^m,\zeta_N^{-m}$.  The trace field is
	\[
	K_N:=\Q(\zeta_N)^+.
	\]
	Equation~\eqref{eq:hgde} is invariant under $t\mapsto1-t$.
	
	\paragraph{Standing hypotheses.} Unless otherwise specified, $N\ge3$ is odd, $1\le m<N$, $(m,N)=1$, and $\xi\in U(\Q)$. At a lowering edge the residual characteristic is odd and the lowered denominator is prime to it and greater than one. All coefficient primes are fixed as specified for the comparison in question.

\subsection{Galois realizations, conventions, and external inputs}
	In formulas reproducing GPRV's rational parameter tuple,
	$a_{\mathrm{HG}}$ denotes their parameter $a$; this local qualification
	distinguishes it from the integer exponent in $N=p^a$.
	For the parameters
	\[
	(a_{\mathrm{HG}},b)=\left(\frac mN,1-\frac mN\right),\qquad(c,d)=(1,1),
	\]
	the datum is generic.  Moreover GPRV's condition $(\mathbf{Irr})$ holds: the three differences $d-b$, $b-c$, and $a_{\mathrm{HG}}-d$ all have denominator $N$.  The stabilizer $H$ of the two parameter multisets contains $-1$, and its fixed field is $K_N$ for the symmetric datum.
	
	All references to GPRV in this paper are to arXiv:2603.17978v1 (18 March 2026).  We record below the mathematical content of each input used in the argument, rather than relying only on theorem numbering.  If a later version changes the numbering or formulation, the citations below are to be read as referring to the corresponding statements in the pinned v1.
	
	\begin{definition}[Cohomological normalization and Tate-module conventions]\label{def:effective-normalization}
		For the symmetric datum
		\[
		HD_{N,m}=\left(\left\{\frac mN,1-\frac mN\right\};\{1,1\}\right),
		\]
		let $\rho^{\eff}_{N,m,\xi,\lambda}$ denote the effective GPRV realization of $\mathcal H((m/N,1-m/N),(1,1)\mid\xi)$.  For this datum the Hodge calculation in \cite[\S10.1]{GPRV} gives labelled Hodge--Tate weights $\{0,1\}$ at every embedding, so no further Tate twist is made.
		
		We fix the cohomological convention used by Allen--Khare--Thorne: $\Frob_{\mathfrak q}$ is geometric Frobenius and $\eps_\lambda$ is the cyclotomic character.  For an abelian variety $A/K$ and a rational prime $\ell$, we use
		the notation of Paper~I:
		\[
		V_\ell(A):=T_\ell(A)\otimes_{\Z_\ell}\Q_\ell,
		\qquad
		W_\ell(A):=H^1_{\mathrm{\acute et}}(A_{\overline K},\Q_\ell)
		\simeq V_\ell(A)^\vee.
		\]
		For a coefficient field $E$ and $\lambda\mid\ell$, put
		\[
		V_{A,\lambda}:=V_\ell(A)\otimes_{\Q_\ell}E_\lambda,
		\qquad
		W_{A,\lambda}:=W_\ell(A)\otimes_{\Q_\ell}E_\lambda.
		\]
		An $m$-labelled rank-two RM factor is selected after this scalar
		extension; it is distinguished from the full $2\dim A$-dimensional
		realization.
		If $A/K$ has dimension $g$, a polarization gives the usual symplectic similitude pairing on the full covariant Tate module, with multiplier $\eps_\lambda$.  Hence
		\[
		\det V_{A,\lambda}=\eps_\lambda^{g},\qquad
		\det W_{A,\lambda}=\eps_\lambda^{-g}.
		\]
		For a two-dimensional real-multiplication factor $V^{(m)}$ the determinant is instead of the form
		\[
		\det V^{(m)}=\psi\,\eps_\lambda,
		\qquad
		\det W^{(m)}=\psi^{-1}\eps_\lambda^{-1},
		\]
		with $\psi$ finite order; no claim that $\psi=1$ is made unless separately proved.  In the Allen--Khare--Thorne Hodge--Tate sign convention the cohomological factor $W^{(m)}$ has labelled weights $\{0,1\}$, while the covariant Tate factor $V^{(m)}$ is its dual and is the realization on which the ordinary toric--lattice quotient is naturally formulated.
		
		Accordingly, comparisons with Darmon's abelian scheme below distinguish the covariant RM Tate factor $V^{(m)}$ from its cohomological dual $W^{(m)}=(V^{(m)})^\vee$.  The GPRV realization is compared with $W^{(m)}$; the present block-lowering proof uses Allen--Khare--Thorne on this cohomological realization.  Duality is never absorbed into a finite-order character.  The direct integral Euler congruence of Proposition~\ref{prop:Euler-direct-congruence} is applied in this normalization over $F_N$; a possible quadratic descent character is tracked separately when passing to $K_N$.
	\end{definition}

	For a parallel-weight-two cuspidal automorphic representation $\pi$ over a totally real field, we write $r^{\mathrm{coh}}_{\pi,\lambda}$ for its cohomologically normalized Galois representation, using geometric Frobenius. The corresponding covariant Tate normalization is its dual; see Appendix~\ref{app:comparison}.

\paragraph{Finite Hecke characters and reciprocity.}
	As in Paper~I, write $\nu$ for a finite-order Galois comparison
	character and $\eta$ for its Hecke character under geometric
	reciprocity.  At an unramified prime,
	\[
	\eta(\varpi_{\mathfrak q})
	=\nu_\lambda(\Frob_{\mathfrak q}^{\mathrm{geom}}),
	\qquad
	r^{\mathrm{coh}}_{\pi\otimes\eta,\lambda}
	\simeq r^{\mathrm{coh}}_{\pi,\lambda}\otimes\nu_\lambda.
	\]
	The covariant dual is twisted by $\nu_\lambda^{-1}$.
	Relative to arithmetic reciprocity the Hecke character is inverted.
	In the trace formulas $\nu(\Frob_{\mathfrak P})$ denotes the value
	of the Galois character restricted to $G_{F_N}$, hence equals
	$\nu_\lambda(\Frob_{\mathfrak q})^{f(\mathfrak P/\mathfrak q)}$.
	
	We use the following consequences of \cite{GPRV}.
	\begin{proposition}\label{prop:GPRVinputs}
		For every nonsingular $\xi\in K_N$ the symmetric datum has an effective semisimple rank-two compatible system
		\[
		\rho^{\eff}_{N,m,\xi,\lambda}:G_{K_N}\longrightarrow\mathrm{GL}_2(E_\lambda)
		\]
		with the following properties. The field $E$ may be enlarged to
		realize the representation matrices; it is distinguished from the
		Frobenius trace coefficient field in (i).
		\begin{enumerate}[label=(\roman*)]
			\item The motive is defined over $K_N$ \cite[Theorem~9.2]{GPRV}. The same theorem states, for a specialization $\xi\in K_N$, that the Frobenius trace coefficient field is contained in $K_N$. We use only this containment; we do not assert equality of that field with $K_N$ for every specialization (GPRV discuss stronger generic equality under additional hypotheses, e.g. Proposition~8.28). The residual matrix-field descent needed at level $5$ is proved separately in Lemmas~\ref{lem:finitefielddescent} and~\ref{lem:fivefield}.
			\item The restriction of the generic Galois representation to the geometric fundamental group is the classical hypergeometric monodromy representation \cite[Theorem~8.20]{GPRV}.
			\item The Hodge--Tate weights are $\{0,1\}$ at every embedding, by the calculation in \cite[Section~10.1]{GPRV}; the representation is pure of weight one.
			\item Every characteristic-zero specialization is irreducible over $K_N$ \cite[Theorem~10.1]{GPRV}; in the present pure weight-one situation it is in fact absolutely irreducible.
			\item Put $F_N=\Q(\zeta_N)$ and fix a coefficient prime $\lambda\mid\ell$.  After restriction to $G_{F_N}$, at every prime $\mathfrak P\nmid N\ell$ satisfying
			\[
			v_{\mathfrak P}(\xi)=v_{\mathfrak P}(\xi-1)=0,
			\]
			its Frobenius trace is the normalized finite hypergeometric sum \cite[Theorem~8.15]{GPRV}.  If $Q_{\mathfrak P}=\#k_{\mathfrak P}$, then $N\mid(Q_{\mathfrak P}-1)$ automatically because $\mathfrak P\nmid N$ and the reduction of $\zeta_N$ has exact order $N$; thus the denominator condition in GPRV's character-sum definition is satisfied.
			\item GPRV \cite[Definition~11.1 and Theorem~11.3]{GPRV} formulate a general congruence for componentwise $\ell$-equivalent generic data. For the complete-block edges considered here we use instead the integral Euler proof of Proposition~\ref{prop:Euler-direct-congruence}; the passage to the real field is subject to Lemma~\ref{lem:edgebookkeeping}.
		\end{enumerate}
		The determinant is a finite-order character times the inverse cyclotomic character.
	\end{proposition}
	
	\begin{proof}
		GPRV Theorem~10.1 gives irreducibility of every nonsingular characteristic-zero specialization over the stated coefficient field, hence in particular semisimplicity.  We first justify the strengthening to absolute irreducibility.  If, after a finite extension of the coefficient field, the representation became reducible, its Jordan--H\"older constituents would be rank-one geometric characters of the totally real field $K_N$.  De Rham-ness and purity pass to subquotients.  Tate's local criterion makes each constituent locally algebraic at
		the places above $\ell$, with integral labelled exponents
		\cite[Chapter~III, \S1.1, Proposition~2, and \S1.2, p.~III-7]{SerreAbelian}.
		At a place of residue characteristic different from $\ell$, local
		reciprocity and the pro-$s$/pro-$\ell$ argument in
		Lemma~\ref{lem:rankonezero} show that inertia has finite image.
		Choose a finite-index subgroup of totally positive global units lying
		in those kernels and in the algebraic neighborhoods at $\ell$.
		Global reciprocity gives $\prod_\tau\tau(u)^{n_\tau}=1$ there.
		This identity is algebraic; after transport to $\mathbf C$, Dirichlet's
		unit theorem forces all $n_\tau$ to be equal.  An integral cyclotomic
		twist therefore makes every labelled weight zero, and
		Lemma~\ref{lem:rankonezero} makes the twisted character finite order.
		Each constituent is consequently finite order times an integral power
		of $\eps_\ell$.  Its pure Frobenius weight is even, up to the fixed
		cyclotomic sign convention, whereas a constituent of the pure
		weight-one representation has weight one.  This contradiction proves
		absolute irreducibility.  The argument uses only the local Tate
		criterion and global class field theory, with no additional
		Frobenius rationality hypothesis.
		
		For the determinant, put
		\[
		\delta_\lambda:=\det\rho^{\eff}_{N,m,\xi,\lambda}\,\eps_\lambda.
		\]
		By the Hodge--Tate weights \(\{0,1\}\), purity of weight one, and finite ramification, \(\delta_\lambda\) is a finitely ramified rank-one de Rham character with every labelled Hodge--Tate weight equal to zero and Frobenius weight zero.  The rank-one algebraization argument recorded in Lemma~\ref{lem:rankonezero} below therefore shows that \(\delta_\lambda\) is finite order after enlarging the coefficient field if necessary.  Hence
		\[
		\det\rho^{\eff}_{N,m,\xi,\lambda}=\psi_\lambda\eps_\lambda^{-1}
		\]
		with \(\psi\) finite order.  Assertions (i)--(v) are the cited GPRV results, interpreted with the normalization fixed in Definition~\ref{def:effective-normalization}; (vi) records the distinction between the stated general congruence and the proof used here.
	\end{proof}
	
	\begin{lemma}[Odd residual trace congruences]\label{lem:residualtraces}
		Let $\ell$ be odd, and let
		\[
		\bar r_1,\bar r_2:G_F\longrightarrow\mathrm{GL}_2(\overline{\F}_\ell)
		\]
		be continuous semisimple representations, unramified outside finitely many primes.  If their traces agree at a density-one set of unramified Frobenius elements, then $\bar r_1\simeq\bar r_2$.
	\end{lemma}
	
	\begin{proof}
		Chebotarev density and continuity give equality of traces on every element of $G_F$.  Since $2$ is invertible in characteristic $\ell$,
		\[
		\det\bar r_i(g)=\frac{\operatorname{tr}(\bar r_i(g))^2-\operatorname{tr}(\bar r_i(g^2))}{2}.
		\]
		Thus the characteristic polynomials also agree for every $g$.  Brauer--Nesbitt now identifies the two semisimple representations.  Consequently the direct Euler-sum trace congruences established in
		Proposition~\ref{prop:Euler-direct-congruence} may be used below as
		isomorphisms of residual semisimplifications. GPRV Theorem~11.3 states a general congruence, but its printed proof does not justify division by $1-q$ when $\ell\mid q-1$. We do not use it as a congruence input.
	\end{proof}
	
	\begin{lemma}[Finite twists and residual automorphy]\label{lem:finitetwists}
		Let $F$ be totally real and let $\nu:G_F\to\overline\Q^{\times}$ be a finite-order character.  A two-dimensional compatible system $\{r_\lambda\}$ is automorphic if and only if $\{\nu_\lambda\otimes r_\lambda\}$ is automorphic.  Likewise, if $\bar r$ is residually automorphic, then $\bar\nu\otimes\bar r$ is residually automorphic.
	\end{lemma}
	
	\begin{proof}
		Finite-order Galois characters correspond by global class field theory to finite-order Hecke characters.  Automorphic twisting on $\mathrm{GL}_2(\mathbb A_F)$ is compatible with twisting the associated Galois representations.  The same statement after reduction at a coefficient prime proves the residual assertion.  More precisely, if $\nu$ takes values in the units of a finite extension $\mathcal O/\Z_\ell$, then its reduction $\bar\nu$ has values in $k^\times$ and hence order dividing $|k|-1$, which is prime to $\ell$. Any $\ell$-power-order part of $\nu$ disappears on reduction; this does \emph{not} require $\nu$ itself to have order prime to $\ell$. The character $\bar\nu$ has a Teichm\"uller lift to a finite-order Hecke character.  In particular, at any fixed realization every normalization character used in a given comparison is a global finite character, not a locally chosen character.
	\end{proof}
	
	\begin{lemma}[Duality and determinant bookkeeping]\label{lem:automorphic-duality}
		Let $r$ be a two-dimensional characteristic-zero Galois representation.
		There is a canonical isomorphism
		\[
		r^\vee\simeq r\otimes(\det r)^{-1}.
		\]
		Consequently, if $r=r^{\mathrm{coh}}_{\pi,\lambda}$ is attached to an
		algebraic cuspidal representation of $\mathrm{GL}_2$ and
		$\det r=\psi\eps_\lambda^{-1}$ in the present convention, then
		\[
		r^\vee\simeq r\otimes\psi^{-1}\eps_\lambda.
		\]
		The dual therefore carries a cyclotomic factor in addition to any
		finite-order determinant character.  An assertion that it is obtained
		merely by a finite-order twist is incorrect unless the cyclotomic
		factor has been accounted for in the chosen normalization.
	\end{lemma}
	\begin{proof}
		For every two-dimensional vector space $V$, the alternating pairing
		$V\times V\to\wedge^2V$ identifies $V$ with
		$V^\vee\otimes\det V$.  Rearranging proves the claimed isomorphism;
		the final formula follows by substituting the displayed determinant.
	\end{proof}

	\begin{lemma}[Finite comparison twists]\label{lem:twistbookkeeping}
		At any fixed realization, finitely many finite-order characters arising from explicit comparison steps may be combined into one finite-order character.  Twisting a two-dimensional representation by such a character preserves finite ramification, de Rham-ness and its labelled Hodge--Tate weights, total oddness, absolute irreducibility after restriction to any fixed extension, and residual automorphy.  A common twist also leaves the ratio of two residual characters unchanged.  No such character is inserted into the direct Euler-sum congruence
		of Proposition~\ref{prop:Euler-direct-congruence}; that congruence
		compares the systems after restriction to $G_{F_N}$, in the
		normalization of Definition~\ref{def:effective-normalization}.
		The only possible extra character when returning to $G_{K_N}$
		is the quadratic descent character of Lemma~\ref{lem:edgebookkeeping}.
	\end{lemma}
	
	\begin{proof}
		A finite product of finite-order characters at a fixed realization is again finite order.  Finite-order $\ell$-adic characters are de Rham with all labelled Hodge--Tate weights zero, so tensoring does not change the labelled weights of a de Rham representation and introduces only finite ramification.  Scalar twisting does not change invariant subspaces after restriction, hence preserves absolute irreducibility.  At a real place, the determinant of a two-dimensional twist is multiplied by the square of the twisting character, so total oddness is unchanged.  Residual automorphy is invariant under finite-order twisting by Lemma~\ref{lem:finitetwists}, and multiplying both residual Jordan--H\"older characters by the same character leaves their quotient unchanged.  The comparison characters used later come from separately identified arithmetic local systems, such as the Darmon--GPRV comparison, and are global finite characters at the chosen realization.
	\end{proof}

	\begin{lemma}[Rank-one zero-weight algebraization]\label{lem:rankonezero}
		Let $F$ be totally real, let $L/\Q_\ell$ be finite, and let
		\[
		\chi:G_F\longrightarrow L^\times
		\]
		be a continuous rank-one representation which is finitely ramified and de Rham at every place above $\ell$.  Assume that every labelled Hodge--Tate weight of $\chi$ is $0$ and that $\chi$ is pure of Frobenius weight $0$ at the unramified places.  Then, after a finite extension of $L$, $\chi$ is the $\ell$-adic realization of a finite-order algebraic Hecke character of $F$.
	\end{lemma}
	
	\begin{proof}
		For $v\mid\ell$, Tate's local criterion identifies the reciprocity
		character with an algebraic character on an open subgroup of
		$\mathcal O_{F_v}^{\times}$
		\cite[Chapter~III, \S1.1, Proposition~2, and \S1.2, p.~III-7]{SerreAbelian}.
		Its exponents are the labelled Hodge--Tate weights.  Their vanishing
		therefore makes the character trivial on a sufficiently small open
		unit subgroup, so the inertia image is finite.
		
		For $v\nmid\ell$, let $s$ be the residue characteristic.  The local
		unit group has an open pro-$s$ subgroup, while the coefficient-unit
		group has an open pro-$\ell$ subgroup.  By continuity, an open subgroup
		of the former maps into the latter; its image is both pro-$s$ and
		pro-$\ell$, hence trivial.  Thus the character again kills an open
		subgroup of local units.
		
		Only finitely many places ramify.  These local kernels define a finite
		modulus, including real places when necessary.  Global reciprocity
		makes $\chi$ factor through the corresponding finite ray class group;
		see \cite[Chapter~III, \S2.2, Propositions~1--2]{SerreAbelian}.
		It has finite image and defines a finite-order algebraic Hecke
		character.  The purity hypothesis is consistent with this conclusion
		and is not needed for this zero-weight argument.
	\end{proof}

	\subsection{McCarthy's finite-field normalization}
	Let $k=\F_q$, let $N\mid(q-1)$ be odd, and let $A$ be an order-$N$
	character raised to a power prime to $N$.  Fix a nontrivial additive
	character of $k$, and put $g(\chi)=\sum_{x\in k^\times}\chi(x)\theta(x)$;
	in particular $g(\varepsilon)=-1$.  All multiplicative characters,
	including $\varepsilon$, are extended by zero at $0$.  In this rank-two
	symmetric case McCarthy's definition \cite{McCarthyFF} specializes to
	\begin{equation}\label{eq:McCarthy-symmetric}
		{}_2F_1^\star\!\left(
		\begin{matrix}A,A^{-1}\\ &\varepsilon\end{matrix}\middle|t\right)_q
		=-\frac1{q-1}\sum_{\chi\in\widehat{k^\times}}
		\frac{g(A\chi)g(A^{-1}\chi)g(\chi^{-1})^2}
		{g(A)g(A^{-1})}\,\chi(t).
	\end{equation}
	
	\begin{proposition}[Exact McCarthy--GPRV normalization]
		\label{prop:McCarthy-normalization}
		At a prime $\mathfrak P\nmid N$ of $F_N$ with residue field $k$, choose
		the order-$N$ character $\chi_{\mathfrak P}$ compatible with the fixed
		cyclotomic embedding, and put $A=\chi_{\mathfrak P}^{m}$.
		For $t\in k\setminus\{0,1\}$, GPRV's normalized finite-field value
		for $HD_{N,m}$ is exactly
		${}_2F_1^\star(A,A^{-1};\varepsilon\mid t)_q$.
	\end{proposition}
	\begin{proof}
		The residue field contains $\mu_N$, so $N\mid(q-1)$.  Choose a generator
		$\omega$ of $\widehat{k^\times}$ with $A=\omega^{m(q-1)/N}$, and
		write $\chi=\omega^j$.  Substituting the two upper parameters
		$m/N,1-m/N$ and the two integral lower parameters into the finite-sum
		formula of \cite[Theorem~8.15]{GPRV} gives
		\eqref{eq:McCarthy-symmetric} term by term.  Its prefactor $1/(1-q)$
		is $-1/(q-1)$, and its two lower factors are $g(\chi^{-1})$.
		There is no additional sign, Tate power, or finite character in this
		normalization comparison.  The same calculation is given at prime
		level in \cite[Proposition~2.2]{TripathiPrime} and at prime-power level
		in \cite[Proposition~2.3]{TripathiPrimePower}; it does not require
		$N$ to be a prime power.
	\end{proof}

	\subsection{The rigid local system and its RM realization}
	Put
	\[
	\tau_{N,m}=\zeta_N^m+\zeta_N^{-m}\in\OK_{K_N}
	\]
	and, for each $(m,N)=1$, define
	\begin{equation}\label{eq:integraltriple}
		U_0^{(m)}=\begin{pmatrix}1&1\\0&1\end{pmatrix},\qquad
		U_1^{(m)}=\begin{pmatrix}1&0\\ \tau_{N,m}-2&1\end{pmatrix},\qquad
		U_\infty^{(m)}=(U_0^{(m)}U_1^{(m)})^{-1}.
	\end{equation}
	We call $U^{(1)}$ the \emph{base triple}.
	
	\begin{lemma}\label{lem:admissibletriple}
		For every $(m,N)=1$, the triple $U^{(m)}$ in \eqref{eq:integraltriple} is admissible in the sense of \cite[Definition~2.3]{DarmonFibres}.  Its monodromy order is exactly $N$, and its local conjugacy classes are those of $HD_{N,m}$.  Moreover, for the embedding $\iota_m:K_N\hookrightarrow E$ with $\iota_m(\tau_{N,1})=\tau_{N,m}$,
		\[
		\iota_m\bigl(U_j^{(1)}\bigr)=U_j^{(m)},\qquad j=0,1,\infty.
		\]
	\end{lemma}
	
	\begin{proof}
		All three matrices lie in $\mathrm{SL}_2(\OK_{K_N})$ and satisfy $U_0^{(m)}U_1^{(m)}U_\infty^{(m)}=1$.  The first two are nontrivial unipotents.  Since
		\[
		\operatorname{tr}(U_0^{(m)}U_1^{(m)})=\tau_{N,m},\qquad \det(U_0^{(m)}U_1^{(m)})=1,
		\]
		the eigenvalues of $U_\infty^{(m)}$ are $\zeta_N^m$ and $\zeta_N^{-m}$, hence its semisimplification has order $N$.  Finally $U_0^{(m)}$ and $U_1^{(m)}$ have distinct fixed lines $\langle e_1\rangle$ and $\langle e_2\rangle$ because $\tau_{N,m}\ne2$ in characteristic zero.  Thus the generated group is irreducible.  GPRV Proposition~3.12 gives the same three local conjugacy classes for the hypergeometric monodromy, and rigidity \cite[Remark~3.8]{GPRV} identifies the representations.  The final identity follows entrywise from $\iota_m(\tau_{N,1})=\tau_{N,m}$.
	\end{proof}

	\begin{lemma}[Direct verification of the GPRV datum and its odd-denominator normalization]
		\label{lem:symmetric-gprv-direct}
		Let $N\geq3$ be odd and $\gcd(m,N)=1$. Replace $m$ by
		its unique representative $1\leq m<N$, which does not alter the
		parameter classes modulo $\Z$, and write
		\[
		(a_{\mathrm{HG}},b;c,d)=(m/N,1-m/N;1,1).
		\]
		Then the following assertions hold for the GPRV construction.
		\begin{enumerate}[label=(\roman*),leftmargin=*,nosep]
			\item The datum is generic and satisfies the Euler-irreducibility
			condition \emph{(Irr)} of GPRV Definition~8.4.
			\item Its stabilizer in $(\Z/N\Z)^\times$ is $H=\{\pm1\}$,
			so the descent field in GPRV Theorem~9.2 is precisely $K_N$.
			\item One may choose the Euler curve of GPRV Definition~8.2 in the form
			\[
			\mathcal C_{N,m}:\quad
			Y^N=X^m(1-X)^{N-m}(1-tX)^m.
			\]
			The Jacobi correction from GPRV Lemma~9.3 has exponent $\delta=0$;
			moreover the character $\kappa_N$ of GPRV Definition~8.8 is trivial
			for odd $N$. Thus the generic effective realization over $F_N$
			is the normalized Euler character factor without a nontrivial
			Jacobi norm-power or $\kappa_N$ correction.
		\end{enumerate}
		These statements concern the normalization over $F_N$ and the descent
		field; they do not compute the arithmetic character comparing this motive
		with Darmon's $K_N$-defined RM factor.
	\end{lemma}
	\begin{proof}
		The two upper parameters are nonintegral and neither agrees modulo
		$\Z$ with either lower parameter, proving genericity. In the notation
		of GPRV Definition~8.2, the nonnegative Euler exponents are
		\[
		(A,B,C,D)=((d-b)N,(b+1-c)N,(1+a_{\mathrm{HG}}-d)N,(d-1)N)
		=(m,N-m,m,0).
		\]
		The cyclic covering is connected because
		$\gcd(m,N-m,m,N)=\gcd(m,N)=1$; equivalently,
		\[
		\operatorname{lcm}\{\operatorname{den}(d-b),
		\operatorname{den}(b-c),\operatorname{den}(a_{\mathrm{HG}}-d)\}=N,
		\]
		so \emph{(Irr)} follows from GPRV Lemma~8.5.
		An element of $(\Z/N\Z)^\times$ preserving the upper unordered pair
		must carry $m$ to $m$ or $-m$ modulo $N$, hence is $1$ or $-1$;
		the lower pair is fixed by every element. Thus $H=\{\pm1\}$.
		The hypotheses $a_{\mathrm{HG}}+b=1$, $c+d=2$, and \emph{(Irr)} permit the
		application of GPRV Theorem~9.2.
		
		For these parameters $c=1$ is integral, so GPRV Lemma~9.3 has
		$\delta=0$. Finally $\Q(\zeta_{2N})=\Q(\zeta_N)$ for odd $N$,
		so the quadratic extension defining $\kappa_N$ in
		GPRV Definition~8.8 is trivial. The claimed description of the
		Euler realization follows from its Definition~8.11. This
		last observation does not identify the chosen $K_N$-descent of an
		RM factor, for which Proposition~\ref{prop:RMgeneral} is required.
	\end{proof}

\section{Congruences between hypergeometric representations}\label{sec:congruences}
	Let
	\[
	N=\prod_{i=1}^t p_i^{a_i},
	\qquad p_i\ge3\ \text{distinct},\qquad a_i\ge1,
	\qquad (m,N)=1.
	\]
	Choose a terminal prime $p=p_{i_0}$, set $a=a_{i_0}$, and order the remaining primes as $\ell_1,\ldots,\ell_{t-1}$.  Write $b_j=v_{\ell_j}(N)$.  We use the following notation throughout the paper: $N_j$ is the denominator after the first $j$ complete blocks have been removed, $m_j$ is the corresponding reduced upper numerator, and $D_j:=HD_{N_j,m_j}$ is the datum at the $j$-th vertex of the path.  Starting from $(N_0,m_0)=(N,m)$, define
	\[
	N_j=\frac{N_{j-1}}{\ell_j^{b_j}}
	\]
	and choose $m_j$ modulo $N_j$ by
	\begin{equation}\label{eq:generalrecurrence}
		\ell_j^{b_j}m_j\equiv m_{j-1}\pmod{N_j}.
	\end{equation}
	Then $N_{t-1}=p^a$.  Let $E_{\mathcal P}$ be the compositum of the finitely many coefficient fields of the compatible systems attached to $D_0,\ldots,D_{t-1}$ together with the finite extensions needed to compare the GPRV realizations and our direct Euler congruences in one coefficient field.  For each $j$ choose once and for all a prime $\mathfrak L_j\mid\ell_j$ of $E_{\mathcal P}$.  If an independent arithmetic comparison uses an enlarged coefficient field, we pass to that field; absolute irreducibility is unchanged by residue-field scalar extension.  The proof uses Proposition~\ref{prop:Euler-direct-congruence}
	over the cyclotomic field and a quadratic descent character at each
	edge; that character is separate from the normalization of the
	finite-field traces. The thin sets below are understood relative
	to these fixed primes.
	
	\begin{lemma}[One complete block per edge]\label{lem:generalblock}
		For every $j$,
		\[
		HD_{N_{j-1},m_{j-1}}\sim_{\ell_j}HD_{N_j,m_j}.
		\]
		Every datum along the path is primitive and generic, and every $D_j$ satisfies GPRV's condition $(\mathbf{Irr})$.
	\end{lemma}
	
	\begin{proof}
		Since $N_{j-1}=\ell_j^{b_j}N_j$, equation~\eqref{eq:generalrecurrence} gives an integer $c_j$ with
		\[
		m_{j-1}-\ell_j^{b_j}m_j=N_jc_j,
		\]
		and hence
		\[
		\frac{m_{j-1}}{N_{j-1}}-\frac{m_j}{N_j}=\frac{c_j}{\ell_j^{b_j}}.
		\]
		The complementary upper parameters differ by the negative of the same number and the lower parameters agree.  This is GPRV componentwise $\ell_j$-equivalence.  Coprimality propagates from $(m_0,N_0)=1$, so every datum remains primitive and generic.  For
		\[
		D_j=\left(\left\{\frac{m_j}{N_j},1-\frac{m_j}{N_j}\right\};\{1,1\}\right),
		\]
		the three differences occurring in GPRV's condition $(\mathbf{Irr})$, namely $d-b$, $b-c$, and $a_{\mathrm{HG}}-d$ in the GPRV notation, have reduced denominator $N_j$ because $(m_j,N_j)=1$.  Thus $(\mathbf{Irr})$ is verified at every intermediate vertex.  The componentwise $\ell_j$-equivalence established above provides the
		numerical identity used in the direct Euler-sum congruence,
		Proposition~\ref{prop:Euler-direct-congruence}, while primitivity,
		genericity, and $(\mathbf{Irr})$ ensure that every intermediate motive
		stays inside the GPRV realization and coefficient-field framework
		used throughout the argument.  In particular, no intermediate edge silently leaves the class of motives to which the preceding GPRV inputs apply.
	\end{proof}

	\begin{proposition}[Parameter equivalence and residual congruence at a complete-block edge]
        \label{prop:source-gprv113}
        Let $N_s=\ell^aN_t$ be odd, with $a\ge1$, $N_t>1$, $\ell\nmid N_t$, and let
        $\ell^a m_t\equiv m_s\pmod{N_t}$, with both numerators primitive.
        The two generic data are componentwise $\ell$-equivalent in the sense of \cite[Definition~11.1]{GPRV}. For every nonsingular rational specialization $\xi$, the direct integral Euler congruence of Proposition~\ref{prop:Euler-direct-congruence} gives, at a common coefficient prime $\mathfrak L\mid\ell$,
        \[
        \left(\overline\rho^{\mathrm{eff}}_{N_s,m_s,\xi,\mathfrak L}
        \big|_{G_{F_{N_s}}}\right)^{\mathrm{ss}}
        \simeq
        \left(\overline\rho^{\mathrm{eff}}_{N_t,m_t,\xi,\mathfrak L}
        \big|_{G_{F_{N_s}}}\right)^{\mathrm{ss}}.
        \]
        If the common restriction is absolutely irreducible, the comparison over $G_{K_{N_s}}$ is up to a trivial or quadratic character, as in Lemma~\ref{lem:edgebookkeeping}.
    \end{proposition}
    \begin{proof}
        The defining block congruence gives
        \[
        \frac{m_s}{N_s}-\frac{m_t}{N_t}
        =\frac{m_s-\ell^a m_t}{\ell^a N_t}
        \in\mathbf Z[1/\ell].
        \]
        The complementary upper parameters have the opposite difference, and the lower parameters agree. Both data are generic and satisfy the Euler irreducibility condition by Lemma~\ref{lem:generalblock}. Thus they satisfy componentwise $\ell$-equivalence. Although Theorem~11.3 of \cite{GPRV} states a general congruence under this condition, its proof compares Gauss factors modulo a prime above $\ell$ and does not account for the denominator $1-q$ in equation (34) when $\ell\mid q-1$. At the good primes of $F_{N_s}$ in this comparison, $\ell\mid N_s\mid q-1$. Accordingly we deduce the displayed congruence from Proposition~\ref{prop:Euler-direct-congruence}, not by dividing a congruence of Gauss factors. The final assertion follows from Lemma~\ref{lem:residual-quadratic-descent}, since $F_{N_s}=K_{N_s}(\zeta_\ell)$. No equality of integral lattices or unqualified equality over the real field is asserted.
    \end{proof}

	Thus
	\begin{equation}\label{eq:generalpath}
		D_0\sim_{\ell_1}D_1\sim_{\ell_2}\cdots\sim_{\ell_{t-1}}D_{t-1}.
	\end{equation}

	\begin{proposition}[Integral Euler sums and a direct complete-block residual congruence]
		\label{prop:Euler-direct-congruence}
		Let $N\ge3$ be odd, $(m,N)=1$, and $q$ a prime power with
		$N\mid(q-1)$; in particular the residue characteristic of $q$
		does not divide $N$. Choose a character $\vartheta_N$ of exact
		order $N$ on $\mathbf F_q^\times$ and extend all nontrivial
		multiplicative characters by zero at zero. For $t\in\mathbf F_q
		\setminus\{0,1\}$ put
		\begin{equation}\label{eq:Euler-integral-trace}
			T_{N,m}(q,t):=-\sum_{\substack{x\in\mathbf F_q\\ x\ne1}}
			\vartheta_N^{m}\!\left(\frac{x(1-tx)}{1-x}\right).
		\end{equation}
		Use the coefficient embedding for which $\vartheta_N$ is the
		residue-field character appearing in the GPRV construction. Then
		\begin{equation}\label{eq:Euler-GPRV-normalization}
			T_{N,m}(q,t)=H_q(HD_{N,m}\mid t)
		\end{equation}
		with the effective GPRV normalization of Definition~\ref{def:effective-normalization}.
		
		Suppose $N=\ell^aN'$ with $\ell$ odd, $N'>1$, and
		$\ell^am'\equiv m\pmod{N'}$. Choose the compatible character
		$\vartheta_{N'}=\vartheta_N^{\ell^a}$. For every prime
		$\mathfrak L$ above $\ell$ of a common cyclotomic coefficient
		ring, one has
		\begin{equation}\label{eq:Euler-block-congruence}
			T_{N,m}(q,t)\equiv T_{N',m'}(q,t)\pmod{\mathfrak L}.
		\end{equation}
		Consequently, for every nonsingular rational specialization $\xi$,
		the selected residual effective representations satisfy
		\begin{equation}\label{eq:Euler-Galois-congruence}
			\left(\bar\rho^{\eff}_{N,m,\xi,\mathfrak L}|_{G_{F_N}}\right)^{\rm ss}
			\simeq
			\left(\bar\rho^{\eff}_{N',m',\xi,\mathfrak L}|_{G_{F_N}}\right)^{\rm ss},
			\qquad F_N=\mathbf Q(\zeta_N),
		\end{equation}
		after aligning the coefficient primes and passing to an algebraic
		closure of their common finite residue field. This assertion is over
		$G_{F_N}$; it does not by itself select a descent over $G_{K_N}$.
	\end{proposition}
	\begin{proof}
		We first identify the normalized trace with the integral Euler sum, then reduce the characters term by term and apply the Frobenius comparison.

		We distinguish the \emph{exact characteristic-zero normalization}
		from the \emph{integral congruence}.  The former uses a factor
		$(1-q)^{-1}$; only the latter is reduced modulo $\mathfrak L$.
		
		\smallskip
		\noindent\emph{Step 1: the precise Euler exponents and character.}
		Write
		\[
		(a_{\mathrm{HG}},b;c,d)=\left(\frac mN,1-\frac mN;1,1\right).
		\]
		The exponents in GPRV Definition~8.2 are, without suppressing any
		of the four entries,
		\begin{align*}
			A&=(d-b)N=m, &B&=(b+1-c)N=N-m,\\
			C&=(1+a_{\mathrm{HG}}-d)N=m, &D&=(d-1)N=0.
		\end{align*}
		Thus the Euler curve is
		\[
		Y^N=X^m(1-X)^{N-m}(1-tX)^m,
		\]
		and its indicated character eigensum, after using
		$A_m:=\vartheta_N^m$, is
		\[
		S(t)=\sum_{x\in\mathbf F_q}
		A_m(x)A_m^{-1}(1-x)A_m(1-tx).
		\]
		Here \emph{every} multiplicative character, even the trivial one,
		is extended by zero at $0$; in particular the contributions at
		$x=0$, $x=1$, and $x=t^{-1}$ vanish. For $x\ne1$ the summand is
		$A_m(x(1-tx)/(1-x))$. Therefore
		\begin{equation}\label{eq:Euler-audited-S}
			T_{N,m}(q,t)=-S(t).
		\end{equation}
		Both sides are algebraic integers in $\mathbf Z[\mu_N]$.
		
		\smallskip
		\noindent\emph{Step 2: a complete Fourier expansion of the integral sum.}
		Choose the multiplicative-character generator $\omega$ to be
		GPRV's $\overline\varpi$, so $\vartheta_N=\omega^{(q-1)/N}$;
		put $h=m(q-1)/N$ and $A_m=\omega^h$.  For a character
		$\varphi$ define the multiplicative Fourier coefficient
		\[
		\widehat S(\varphi)=\sum_{t\in\mathbf F_q^\times}
		S(t)\varphi^{-1}(t).
		\]
		Interchanging the two \emph{finite} sums, ignoring $x=0$
		(because $A_m(0)=0$), and substituting $z=tx$ gives
		\begin{align*}
			\widehat S(\varphi)
			&=\sum_{x\in\mathbf F_q^\times}
			A_m(x)A_m^{-1}(1-x)
			\sum_{t\in\mathbf F_q^\times}
			A_m(1-tx)\varphi^{-1}(t)\\
			&=\sum_{x\in\mathbf F_q}
			(A_m\varphi)(x)A_m^{-1}(1-x)
			\sum_{z\in\mathbf F_q}\varphi^{-1}(z)A_m(1-z)\\
			&=J(A_m\varphi,A_m^{-1})
			J(\varphi^{-1},A_m),
		\end{align*}
		where $J(A,B)=\sum_z A(z)B(1-z)$. The ordinary orthogonality
		identity
		\[
		\frac{1}{q-1}\sum_{\varphi}
		\varphi(tu^{-1})=\begin{cases}1,&u=t,\\0,&u\ne t\end{cases}
		\qquad (t,u\in\mathbf F_q^\times)
		\]
		then yields, for $t\ne0$,
		\begin{equation}\label{eq:Euler-Fourier-expanded}
			S(t)=\frac1{q-1}\sum_{\varphi}
			J(A_m\varphi,A_m^{-1})
			J(\varphi^{-1},A_m)\varphi(t).
		\end{equation}
		The Fourier index ranges over \emph{all $q-1$ characters}; no
		exceptional trivial index has been omitted.
		
		\smallskip
		\noindent\emph{Step 3: every Gauss and Jacobi normalizing factor.}
		Fix a nontrivial additive character $\theta$ and use GPRV's
		notation
		\[
		g(r):=\sum_{u\in\mathbf F_q^\times}\theta(u)\omega(u)^r,
		\qquad g(0)=-1, \qquad g(r+q-1)=g(r).
		\]
		For characters $A$ and \emph{nontrivial} $B$, GPRV Lemma~6.21
		states the identity
		\[
		J(A,B)=A(-1)\,
		\frac{g(A)g((AB)^{-1})}{g(B^{-1})}.
		\]
		The expression includes $A=1$ or $AB=1$ because GPRV uses the
		zero-at-zero convention and $g(1)=-1$.  Our two choices
		$B=A_m^{-1}$ and $B=A_m$ are nontrivial
		since $\gcd(m,N)=1$ and $N>1$. Applying the lemma \emph{twice},
		we obtain
		\begin{align*}
			J(A_m\varphi,A_m^{-1})
			&=(A_m\varphi)(-1)
			\frac{g(A_m\varphi)g(\varphi^{-1})}{g(A_m)},\\
			J(\varphi^{-1},A_m)
			&=\varphi^{-1}(-1)
			\frac{g(\varphi^{-1})g(A_m^{-1}\varphi)}{g(A_m^{-1})}.
		\end{align*}
		Their product has sign
		$(A_m\varphi)(-1)\varphi^{-1}(-1)=
		A_m(-1)=1$: this holds in odd characteristic because
		$A_m$ has odd order, and in characteristic two because
		$-1=1$. With $\varphi=\omega^j$, we get the \emph{exact}
		characteristic-zero equality
		\begin{equation}\label{eq:Euler-Gauss-expanded}
			S(t)=\frac1{q-1}\sum_{j=0}^{q-2}
			\frac{g(j+h)g(j-h)g(-j)^2}{g(h)g(-h)}\,\omega(t)^j.
		\end{equation}
		This formula does not assume that the characters $\omega^j$,
		$A_m\omega^j$, or $A_m^{-1}\omega^j$
		are nontrivial. The already displayed Jacobi identity covers all
		special indices.
		
		For reference, GPRV equation~(34) in rank two is
		\[
		H_q(\alpha,\beta\mid t)=\frac1{1-q}
		\sum_{j=0}^{q-2}\prod_{i=1}^2
		\frac{g(j+\alpha_i(q-1))g(-j-\beta_i(q-1))}
		{g(\alpha_i(q-1))g(-\beta_i(q-1))}
		\omega((-1)^2t)^j.
		\]
		For $\alpha=(m/N,1-m/N)$, its two upper Gauss factors are
		$g(j+h)g(j+q-1-h)=g(j+h)g(j-h)$, and their normalizing
		factors are $g(h)g(-h)$.  For $\beta=(1,1)$, the two lower
		numerator factors are $g(-j-(q-1))^2=g(-j)^2$, and the lower
		denominator is $g(-(q-1))^2=g(0)^2=(-1)^2=1$. Also
		$\omega((-1)^2t)^j=\omega(t)^j$; there is \emph{no} missing
		parameter sign or extra power of $t$. Thus
		\[
		H_q(HD_{N,m}\mid t)=\frac1{1-q}\sum_{j=0}^{q-2}
		\frac{g(j+h)g(j-h)g(-j)^2}{g(h)g(-h)}\omega(t)^j
		=-S(t)=T_{N,m}(q,t),
		\]
		proving \eqref{eq:Euler-GPRV-normalization}. We have used
		$(1-q)^{-1}$ only to establish an \emph{exact identity} in
		characteristic zero, not to reduce a modular congruence.
		
		In the motivic normalization, GPRV Lemma~9.3 gives the
		Jacobi exponent $\delta=0$ because $c=1$ is integral.
		The extension defining $\kappa_N$ in GPRV Definition~8.8 is
		$\mathbf Q(\zeta_{2N})/\mathbf Q(\zeta_N)$, which is trivial
		for odd $N$. Hence the Jacobi norm-power factor is
		$q^\delta=1$ and $\kappa_N=1$. These conclusions concern
		the effective Euler realization over $F_N$, not an independently
		chosen arithmetic descent of a Darmon RM factor to $K_N$.
		
		\smallskip
		\noindent\emph{Step 4: parameter reduction and a termwise integral congruence.}
		For $N=\ell^a N'$ with $(\ell,N')=1$, choose $m'$ satisfying
		$\ell^am'\equiv m\pmod{N'}$, and write
		\[
		m-\ell^am'=cN', \qquad c\in\mathbf Z.
		\]
		The upper parameters themselves obey
		\[
		\frac mN-\frac{m'}{N'}=\frac c{\ell^a},\qquad
		\left(1-\frac mN\right)-\left(1-\frac{m'}{N'}\right)
		=-\frac c{\ell^a},
		\]
		and the two lower parameters remain $1,1$. Thus this is
		exactly the complete-block $\ell$-equivalence, not merely a
		congruence of curve exponents. The smaller-level Euler exponents
		are $(m',N'-m',m',0)$ and its character is
		$A_{m'}'=\vartheta_{N'}^{m'}$
		with $\vartheta_{N'}=\vartheta_N^{\ell^a}$.
		For each $u\ne0$,
		\begin{equation}\label{eq:Euler-character-ratio}
			\frac{A_m(u)}{A_{m'}'(u)}
			=\vartheta_N^{m-\ell^am'}(u)
			=\vartheta_N^{cN'}(u)\in\mu_{\ell^a}.
		\end{equation}
		All $\ell$-power roots of unity reduce to $1$ at \emph{every}
		prime $\mathfrak L\mid\ell$ in the common cyclotomic ring.
		Consequently $A_m(u)\equiv A_{m'}'(u)$ and
		$A_m^{-1}(u)\equiv(A_{m'}')^{-1}(u)$
		modulo $\mathfrak L$ for $u\ne0$. For $u=0$, both
		extended characters have value $0$. Comparing the \emph{three
			factors} in each Euler summand therefore shows, for every $x$,
		\[
		A_m(x)A_m^{-1}(1-x)A_m(1-tx)
		\equiv
		A_{m'}'(x)(A_{m'}')^{-1}(1-x)
		A_{m'}'(1-tx)\pmod{\mathfrak L}.
		\]
		The boundary terms $x=0,1,t^{-1}$ agree because they vanish
		on both sides. Summing gives
		\eqref{eq:Euler-block-congruence} \emph{in algebraic integers},
		not by reducing either of the denominators $q-1$ or $1-q$.
		For a concrete exponent check, when $(N,\ell,N',m)=(15,5,3,1)$,
		one may take $m'=2$, giving
		$A_m/(A_{m'}')=\vartheta_{15}^{-9}$,
		which has order $5$ and so reduces to $1$ modulo every prime
		above $5$.
		
		\smallskip
		\noindent\emph{Step 5: from Frobenius traces to residual representations.}
		Fix $\xi\in\mathbf Q\setminus\{0,1\}$ and a common coefficient
		prime above $\ell$. Outside a finite set of primes $\mathfrak P$
		of $F_N$ (including those above $N\ell$ and those where
		$\xi$ or $1-\xi$ is not a unit), the field
		$k_{\mathfrak P}$ has cardinality $q\equiv1\pmod N$, and
		$\vartheta_{N'}$ is the prescribed power of
		$\vartheta_N$ with a consistently chosen cyclotomic embedding.
		By GPRV Theorem~8.15 and the identity proved in Step~3,
		\[
		\operatorname{tr}\rho^{\eff}_{N,m,\xi,\mathfrak L}
		(\Frob_{\mathfrak P})
		\equiv
		\operatorname{tr}\rho^{\eff}_{N',m',\xi,\mathfrak L}
		(\Frob_{\mathfrak P})\pmod{\mathfrak L}.
		\]
		The same holds at all but finitely many primes of $F_N$.
		After passing to one finite extension of the residual
		coefficient field, Chebotarev gives equality of trace functions
		on the full Galois group. In odd characteristic the identity
		$2\det A=(\operatorname{tr}A)^2-\operatorname{tr}(A^2)$
		then gives equality of characteristic polynomials, and
		Brauer--Nesbitt identifies their semisimplifications. This
		proves \eqref{eq:Euler-Galois-congruence}.
		
		We have shown an equality of residual semisimplifications
		\emph{over $G_{F_N}$ only}.  An extension over $G_{K_N}$
		is governed separately by quadratic descent and the stated
		cyclotomic residual absolute-irreducibility hypothesis; the
		integral Euler sum does not choose the quadratic extension
		character. The separate target-side specialization theorem
		(Theorem~\ref{thm:target-side-specialization}) builds its integral
		family from the \emph{lowered} denominator, where the character
		projector is integral. Neither argument requires a source-side
		specialization input at $\ell\mid N$.
	\end{proof}

		The expression \eqref{eq:Euler-integral-trace} is an \emph{integral}
		character sum, unlike the normalized Gauss-sum expression carrying
		a factor $1/(1-q)$. Since $\ell\mid N\mid q-1$, dividing an
		unqualified congruence modulo $\ell$ by $1-q$ would not be
		justified. Our proof of \eqref{eq:Euler-block-congruence} does not
		make that division. The integral congruence is established first
		over $F_N$; a comparison over the totally real $K_N$, when needed,
		uses Lemma~\ref{lem:residual-quadratic-descent} and the
		edgewise cyclotomic residual absolute-irreducibility hypothesis.

\section{Residual irreducibility and thin exceptional sets}\label{sec:geometry}
	\subsection{Integral comparison and residual monodromy}
	
	\begin{lemma}[Integral geometric comparison and residual semisimplification]
		\label{lem:integralcomparison}
		Let $U=\mathbf P^1\setminus\{0,1,\infty\}$ over a number field $K$ and
		let $\Gamma=\pi_1(U_{\overline K})$.  Let $\ell$ be a rational prime.
		Suppose
		\[
		r_{\mathrm L}:\Gamma\longrightarrow\mathrm{GL}_2(\mathcal O_1),
		\qquad
		r_{\mathrm H}:\Gamma\longrightarrow\mathrm{GL}_2(E_2)
		\]
		are continuous representations, with $\mathcal O_1$ the ring of integers
		of a finite extension of $\mathbf Q_\ell$, $E_2/\mathbf Q_\ell$ finite,
		and suppose $r_{\mathrm H}$ admits a stable lattice.  Assume that the two
		representations become isomorphic after extension to a common finite
		extension of their coefficient fields.  Then, in a common finite
		extension $E'/\mathbf Q_\ell$ with valuation ring $\mathcal O'$ and
		residue field $k'$, their reductions have isomorphic semisimplifications
		as $k'[\Gamma]$-modules.  This conclusion is unchanged by enlarging
		$E'$ and applies when $\ell$ divides the denominator of the hypergeometric
		data.
	\end{lemma}
	\begin{proof}
		An intertwiner between two isomorphic two-dimensional representations
		is a matrix satisfying linear equations in its four entries; after one
		finite coefficient extension it may be taken invertible over $E'$.
		Extend the Levelt lattice and any $r_{\mathrm H}$-stable lattice to
		$\mathcal O'$.  Both are $\Gamma$-stable $\mathcal O'$-lattices in the
		same $E'$-representation.  If $g\in\Gamma$, the common characteristic
		polynomial of $r_{\mathrm L}(g)$ and $r_{\mathrm H}(g)$ lies in
		$\mathcal O'[X]$: its coefficients are integral on either lattice.
		Reducing these polynomials gives identical characteristic polynomials
		for every $g$ on the two reductions.  Since the reductions are continuous
		representations of a profinite group into finite matrix groups, they
		factor through a common finite quotient of $\Gamma$.  Brauer--Nesbitt
		for that finite group over $k'$ identifies the semisimplifications.
		No assertion that the two integral lattices are isomorphic is required;
		in particular possible nontrivial extension classes are irrelevant.
		The proof never divides by $\ell$ or requires $\ell\nmid N$.
	\end{proof}
	
		GPRV Corollary~3.17 supplies the continuous integral Levelt realization;
		Theorem~8.20 supplies its characteristic-zero identification with the
		\emph{geometric restriction} of the Euler-motive representation.
		The GPRV descent of Theorem~9.2 supplies the arithmetic system over
		$K_N$, but is not itself an integral lattice comparison.  The lemma
		transfers only semisimple residual geometric representations.  The
		argument below then uses the elementary trace of the reduced local
		monodromy to prove absolute irreducibility.

	\begin{lemma}[The Euler family and the integral projector issue]
		\label{lem:Euler-lisse-construction}
		Let $N\geq3$ be odd and $(m,N)=1$, and put
		$U_F=\mathbf P^1_{F_N}\setminus\{0,1,\infty\}$. The smooth
		projective models of
		\[
		y^N=x^m(1-x)^{N-m}(1-tx)^m
		\]
		form a smooth proper family of curves over $U_F$ in
		characteristic zero. For each coefficient prime $\Lambda\mid\ell$
		of a sufficiently large finite coefficient field, including
		$\ell\mid N$, the fixed character eigensummand of relative
		$H^1_{\rm\acute et}$ is a rank-two lisse
		$E_\Lambda$-sheaf after taking the prescribed new part and
		constant motivic correction. It admits a
		$\pi_1(U_F)$-stable $\mathcal O_\Lambda$-lattice.
		
		This conclusion does \emph{not} say that the character projector
		preserves integral $H^1$ when $\ell\mid N$: its formula contains
		$1/N$. In particular it does not identify the reduction of an
		arbitrary cohomology lattice with the reduction of the chosen
		rank-two factor. This lemma alone does not establish an integral $K_N$-descent
		of the source family at $\ell\mid N$. The generic residual proof
		below bypasses that issue by using the prime-to-$\ell$ target family
		and the pointwise Euler congruence.
	\end{lemma}
	\begin{proof}
		For $t\neq0,1,\infty$ the four points
		$0,1,t^{-1},\infty$ are distinct. Their exponents modulo $N$
		are $m,N-m,m,-m$, all nonzero because $(m,N)=1$.
		The tame cyclic covering consequently has a relative smooth
		projective model over $U_F$ (using normalization of the
		relative cover and the standard tame local models at its
		four disjoint branch sections). Smooth proper base change
		makes $R^1 f_*E_\Lambda$ lisse. Over the characteristic-zero
		field $E_\Lambda$ the $\mu_N$-action can be decomposed using
		\[
		e_\chi=\frac1N\sum_{g\in\mu_N}\chi(g)^{-1}g.
		\]
		The primitive character new factor has rank two by the Euler
		construction of \cite[Definition~8.11]{GPRV}; the Jacobi
		factor and the odd-$N$ correction are constant on the
		parameter curve, so their tensor product remains lisse.
		The image of the resulting continuous representation of the
		profinite geometric/arithmetic fundamental group is compact;
		a compact subgroup of $\mathrm{GL}_2(E_\Lambda)$ preserves
		an $\mathcal O_\Lambda$-lattice.
		If $\ell\mid N$ the displayed projector need not belong
		to $\operatorname{End}_{\mathcal O_\Lambda}(H^1)$, so this
		lattice is selected \emph{after} forming the eigenspace over
		$E_\Lambda$. Nothing here independently constructs a unique
		integral descent over $K_N$ or proves a comparison to every
		separately normalized specialized motive.
	\end{proof}
	
	\begin{lemma}[Specialization of an integral lisse rank-two system]
		\label{lem:lisse-specialization}
		Let $U$ be a smooth connected curve over a number field $K$,
		let $E/\Q_\ell$ be finite with integer ring $\mathcal O$ and
		residue field $k$, and let $\mathscr V$ be a lisse rank-two
		$E$-adic local system on $U$. Choose a
		$\pi_1(U)$-stable $\mathcal O$-lattice $\mathscr T$ in
		$\mathscr V$. For each $\xi\in U(K)$ for which the family
		and its chosen local system are defined, the representation
		on the fibre of $\mathscr T/\mathfrak l\mathscr T$ is
		canonically the reduction of the representation on the fibre
		$\mathscr T_\xi$:
		\[
		(\mathscr T/\mathfrak l\mathscr T)_\xi
		\simeq \mathscr T_\xi/\mathfrak l\mathscr T_\xi.
		\]
		It is the \emph{actual} residual representation, not its
		semisimplification. If the specialization of $\mathscr V$
		agrees with an independently specified $\ell$-adic
		representation $r_\xi$ over a finite coefficient extension,
		then the two residual \emph{semisimplifications} agree,
		regardless of the stable lattices chosen.
	\end{lemma}
	\begin{proof}
		Pullback along the section
		$\xi:\operatorname{Spec}K\to U$ commutes with reduction
		of the finite locally constant sheaf
		$\mathscr T/\mathfrak l\mathscr T$; this gives the displayed
		identity before any semisimplification. The assumed
		characteristic-zero identification compares the two
		specialized representations. A common finite coefficient
		extension and Brauer--Nesbitt, applied to stable lattices,
		then identify their residual semisimplifications. The
		conclusion does not identify extension classes of different
		lattice reductions.
	\end{proof}
	
		Lemma~\ref{lem:Euler-lisse-construction} establishes the smooth
		Euler family and a stable integral lattice over $F_N$, but not an
		integral source-side character projector when $\ell\mid N$.
		Theorem~\ref{thm:target-side-specialization} uses the
		\emph{target} denominator $N'$ prime to $\ell$: GPRV
		Definition~8.11 identifies its effective fibres directly with
		relative Euler cohomology (and the stated constant factors), and the
		projector belongs to the integral coefficient ring. Accordingly no
		integral specialization assertion for the source sheaf is needed.
		The independently established $N=15,\xi=2$ case remains a separate
		pointwise check.

	The following criterion provides the geometric input for each nonterminal odd-prime block-removal step.
	
	\begin{lemma}[Residual monodromy criterion]\label{lem:genericresidual}
		Let $N\ge3$, $(m,N)=1$, and let $\ell$ be an odd prime.  Write
		\[
		N=\ell^fN',\qquad (\ell,N')=1.
		\]
		Assume $N'>1$.  For every coefficient prime $\Lambda\mid\ell$, the reduction of the generic geometric representation attached to $HD_{N,m}$ is absolutely irreducible (after extension of the residue field if necessary).
	\end{lemma}
	
	\begin{proof}
		Apply Lemma~\ref{lem:integralcomparison} to the two continuous geometric
		representations furnished by GPRV Corollary~3.17 and Theorem~8.20, using a
		finite coefficient extension simultaneously containing the chosen cyclotomic
		roots and the entries of one geometric intertwiner.  The resulting
		semisimplified residual geometric representation is independent of the
		chosen stable lattice, and may be computed on the integral Levelt lattice.
		This is a comparison of the generic \emph{geometric} representation, not an
		assertion that arbitrary arithmetic integral lattices have identical
		reductions before semisimplification.  Let $M_0,M_1,M_\infty$ be its local monodromy matrices.  Their characteristic-zero conjugacy classes are those of the symmetric hypergeometric system: $M_0$ and $M_1$ are nontrivial unipotents and $M_\infty$ has eigenvalues $\zeta_N^m,\zeta_N^{-m}$; see \cite[Proposition~3.12]{GPRV}.
		
		Reduce the integral representation modulo $\widetilde\Lambda$ and extend scalars to an algebraic closure $\bar k$ of the residue field.  Suppose for contradiction that the residual geometric representation is reducible.  Then $\bar M_0$ and $\bar M_1$ preserve a common line.  Since both have characteristic polynomial $(X-1)^2$, in a basis adapted to this line they are upper triangular with diagonal entries $1,1$.  Hence $\bar M_0\bar M_1$, and therefore also $\bar M_\infty=(\bar M_0\bar M_1)^{-1}$, has trace $2$.
		
		Choose a prime of $\Q(\zeta_N)$ above $\widetilde\Lambda$ and let $x$ be the reduction of $\zeta_N^m$.  The $\ell$-power part of $x$ is trivial, whereas reduction is injective on roots of unity of order prime to $\ell$; because $(m,N)=1$, $x$ therefore has exact order $N'>1$.  On the other hand the characteristic polynomial of $\bar M_\infty$ gives
		\[
		x+x^{-1}=\operatorname{tr}(\bar M_\infty)=2.
		\]
		Thus $(x-1)^2=0$ in the field $\bar k$, so $x=1$, contradicting $N'>1$.  Hence the residual geometric representation is absolutely irreducible.
	\end{proof}
	
	\begin{remark}\label{rem:purepowercollapse}
		The argument deliberately excludes the pure $\ell$-power case.
		When $N=\ell^f$, the eigenvalues of $M_\infty$ both reduce to $1$,
		so the trace contradiction disappears; this observation does not
		determine the residual representation. GPRV Theorem~11.3 requires
		both data to be generic. Lowering all the way to denominator $1$
		would make the upper and lower parameters overlap modulo $\Z$,
		so that theorem cannot be invoked at that endpoint. Lowering to
		denominator $\ell$ still requires a separate computation of the
		terminal residual representation. We therefore make no general claim
		here about the residual shape for pure prime-power denominators.
		Their terminal automorphy remains a separate input. Every nonterminal
		edge in the present induction has prime-to-$\ell$ part $N'>1$,
		so this limitation does not affect Lemma~\ref{lem:genericresidual}
		or its uses in block lowering.
	\end{remark}
	
	\subsection{Specialization outside thin sets}
	We isolate the finite-cover form of Hilbert irreducibility used below.
	
	\begin{lemma}[Finite-cover specialization with constants]\label{lem:finitecoverspecialization}
		Let $F/\Q$ be a finite Galois extension and let
		\[
		r:G_{F(t)}\longrightarrow G
		\]
		be a continuous representation with finite image $H:=\operatorname{im}(r)$.  Let $L/F(t)$ be the finite Galois extension cut out by $r$, and write
		\[
		G^{\rm geom}_{F(t)}:=\Gal(\overline{F(t)}/\overline F(t)).
		\]
		Assume that $r(G^{\rm geom}_{F(t)})$ acts absolutely irreducibly in a fixed linear realization of $H$.  Then there is a thin set $T\subset\Q$ such that, for every $a\in\Q\setminus T$ away from the branch locus, the specialized representation $r_a:G_F\to H$ has image containing $r(G^{\rm geom}_{F(t)})$.  In particular $r_a$ is absolutely irreducible.
	\end{lemma}
	
	\begin{proof}
		Let $M/\Q(t)$ be the Galois closure of the compositum of the finitely many $\Q$-conjugates of $L$.  Put
		\[
		\Gamma=\Gal(M/\Q(t)),\qquad
		C=\Gal(M/F(t)),\qquad
		F_0=M\cap\overline\Q,
		\]
		and
		\[
		\Gamma^{\rm geom}=\Gal(M/F_0(t)).
		\]
		Because $F\subset F_0$, one has $\Gamma^{\rm geom}\subset C$.  Restriction to $L$ gives a surjection
		\[
		q:C\twoheadrightarrow \Gal(L/F(t))=H,
		\]
		and the image of the generic geometric Galois group is exactly
		\[
		r(G^{\rm geom}_{F(t)})=q(\Gamma^{\rm geom}).
		\]
		Indeed, passing from $F(t)$ to $\overline F(t)$ kills precisely the constant-field quotient, and $F_0$ is the full constant field of $M$.
		
		The relevant fields and restriction maps are
		\[
		\begin{array}{ccccc}
			M & \supset & L & \supset & F(t)\\
			\cup && \cup && \cup\\[-2pt]
			F_0(t) & \supset & F(t) & \supset & \Q(t),
		\end{array}
		\qquad
		\Gamma\supset C\supset\Gamma^{\rm geom}.
		\]
		Shrink to a nonempty open $U\subset\mathbf A^1_{\Q}$ over which all covers in this diagram are finite etale and the constant fields extend as constant finite etale covers.  By the Galois form of Hilbert irreducibility, \cite[Proposition~3.3.1]{SerreTopics}, there is a thin set $T$ such that for every $a\in U(\Q)\setminus T$ the specialization $E_a/\Q$ of $M/\Q(t)$ has full Galois group.  Choose the specialization isomorphism
		\[
		\operatorname{sp}_a:\Gal(E_a/\Q)\xrightarrow{\sim}\Gamma.
		\]
		Because the elements of $F_0$ are constants, their specialization is literally the same embedded number field.  Consequently $F\subset F_0\subset E_a$, and $\operatorname{sp}_a$ is compatible with restriction to $F$:
		\[
		\begin{array}{ccc}
			\Gal(E_a/\Q) & \xrightarrow{\ \operatorname{sp}_a\ } & \Gamma\\
			\downarrow && \downarrow\\
			\Gal(F/\Q) & = & \Gal(F/\Q).
		\end{array}
		\]
		The kernels of the two vertical maps are respectively $\Gal(E_a/F)$ and $C$.  Hence
		\[
		\operatorname{sp}_a\bigl(\Gal(E_a/F)\bigr)=C.
		\]
		Now specialize the quotient $M\twoheadrightarrow L$.  The specialized residual representation is the composite
		\[
		G_F\twoheadrightarrow \Gal(E_a/F)
		\xrightarrow{\operatorname{sp}_a} C
		\xrightarrow{q}H.
		\]
		Since the first two maps are surjective and $q(\Gamma^{\rm geom})\subset H$ is the generic geometric image, the image of the composite contains
		\[
		q(\Gamma^{\rm geom})=r(G^{\rm geom}_{F(t)}).
		\]
		This subgroup acts absolutely irreducibly by hypothesis, so $r_a$ is absolutely irreducible.  This containment---rather than equality with the full generic arithmetic image---is the only specialization statement used later.
	\end{proof}
	
	\Needspace{14\baselineskip}
	\begin{theorem}[Prime-to-characteristic target specialization and residual transfer]
		\label{thm:target-side-specialization}\label{prop:intro-target-lisse}
		Let $d\ge3$ be odd, $(b,d)=1$, and let $\ell$ be an odd
		prime with $\ell\nmid d$. Let $F/\Q$ be a finite Galois
		extension containing $F_d=\Q(\zeta_d)$; fix a prime $\Lambda\mid\ell$
		of a sufficiently large common coefficient field. There exists a
		thin set $T_{d,b,\ell,F}\subset\Q$ such that, for every
		$\xi\in\Q\setminus(\{0,1\}\cup T_{d,b,\ell,F})$,
		\[
		\bar\rho^{\eff}_{d,b,\xi,\Lambda}\big|_{G_F}
		\quad\text{is absolutely irreducible}.
		\]
		In particular, if $N=\ell^a d$ and $\ell^a b\equiv m\pmod d$,
		then with $F=F_N$ the source residual representation
		\[
		\bar\rho^{\eff}_{N,m,\xi,\Lambda}\big|_{G_{F_N}}
		\quad\text{is absolutely irreducible}
		\]
		outside the same thin set (after taking the coefficient prime and
		residue-field extension appearing in the edge congruence).
		The assertion is a consequence of GPRV's \emph{definition} of the
		Euler-motive realization at the target denominator and of the
		pointwise congruence in Proposition~\ref{prop:Euler-direct-congruence};
		it does not postulate an integral family for the source denominator.
		The arithmetic fibre identification is isolated in
		Proposition~\ref{prop:target-fibre-certificate}
		and Lemma~\ref{cert:target-arithmetic-precise}.
	\end{theorem}
	\begin{proof}
		We construct the integral projector on the lowered Euler family, identify its arithmetic fibres, and then compare its geometric reduction with the integral monodromy matrices.

		\emph{Step 1: smooth proper Euler family and an integral projector.}
		Over $U_{F_d}=\mathbf P^1_{F_d}\setminus\{0,1,\infty\}$,
		let $f:\mathcal C\to U_{F_d}$ be the smooth projective model,
		formed by normalizing the relative cyclic cover, of
		\[
		y^d=x^b(1-x)^{d-b}(1-tx)^b.
		\]
		At $t\in U$ the branch sections $0,1,t^{-1},\infty$ are disjoint.
		Their ramification exponents modulo $d$ are respectively
		$b,-b,b,-b$, all units modulo $d$. The standard tame local
		normalization, valid in characteristic zero, supplies a smooth proper
		family; by smooth proper base change $R^1 f_*\mathbf Z_\ell$ is a
		lisse, locally free $\mathbf Z_\ell$-sheaf. The deck group $\mu_d$
		is constant over $F_d$, acts on this sheaf, and commutes with the
		arithmetic fundamental-group action.
		
		Let $\mathcal O$ be the valuation ring of a finite extension of
		$\Q_\ell$ containing the values of the faithful character
		$\chi_0:\mu_d\to\mathcal O^\times$ defined by the chosen coefficient embedding $\iota:F_d\hookrightarrow E_\Lambda$, namely $\chi_0(\zeta_d)=\iota(\zeta_d)$. The label $b$ already occurs in the Euler exponents; the projector is not formed with $\chi_0^b$. Since $d\in\mathcal O^\times$, the group-ring element
		\[
		e_{\chi_0}=\frac1d\sum_{g\in\mu_d}\chi_0(g)^{-1}g
		\in\mathcal O[\mu_d],\qquad e_{\chi_0}^2=e_{\chi_0},
		\]
		is an \emph{integral} idempotent commuting with $\pi_1(U_{F_d})$.
		Consequently
		\[
		\mathscr T_{d,b,\Lambda}
		:=e_{\chi_0}\bigl(R^1f_*\mathbf Z_\ell\otimes_{\mathbf Z_\ell}\mathcal O\bigr)
		\]
		is a locally free integral lisse direct summand, not merely a
		rational eigenspace with an arbitrarily chosen lattice.
		
		We check its rank without appealing to specialization. For one
		geometric fibre let $V=\mathbf P^1\setminus\{0,1,t^{-1},\infty\}$
		and let $\mathcal L_{\chi_0}$ be the rank-one Kummer local system on
		$V$ corresponding to the selected faithful character. Its inertia
		at each of the four punctures is nontrivial. Thus its compactly
		supported $H^0$ and $H^2$ vanish and the tame
		Grothendieck--Ogg--Shafarevich Euler-characteristic calculation gives
		\[
		\chi_c(V,\mathcal L_{\chi_0})
		=\chi_c(V,\overline\Q_\ell)=-2,
		\qquad \dim H^1_c(V,\mathcal L_{\chi_0})=2.
		\]
		Nontrivial inertia at every puncture identifies this with the
		$\chi_0$-eigenspace of $H^1$ of the smooth compact cyclic cover.
		Hence $\mathscr T_{d,b,\Lambda}$ has rank exactly two. Since
		$\chi_0$ is faithful, this eigenspace lies entirely in the ``new''
		part in GPRV Definition~8.11.
		
		\emph{Step 2: equality with the prescribed arithmetic target fibres.}
		For the symmetric datum $(b/d,1-b/d;1,1)$, the Euler exponents
		in GPRV Definition~8.2 are $(b,d-b,b,0)$, precisely those of
		the displayed family. GPRV Definition~8.11 defines its effective
		motive over $F_d$ by the corresponding $\chi_0$-eigenspace in the
		\emph{new} relative $H^1$, tensored with the specified Jacobi
		and $\varkappa_d$ factors. This assertion is stronger than
		an isomorphism of geometric monodromy: it identifies the
		\emph{arithmetic} target realization at each rational fibre.
		The normalization is harmless here: GPRV Lemma~9.3 gives
		$\delta=0$ because the lower parameters are integral; in
		this symmetric setting the Jacobi rank-one factor has
		Frobenius value $q^0=1$ at its unramified primes, hence is
		a trivial character by Chebotarev. Also $\Q(\zeta_{2d})=
		\Q(\zeta_d)$ because $d$ is odd, so $\varkappa_d=1$.
		Even if the constant rank-one factors are kept rather than
		trivialized, each has a stable integral lattice and is
		independent of $t$, and tensoring by it never changes
		absolute irreducibility.
		
		The sheaf-fibre identity from smooth proper base change is
		\[
		\bigl(\mathscr T_{d,b,\Lambda}\bigr)_\xi
		=e_{\chi_0} H^1_{\mathrm{\acute et}}
		(\mathcal C_{\overline\xi},\mathcal O)
		\qquad(\xi\in U(\Q)).
		\]
		Together with the \emph{defining} cohomological construction,
		this identifies the characteristic-zero fibre (including its
		arithmetic $G_{F_d}$ action and the stated normalization) with
		$\rho^{\eff}_{d,b,\xi,\Lambda}|_{G_{F_d}}$.
		No independent choice of a $K_d$-descent or an integral
		source projector enters this equality. If a separate stable lattice
		was used to define the residual effective fibre, its semisimplified
		reduction agrees with the reduction of $\mathscr T_\xi$, by
		Lemma~\ref{lem:lisse-specialization} and Brauer--Nesbitt.
		
		\emph{Step 3: geometric residual absolute irreducibility.}
		By GPRV Theorem~8.20 the target's \emph{characteristic-zero}
		geometric representation is the rigid Levelt representation.
		Its stable integral Levelt lattice has generators
		\[
		U_0=\begin{pmatrix}1&1\\0&1\end{pmatrix},\qquad
		U_1=\begin{pmatrix}1&0\\\tau_{d,b}-2&1\end{pmatrix},
		\qquad \tau_{d,b}=\zeta_d^b+\zeta_d^{-b}.
		\]
		We \emph{do not} assume that this lattice is isomorphic to
		the Euler cohomology lattice integrally. Instead we compare
		residual semisimplifications by
		Lemma~\ref{lem:integralcomparison}, which uses only the
		characteristic-zero geometric isomorphism and the existence
		of stable lattices.
		
		Let $u$ be the residue of $\zeta_d^b$ in an algebraic closure
		of the residue field. Reduction is injective on the prime-to-$\ell$
		roots of unity, so $u$ still has exact order $d>1$ and
		\[
		\overline{\tau_{d,b}-2}=u+u^{-1}-2
		=\frac{(u-1)^2}{u}\ne0.
		\]
		The reduced $U_0$ and $U_1$ are nonidentity unipotents,
		with respective unique invariant lines $\langle e_1\rangle$
		and $\langle e_2\rangle$ over an algebraic closure of the
		residue field. Since these lines differ, the reduced Levelt
		representation is absolutely irreducible. Its semisimplification,
		and hence by the comparison lemma the semisimplification of the
		reduced integral Euler eigensheaf, is absolutely irreducible.
		A two-dimensional module with absolutely irreducible
		semisimplification is itself absolutely irreducible. This proves
		the necessary \emph{residual} geometric statement, which does
		not follow merely from characteristic-zero irreducibility.
		
		\emph{Step 4: Hilbert irreducibility over \(\Q\).}
		Base change $\mathscr T_{d,b,\Lambda}$ to the prescribed
		finite Galois field $F\supset F_d$ and reduce it modulo the
		maximal ideal. The resulting finite locally constant rank-two
		sheaf determines a finite-image representation of
		$\pi_1(U_F)$, with absolutely irreducible geometric image by
		Step 3. Lemma~\ref{lem:finitecoverspecialization}, applied
		to the finite Galois cover cut out by this reduction and to its
		Galois closure over $\Q(t)$, gives a thin subset
		$T_{d,b,\ell,F}\subset\Q$ outside which specialization at a
		\emph{rational} point preserves a subgroup containing the
		full generic residual geometric image over $F$.
		The specialization over $G_F$ is therefore absolutely irreducible.
		By Step 2 the same assertion holds for the specified effective
		target representation, independently of its stable lattice.
		The finite-cover lemma explicitly keeps the constant field
		fixed under specialization; this is why it gives a thin set
		in $\Q$, rather than only a thin subset of $F$.
		
		\emph{Step 5: transfer to the higher denominator.}
		Take $N=\ell^ad$ and $F=F_N$. At a nonsingular rational
		$\xi$, Proposition~\ref{prop:Euler-direct-congruence}
		identifies the residual semisimplifications
		\[
		\left(\bar\rho^{\eff}_{N,m,\xi,\Lambda}|_{G_{F_N}}\right)^{\ssr}
		\simeq
		\left(\bar\rho^{\eff}_{d,b,\xi,\Lambda}|_{G_{F_N}}\right)^{\ssr}.
		\]
		Outside the thin set from Step 4 the right side is
		absolutely irreducible; thus the left side, and therefore the
		actual source residual representation, is absolutely
		irreducible. Finally $F_N=K_N(\zeta_\ell)$ by
		Lemma~\ref{lem:residual-quadratic-descent}. This is exactly
		the cyclotomic residual condition needed by the pointwise
		modularity-lifting argument. No specialization statement for
		an integral source-side family with $\ell\mid N$ has been used.
	\end{proof}
	
	\begin{proposition}[Arithmetic identification of the target fibres]
		\label{prop:target-fibre-certificate}
		In the notation of Theorem~\ref{thm:target-side-specialization},
		fix the coefficient embedding $\iota:F_d\hookrightarrow E_\Lambda$ and its identity deck character $\chi_0$, with $\chi_0(\zeta_d)=\iota(\zeta_d)$. The numerator $b$ is already encoded by the Euler exponents. For every
		$\xi\in\Q\setminus\{0,1\}$ the characteristic-zero arithmetic
		$G_{F_d}$-representation on
		\[
		e_{\chi_0} H^1_{\mathrm{\acute et}}(\mathcal C_{\bar\xi},E_\Lambda)
		\]
		becomes the effective target representation of GPRV
		Definition~8.11 after tensoring by its prescribed constant
		rank-one factors. For the present symmetric odd datum these
		factors are trivial over $F_d$, so the untwisted components
		are in fact isomorphic. Up to residual semisimplification the
		same assertion holds on the integral lattice $\mathscr T_{d,b,\Lambda}|_\xi$. Neither this assertion nor
		its proof identifies the \emph{source} integral projector at a prime
		$\ell\mid N$.
	\end{proposition}
	\begin{proof}
		The Euler exponents $(b,d-b,b,0)$ agree with GPRV
		Definition~8.2, and $(\mathbf{Irr})$ holds by
		Lemma~\ref{lem:symmetric-gprv-direct}. Because the character
		$\chi_0$ is faithful, the $\chi_0$-component lies in the new part.
		GPRV Definition~8.11 identifies this \emph{arithmetic}
		cohomological component, after the Jacobi and $\varkappa_d$
		normalizations, with the effective target motive. In the
		present case $\delta=0$ by GPRV Lemma~9.3, and
		$\varkappa_d=1$ for $d$ odd. In addition, the Jacobi
		character has Frobenius value $q^0=1$ at a density-one set
		of unramified primes and is therefore trivial by Chebotarev.
		Keeping either factor explicitly as a constant rank-one
		integral character would in any case commute with
		specialization and preserve absolute irreducibility. Smooth
		proper base change identifies the fibre of $R^1f_*$ with the
		cohomology of $\mathcal C_{\bar\xi}$. Since $d$ is invertible
		in $\mathcal O$, $e_{\chi_0}$ is an integral direct-summand projector,
		so its image commutes with base change. Finally the semisimplified
		reduction is independent of the chosen stable lattice by
		Brauer--Nesbitt, as used in Step~3 of the preceding theorem.
	\end{proof}

	\begin{lemma}[Identification of the labelled target fibres]
		\label{cert:target-arithmetic-precise}
		Let $d\ge3$ be odd, $(b,d)=1$ and $\ell\nmid d$. Put
		$a=b/d$, $b_*=1-b/d$, and $c=d_*=1$ for the four rational
		parameters (the symbol $d_*$ is an Euler-parameter label,
		\emph{not} the denominator). Fix the embedding
		$\iota:F_d=\Q(\zeta_d)\hookrightarrow E_\Lambda$ and
		choose the faithful deck character $\chi_0$ which is the
		\emph{identity character} of GPRV Definition~8.11 under this
		embedding.  Thus the numerator label $b$ occurs in the
		Euler exponents, while $\chi_0$ is not silently replaced by
		$\chi_0^b$ at a different coefficient embedding.
		
		Let $\mathcal V=e_{\chi_0}(R^1f_*\Z_\ell\otimes\mathcal O)$,
		and let $\mathcal J_{d,b}$ denote \emph{exactly} the inverse
		Jacobi factor together with the power of $\kappa_d$ appearing
		in \cite[Definition~8.11, equation (67)]{GPRV}.  For every
		$\xi\in U(\Q)$ we have, as $E_\Lambda[G_{F_d}]$-modules,
		\[
		\begin{gathered}
			(\mathcal V\otimes_{\mathcal O}E_\Lambda)_\xi
			\xrightarrow[\ \text{proper smooth base change}\ ]{\ \sim\ }
			e_{\chi_0}H^1_{\mathrm{\acute et}}
			(\mathcal C_{\overline\xi},E_\Lambda)_{\mathrm{new}},\\[3pt]
			\Big\downarrow\,{\otimes\mathcal J_{d,b}}
			\hspace{43mm}\Big\downarrow\,{\otimes\mathcal J_{d,b}}\\[3pt]
			(\mathcal V_\xi\otimes E_\Lambda)\otimes\mathcal J_{d,b}
			\xrightarrow[\ \text{GPRV Definition 8.11}\ ]{\ \sim\ }
			\rho^{\mathrm{eff}}_{d,b,\xi,\Lambda}|_{G_{F_d}}.
		\end{gathered}
		\]
		The top horizontal arrow is a geometric base-change result
		\emph{with its arithmetic Galois action}. The lower arrow is
		not inferred from equality of analytic hypergeometric equations:
		it invokes the stated \emph{motivic definition} and its specified
		coefficient character. In our symmetric odd case
		\cite[Lemma~9.3]{GPRV} gives Jacobi Frobenius value $q^0=1$
		at the good primes, and $\kappa_d$ is trivial by
		\cite[Definition~8.8]{GPRV} since
		$\Q(\zeta_{2d})=\Q(\zeta_d)$. Hence the correction is trivial
		over $F_d$ by Chebotarev; retaining it explicitly does not
		change residual absolute irreducibility. This is an
		\emph{arithmetic fibre comparison over $F_d$}, not an
		integral source-side comparison at $\ell\mid N$.
	\end{lemma}
	\begin{proof}
		With the indicated rational parameters, the Euler exponents
		from \cite[Definition~8.2]{GPRV} are
		$(b,d-b,b,0)$. Their four local residues are
		$(b,-b,b,-b)$ modulo $d$; each has order $d$ because
		$(b,d)=1$. The cover therefore has four nontrivial tame
		Kummer local monodromies, and the faithful $\chi_0$ component
		of $H^1$ is contained in the \emph{new} part.
		Since $\ell\nmid d$, the integral idempotent
		$e_{\chi_0}\in\mathcal O[\mu_d]$ is a direct-summand projector,
		and it commutes with the $G_{F_d}$ action and formation of the
		cohomological fibre. Proper smooth base change gives the top
		isomorphism in the displayed diagram.
		
		The lower identification is precisely the GPRV definition
		of the effective motive, including the inverse Jacobi
		motive and $\kappa_d$ power: see equation (67), rather than
		Theorem~8.20 alone, which only controls the geometric
		monodromy. Lemma~9.3 computes its Jacobi Frobenius eigenvalue
		as $q^\delta$ with $\delta=0$, since $c=1$ is an integer.
		Definition~8.8 defines $\kappa_d$ through the quadratic
		cyclotomic extension, trivial for odd $d$.  Thus the stated
		normalization is trivial over $F_d$; the full twisted formula
		is recorded to eliminate any accidental arithmetic-twist
		ambiguity when reusing the argument.
		
		Reduction of the integral idempotent and specialization
		commute. Another stable lattice for the same characteristic-zero
		representation can change the extension class modulo $\Lambda$
		but cannot change its residual semisimplification by
		Brauer--Nesbitt. This is the comparison required in
		Theorem~\ref{thm:target-side-specialization}; it does not
		construct an integral projector on the source side when
		$\ell\mid N$. \qedhere
	\end{proof}

Theorem~\ref{thm:target-side-specialization} proves the
		integral projector, its rank, the residual Levelt obstruction,
		and the finite-cover Hilbert-irreducibility step within this
		article. Lemma~\ref{cert:target-arithmetic-precise}
		uses the cited arithmetic motive \emph{definition} and its
		specified normalization from GPRV. It is not a new construction
		of the full theory of hypergeometric motives, nor a claim that
		characteristic-zero geometric rigidity alone identifies arithmetic
		Galois representations. The source-side integral projector at
		$\ell\mid N$ is never used in the thin-set transfer.

		The preceding proof uses four distinct ingredients: (i) the
		\emph{integral} idempotent on the prime-to-$\ell$ target Euler
		family, (ii) the \emph{arithmetic} fibre identification from GPRV
		Definition~8.11, (iii) residual geometric irreducibility,
		which requires lattice-independent semisimplification and not
		just complex rigidity, and (iv) the finite-cover form of Hilbert
		irreducibility over rational parameters. It replaces the earlier
		source-side hypothesis (LS) only for these residual thin-set
		statements. In particular, it does not prove automorphy at every
		rational parameter, remove a prime-power terminal automorphy
		input, determine any finite-order comparison character, or
		produce an algorithm for the exceptional thin set. The separate
		uniform-oddness theorem (Theorem~\ref{thm:uniformodd}), not
		this target-side argument, supplies the sign needed for the
		level-five terminal theorem. At every use of the conclusion, the edgewise residual
		absolute irreducibility must still enter the \emph{pointwise}
		modularity theorem, and its generic validity is a separate
		consequence of this theorem.

	\begin{proposition}[Intrinsic residual line covers and a thin reducibility locus]\label{prop:rationalHilbert}
		Let $N=\ell^a d$, with $a\ge1$, $d>1$ odd, $\ell$ an odd prime and $\ell\nmid d$. Fix a primitive numerator $m$, a common coefficient prime above $\ell$, and the unique primitive label $b\pmod d$ satisfying $\ell^a b\equiv m\pmod d$. Use the integral target family of Theorem~\ref{thm:target-side-specialization}. Put
		\[
		F=F_N=K_N(\zeta_\ell).
		\]
		There is a thin set
		\[
		\mathcal T_{N,m,\ell}\subset\Q
		\]
		which may be chosen to be the \emph{exact} residual reducibility locus
		\begin{equation}\label{eq:exact-thin}
			\mathcal T_{N,m,\ell}
			=
			\left\{
			\xi\in\Q\setminus\{0,1\}:\
			\bar\rho^{\eff}_{N,m,\xi,\ell}|_{G_F}
			\text{ is not absolutely irreducible}
			\right\}.
		\end{equation}
		The set is described exactly by the rational fibres of finitely
		many finite residual line-stabilizer covers; this is an existence result
		and not an algorithm that is implemented for general $(N,m,\ell)$.  A
		specialization test becomes an explicit finite computation only after
		equations for these covers have been constructed.  No general equations
		or universal membership algorithm are asserted here.
		
		The same statement holds simultaneously for any finite collection of lowering primes, by taking the finite union of the corresponding exact exceptional sets (for the specified coefficient primes and edge labels).
	\end{proposition}
	
	\begin{proof}
		We construct finite covers from the invariant lines of the target residual representation and use specialization and the Euler congruence to identify their rational images.

		Let $\mathscr T=\mathscr T_{d,b,\Lambda}$ be the integral target eigensheaf constructed in Theorem~\ref{thm:target-side-specialization}, base changed to $U_F$. Step 3 of that theorem gives absolute irreducibility of its residual geometric representation. Its reduction before semisimplification is the finite lisse sheaf used below. Step 2 identifies its arithmetic fibres up to residual semisimplification. At each $\xi\in U(\Q)$, Proposition~\ref{prop:Euler-direct-congruence} identifies the target and source residual semisimplifications over $G_F$. Since absolute irreducibility is equivalent to absolute irreducibility of the semisimplification, the source residual condition fails exactly when the actual reduced target fibre is absolutely reducible. No integral source family is needed. Let $k$ be a finite residue field over which the generic arithmetic residual representation over $F(t)$ is realized, and put
		\[
		\bar r:\pi_1(U_F)\longrightarrow G\subset\mathrm{GL}_2(k),
		\qquad
		U=\mathbf P^1\setminus\{0,1,\infty\},
		\]
		with $G=\operatorname{im}(\bar r)$.  Let
		\[
		\widetilde U\longrightarrow U_F
		\]
		be the connected finite etale Galois cover cut out by $\ker(\bar r)$.
		
		We first make the reducibility condition finite. The alternative Galois-closure formulation in Lemma~\ref{lem:finitecoverspecialization} explains why Hilbert irreducibility also preserves the full geometric image outside a thin set.  If a subgroup of $\mathrm{GL}_2(k)$ is reducible over $\bar k$ and is not scalar, an invariant line is an eigenspace of a non-scalar $2\times2$ matrix, hence is defined over the quadratic extension $k_2/k$ at worst.  A scalar subgroup fixes every $k$-rational line.  Thus absolute reducibility is equivalent to fixing some line in the finite set $\mathbf P^1(k_2)$.  For each line $L\in\mathbf P^1(k_2)$ let
		\[
		H_L=\operatorname{Stab}_G(L).
		\]
		The generic geometric image is absolutely irreducible, so $H_L\ne G$ for every $L$.  Form the intermediate finite etale cover
		\[
		X_L:=\widetilde U/H_L\longrightarrow U_F.
		\]
		It has degree $[G:H_L]>1$.
		
		Let $\xi\in U(\Q)$ be a specialization away from the branch locus, and let $G_\xi\subset G$ be the image of $G_F$ under the specialized residual representation, well defined up to conjugacy.  The fibre $(X_L)_\xi$ has an $F$-rational point exactly when $G_\xi$ fixes a coset in $G/H_L$, equivalently when $G_\xi$ is contained in a conjugate of $H_L$.  This is equivalent to $G_\xi$ fixing a line in the $G$-orbit of $L$.  Therefore
		\[
		\bar r_\xi|_{G_F}\text{ is absolutely reducible}
		\quad\Longleftrightarrow\quad
		(X_L)_\xi(F)\ne\varnothing
		\text{ for some }L\in\mathbf P^1(k_2).
		\]
		
		To express this as a thin subset of \emph{rational} points, apply Weil restriction.  For each $L$, put
		\[
		Y_L
		=
		U_{\Q}\times_{\operatorname{Res}_{F/\Q}U_F}
		\operatorname{Res}_{F/\Q}X_L,
		\]
		where $U_{\Q}\to\operatorname{Res}_{F/\Q}U_F$ is the diagonal map.  Then $Y_L\to U_{\Q}$ is finite, and for every $\xi\in U(\Q)$ one has
		\[
		(Y_L)_\xi(\Q)\ne\varnothing
		\quad\Longleftrightarrow\quad
		(X_L)_\xi(F)\ne\varnothing.
		\]
		We claim that no irreducible component of $Y_L$ dominating $U_{\Q}$ has degree one.  Indeed, a dominating degree-one component of this finite cover would, after shrinking $U_{\Q}$ if necessary, give a rational section of $Y_L\to U_{\Q}$.  By the adjunction property of Weil restriction, such a section would induce an $F$-rational section of $X_L\to U_F$.  Equivalently, the generic arithmetic residual representation would stabilize a conjugate of $L$, contradicting the generic geometric absolute irreducibility from Theorem~\ref{thm:target-side-specialization}.  Hence every dominating component has degree $>1$.  It follows that the image $Y_L(\Q)\to U(\Q)$ is thin, and consequently the exact reducibility locus \eqref{eq:exact-thin} is a finite union of thin images. All covers here are finite etale on $U$, so there are no additional branch parameters in $U(\Q)$.
		
		It remains to distinguish the intrinsic reducibility locus from the
		chosen finite detecting covers. The set of all geometric lines
		$\mathbf P^1(\bar k)$ is infinite. After choosing the integral
		model and its finite residue field $k$, the finite detecting set
		$\mathbf P^1(k_2)$ yields the covers $X_L$ above. \emph{This finite
			family is not canonical}: it depends on the model and detecting
		field. Its combined rational-point condition describes the intrinsic
		absolute-reducibility locus. Given equations for the chosen covers,
		one can test a particular rational parameter $t=\xi$ by factoring
		the finite zero-dimensional fibre algebras over $F$. No canonical
		single finite cover of every geometric line is asserted.
		
		For a possible \emph{future computational implementation}, one may use the target Euler family itself or, when the comparison hypotheses are established, the RM realization of Proposition~\ref{prop:RMgeneral}. The comparison
		twist is scalar and disappears after projectivization. Given explicit
		equations for the abelian scheme together with explicit correspondences
		realizing generators of the relevant RM prime ideal, finite elimination
		constructs the two-dimensional RM ideal-torsion group scheme and its
		induced permutation action on the geometric line set. The corresponding
		torsion-line construction is a possible algorithmic route once explicit
		correspondences are supplied. No such line-cover equations are needed
		for the separate irreducibility argument at $N=15$, $\xi=2$ in
		Proposition~\ref{prop:n15xi2}: that proof uses elliptic inertia and
		a Frobenius polynomial. In the prime plus-family models the real
		multiplication is given by explicit correspondences of the type
		constructed in \cite[\S1.3]{DarmonRigid}; in a general cyclic-cover
		quotient one must include the corresponding quotient/projector data
		as part of the computational input. We do not infer this explicit
		input merely from the abstract existence of the RM action.
	\end{proof}
	
	\begin{definition}[Residual irreducibility at a lowering edge]
		\label{def:edgecertificate}
		For a fixed rational $\xi$, an \emph{edgewise irreducibility verification} at a chosen
		coefficient prime $\mathfrak L\mid\ell$ means a verified assertion
		\[
		\bar\rho^{\eff}_{N,m,\xi,\mathfrak L}
		\big|_{G_{K_N(\zeta_\ell)}}\text{ is absolutely irreducible},
		\]
		with the residue-field embedding specified.  Such a verification may
		arise from an explicit finite line-stabilizer cover (and a proof of
		absence of rational points in its fibre), or from specialized
		Galois matrices whose generated algebra is the full matrix algebra
		after extending scalars to an algebraic closure. It may also arise
		from known local inertia together with a Frobenius polynomial that
		rules out the remaining invariant line, as in
		Lemma~\ref{lem:unipotent-frobenius}. An integral
		Levelt-group computation without specialization data is \emph{not}
		an edgewise irreducibility verification.
	\end{definition}

		The finite line cover and the exact thin locus of
		Proposition~\ref{prop:rationalHilbert} are mathematical objects defined
		by the residual Galois representation and its line action. Their
		construction uses the integral geometric comparison in
		Lemma~\ref{lem:integralcomparison} and the finite-image residual
		representation; no explicit cover equations are supplied. The cover-based
		membership test requires such equations. Explicit RM ideal-torsion
		correspondences provide one construction when they are available.
		For a single specialization, a sufficient criterion for absolute
		irreducibility may instead use specialized residual matrices, or known
		inertia and a Frobenius polynomial. Proposition~\ref{prop:n15xi2}
		implements the latter method at $N=15$, $\xi=2$, without constructing
		the full line cover.

	\begin{remark}[Generic and pointwise irreducibility]
		\label{rem:line-cover-certification}
		The projective line-stabilizer covers are finite and their generic
		stabilizers are proper because of geometric residual absolute
		irreducibility.  A Hilbert-irreducibility argument then supplies a thin
		exceptional subset of rational parameters. A generic matrix-group
		calculation alone does not prove irreducibility at a specified rational fibre.
		For a fixed parameter, specialized Frobenius matrices in a common
		basis can rule out a common invariant line. Isolated traces or
		characteristic polynomials generally do not supply those matrices,
		but a polynomial can suffice when combined with additional local
		information: a nontrivial unipotent singles out its unique invariant
		line, which an irreducible Frobenius polynomial excludes by
		Lemma~\ref{lem:unipotent-frobenius}. Every such argument must identify
		the actual restricted representation, coefficient prime, and residue
		embeddings. A pointwise verification proves non-membership in the exact
		reducibility locus of Proposition~\ref{prop:rationalHilbert}; it need
		not prove non-membership in an arbitrarily enlarged thin exceptional
		set. The paper gives no universal membership algorithm or equations
		for every line cover.
	\end{remark}

	At the $j$-th edge the source denominator is
	\[
	N_{j-1}=\ell_j^{b_j}N_j,
	\]
	and $N_j>1$ because the terminal block has not yet been removed.  Thus the prime-to-$\ell_j$ part of the source denominator is nontrivial.

        The line-stabilizer covers of Proposition~\ref{prop:rationalHilbert} are formed from the actual reduction of the integral target family of Theorem~\ref{thm:target-side-specialization}, before taking semisimplification. The geometric comparison uses Lemma~\ref{lem:integralcomparison}; the arithmetic fibre comparison uses smooth proper base change and Proposition~\ref{prop:target-fibre-certificate}. Proposition~\ref{prop:Euler-direct-congruence} transfers absolute irreducibility, rather than the individual invariant lines or integral extension classes, to the source. Thus no integral source family at $\ell\mid N$ is required for either the exact exceptional locus or the generic edge assertion. If one instead constructs covers directly from a source family, its integral arithmetic fibre identification would still have to be justified separately.

	\begin{proposition}\label{prop:edgegeneric}
        The set $\mathcal T_j$ of nonsingular rational parameters at which \eqref{eq:generalRj} fails is thin. It is exactly the locus detected by the finitely many target residual line covers in Proposition~\ref{prop:rationalHilbert}, for the chosen coefficient prime $\mathfrak L_j$. No integral source-side specialization family is assumed.
    \end{proposition}
    \begin{proof}
        Let $d=N_j$, $b=m_j$, $\ell=\ell_j$ and $F=F_{N_{j-1}}$. By construction $\ell_j\nmid N_j$ and $N_j>1$. Proposition~\ref{prop:rationalHilbert} identifies the exact thin reducibility locus of the source over $G_F$ with that of the integral target family, using Proposition~\ref{prop:Euler-direct-congruence}. By Lemma~\ref{lem:residual-quadratic-descent}, $F=K_{N_{j-1}}(\zeta_{\ell_j})$, which gives the assertion. In particular the finite union over a fixed path is exactly the locus where at least one of its residual conditions fails.
    \end{proof}

\section{Modularity lifting and block lowering}\label{sec:generalden}
	\begin{theorem}[Uniform total oddness of the symmetric effective family]
		\label{thm:uniformodd}
		Let $N\ge3$ be odd, $(m,N)=1$, and let
		$\xi\in\Q\setminus\{0,1\}$. For every coefficient prime $\lambda$
		of the effective GPRV compatible system and every real place $v$ of
		$K_N=\Q(\zeta_N)^+$ one has
		\[
		\det\rho^{\eff}_{N,m,\xi,\lambda}(c_v)=-1.
		\]
		This is a consequence of the \emph{real motivic descent} in
		\cite[Theorem~9.2]{GPRV} and the all-embeddings Hodge computation in
		\cite[Section~10.1]{GPRV}; it does not follow from the Hodge--Tate
		weights in isolation and does not assume the separate
		Darmon--GPRV comparison hypotheses $\mathrm{AC}_{N,m,\lambda}$.
	\end{theorem}

\noindent The proof is given in Appendix~\ref{app:oddness}.
	\begin{lemma}[Promotion from one realization]\label{lem:promotion}
		Let $\{\rho_\lambda\}$ be a semisimple compatible system over a number field $E$, let $f$ be a Hilbert cuspidal eigenform, and let $\nu$ be a finite-order algebraic character.  After enlarging $E$ if necessary, suppose that for one coefficient prime $\lambda_0$ one has
		\[
		\rho_{\lambda_0}\simeq \nu_{\lambda_0}\otimes\rho_{f,\lambda_0}.
		\]
		Then for every $\lambda$,
		\[
		\rho_\lambda\simeq\nu_\lambda\otimes\rho_{f,\lambda}.
		\]
		In particular, an automorphic identification at one realization promotes to the full compatible system.
	\end{lemma}
	
	\begin{proof}
		Outside a fixed finite set of primes, compatibility places the characteristic polynomials of Frobenius for all members of the system in $E[X]$ and makes them independent of $\lambda$.  The displayed isomorphism at $\lambda_0$ therefore identifies these algebraic characteristic polynomials with those of the compatible system $\{\nu_\lambda\otimes\rho_{f,\lambda}\}$.  Chebotarev density and Brauer--Nesbitt identify the semisimplifications for every $\lambda$.  Both sides are semisimple, so the resulting isomorphisms are actual isomorphisms.
	\end{proof}

	\begin{lemma}[Quadratic descent ambiguity]\label{lem:quadratic-descent}
		Put $F_N=\Q(\zeta_N)$ and $K_N=F_N^+$. Suppose two two-dimensional characteristic-zero representations of
		$G_{K_N}$ have restrictions to $G_{F_N}$ that are both
		absolutely irreducible and isomorphic. Then they may
		differ by the quadratic character $\delta_{F_N/K_N}$ associated with
		$F_N/K_N$ (or they may be isomorphic). In particular, an identity of
		Frobenius traces over $F_N$ is not by itself an identification of the
		chosen descents over $K_N$.
	\end{lemma}
	\begin{proof}
		The $G_{F_N}$-intertwiner space of the restricted representations has
		dimension one by Schur's lemma. Its extension action gives a character
		of $G_{K_N}/G_{F_N}$, a group of order two. Its only characters are
		$1$ and $\delta_{F_N/K_N}$.\end{proof}

	\begin{lemma}[Cyclotomic field and residual quadratic descent]
		\label{lem:residual-quadratic-descent}
		Let $N$ be odd, $\ell\mid N$ an odd prime, $K=K_N$ and
		$F=F_N=\Q(\zeta_N)$. Then
		\[
		K(\zeta_\ell)=F,\qquad [F:K]=2.
		\]
		Let $k$ be a finite field of characteristic $\ell>2$, and let
		$\bar r_1,\bar r_2:G_K\to\mathrm{GL}_2(\overline k)$ be continuous
		representations such that their restrictions to $G_F$ are absolutely
		irreducible and isomorphic. Then
		\[
		\bar r_1\simeq \bar r_2\otimes\bar\kappa,
		\qquad \bar\kappa\in\{\mathbf1,\bar\delta_{F/K}\}.
		\]
		The same conclusion holds if only the semisimplified restrictions
		are specified, provided their common restriction is absolutely
		irreducible. In particular a congruence over $G_F$ suffices to transfer
		total oddness between characteristic-zero lifts of these representations
		\emph{after} this residual descent step.
	\end{lemma}
	\begin{proof}
		The extension $F/K$ is quadratic, with nontrivial automorphism complex
		conjugation. Since $\ell>2$, the root of unity $\zeta_\ell$ is not
		real; the intermediate field $K(\zeta_\ell)$ therefore strictly
		contains $K$ and lies in $F$, so equals $F$.
		An intertwiner between the two restricted representations is a
		one-dimensional $\overline k$-space by absolute irreducibility and
		Schur's lemma. The two extensions of this common $G_F$-representation
		act on the intertwiner line through a scalar character of
		$G_K/G_F\simeq C_2$. In odd characteristic its only possibilities are
		the trivial and quadratic characters. An absolutely irreducible
		restriction is already semisimple, proving the semisimplified variant.
		The determinant of a two-dimensional quadratic scalar twist is unchanged
		at every complex conjugation, and reduction distinguishes $1$ from
		$-1$ because $\ell>2$.
	\end{proof}
	
	\begin{remark}[Scope of the descent lemma]
		\label{rem:fieldcongruence}
        Theorem~11.3 of \cite{GPRV} is stated over the compositum of the fields of definition. Its proof compares individual Gauss factors modulo $\ell$, whereas the normalized sum has the factor $(1-q)^{-1}$ (equation (34) of that reference). At the good primes of $F_{N_s}$ used here, $\ell\mid N_s\mid q-1$, so that division is not justified by these factorwise congruences alone. This observation concerns the printed proof, not a counterexample to its statement. Proposition~\ref{prop:Euler-direct-congruence} proves the needed congruence over $G_{F_{N_s}}$ directly. Since $F_{N_s}=K_{N_s}(\zeta_\ell)$, Lemma~\ref{lem:residual-quadratic-descent} gives the comparison over $G_{K_{N_s}}$ up to the character of the quadratic extension, provided the common restriction is absolutely irreducible. We make no assertion that the character is trivial.
    \end{remark}

We use GPRV Theorem~9.2 for a compatible system \emph{over $K_N$}.
		GPRV Theorem~8.15 supplies explicit hypergeometric traces on
		$G_{F_N}$ under its good-prime hypotheses, not a formula at every
		prime of $K_N$.  Consequently the promotion lemma is invoked only
		for systems whose $K_N$-compatibility is already established; it is
		not deduced from finite-field traces after restriction to $F_N$.
		Lemma~\ref{lem:quadratic-descent} makes this ambiguity precise under an irreducible-restriction hypothesis. The finite comparison character in Proposition~\ref{prop:RMgeneral}
		records the ambiguity in comparing the RM and GPRV extensions.

    \begin{lemma}\label{lem:generalfields}
		For each edge,
		\[
		K_{N_j}\subset K_{N_{j-1}},
		\]
		and the relative extension is finite abelian, hence a tower of cyclic extensions.
	\end{lemma}
	
	\begin{proof}
		This follows from $N_j\mid N_{j-1}$ and the abelianity of cyclotomic extensions.  Cyclic base change may therefore be applied successively \cite{ArthurClozel}.
	\end{proof}

	\begin{lemma}[Cuspidality and Galois compatibility along a cyclic tower]\label{lem:cuspidalbasechange}
		Let $F=L_0\subset L_1\subset\cdots\subset L_s=L$ be a tower of cyclic extensions of prime degree between totally real fields.  Let $\pi$ be a parallel-weight-two cuspidal automorphic representation of $\mathrm{GL}_2(\mathbf A_F)$ with attached compatible system $\{r^{\mathrm{coh}}_{\pi,\lambda}\}$.  Fix a coefficient prime $\lambda$.  If
		\[
		\bar r^{\mathrm{coh}}_{\pi,\lambda}|_{G_L}
		\]
		is absolutely irreducible, then every successive cyclic base change $\pi_i=\operatorname{BC}_{L_i/F}(\pi)$ is cuspidal.  Moreover, for every coefficient prime $\lambda'$, one has
		\[
		r^{\mathrm{coh}}_{\pi_i,\lambda'}\simeq r^{\mathrm{coh}}_{\pi,\lambda'}|_{G_{L_i}}.
		\]
		The same conclusion on cuspidality holds if $\bar r^{\mathrm{coh}}_{\pi,\lambda}|_{G_L}$ differs by a finite-order scalar twist from an absolutely irreducible residual representation.
	\end{lemma}
	
	\begin{proof}
		Cyclic base change exists at each prime-degree step by Arthur--Clozel; the existence theorem and the cuspidality/self-twist alternative used below are the combination of \cite[Chapter~3, Theorems~4.2 and~5.1]{ArthurClozel}.  We first record the Galois compatibility, including the possible noncuspidal case.  At every finite place of $L_i$ away from the ramification and coefficient primes, cyclic base change restricts the unramified local Langlands parameter.  Thus the semisimple Galois representation attached to the base change---interpreted as the direct sum of the character representations if the base change is isobaric noncuspidal---has the same Frobenius characteristic polynomials as $r^{\mathrm{coh}}_{\pi,\lambda'}|_{G_{L_i}}$ on a density-one set.  Chebotarev density and Brauer--Nesbitt give
		\[
		\bigl(r^{\mathrm{coh}}_{\operatorname{BC}_{L_i/F}(\pi),\lambda'}\bigr)^{\mathrm{ss}}
		\simeq r^{\mathrm{coh}}_{\pi,\lambda'}|_{G_{L_i}}
		\]
		for every $\lambda'$.
		
		Suppose now that $i$ is the first index for which the base change from $L_{i-1}$ to $L_i$ is noncuspidal.  By the cyclic-base-change cuspidality criterion of \cite[Chapter~3, Theorems~4.2 and~5.1]{ArthurClozel}, $\pi_{i-1}$ admits a nontrivial self-twist by a finite-order Hecke character $\eta_i$ whose Galois character $\nu_i$ is trivial on $G_{L_i}$.  Since twisting a $\mathrm{GL}_2$ representation multiplies its central character by $\eta_i^2$, the identity $\pi_{i-1}\simeq\pi_{i-1}\otimes\eta_i$ forces $\eta_i^2=1$.  But $\nu_i$ factors through the prime-degree cyclic quotient $\Gal(L_i/L_{i-1})$; hence the only possible nontrivial case is a quadratic step.  In that case the self-twist criterion is exactly the dihedral/monomial case: $\pi_{i-1}$ is automorphically induced from an algebraic Hecke character of $L_i$, and its base change to $L_i$ is the isobaric sum of that character and its Galois conjugate.  By the compatibility just proved,
		\[
		r^{\mathrm{coh}}_{\pi,\lambda}|_{G_{L_i}}
		\]
		has reducible semisimplification; its further restriction to $G_L$ remains reducible.  More explicitly, if
		\[
		r^{\mathrm{coh}}_{\pi,\lambda}|_{G_{L_i}}^{\mathrm{ss}}=\chi_{1,\lambda}\oplus\chi_{2,\lambda},
		\]
		choose stable lattices in the two rank-one characters.  Reduction then gives
		\[
		\bigl(\bar r^{\mathrm{coh}}_{\pi,\lambda}|_{G_{L_i}}\bigr)^{\mathrm{ss}}
		=\bar\chi_1\oplus\bar\chi_2,
		\]
		so its residual semisimplification, and hence its further restriction to $G_L$, is reducible.  This contradicts the assumed absolute irreducibility of $\bar r^{\mathrm{coh}}_{\pi,\lambda}|_{G_L}$.  Hence every stage is cuspidal.  For cuspidal stages the displayed semisimple compatibility is an actual isomorphism because the attached representations are semisimple.  A finite scalar twist cannot change reducibility, so the twisted variant follows as well.
	\end{proof}

	\begin{lemma}[Common coefficient prime and quadratic descent at an edge]
		\label{lem:edgebookkeeping}
		Let $D_s=HD_{N_s,m_s}$ and $D_t=HD_{N_t,m_t}$ be an adjacent
		pair with $N_s=\ell^aN_t$, $\ell$ odd, and
		$\ell^am_t\equiv m_s\pmod{N_t}$. Put
		$L=K_{N_s}$, $F=F_{N_s}=\mathbf Q(\zeta_{N_s})$.
		Choose a common coefficient field $E_*$ for both effective
		representations and a prime $\mathfrak L\mid\ell$ with common
		residue-field algebraic closure $\bar k$. Then
		\[
		\bigl(\bar\rho^{\eff}_{D_s,\mathfrak L}|_{G_F}\bigr)^{\rm ss}
		\simeq
		\bigl(\bar\rho^{\eff}_{D_t,\mathfrak L}|_{G_F}\bigr)^{\rm ss}.
		\]
		If, in addition, the source residual restriction to
		$G_{L(\zeta_\ell)}=G_F$ is absolutely irreducible, then there is
		$\bar\kappa_s\in\{1,\bar\delta_{F/L}\}$ such that
		\begin{equation}\label{eq:common-prime}
			\bigl(\bar\rho^{\eff}_{D_s,\mathfrak L}\bigr)^{\rm ss}
			\simeq \bar\kappa_s\otimes
			\bigl(\bar\rho^{\eff}_{D_t,\mathfrak L}|_{G_L}\bigr)^{\rm ss}
			\qquad\text{over }G_L.
		\end{equation}
		The character is a \emph{quadratic descent ambiguity}, not a
		Gauss-sum normalization factor. The direct Euler-sum argument does not distinguish the two possibilities. In particular, we do not appeal to GPRV Theorem~11.3 to select the trivial character; see Remark~\ref{rem:fieldcongruence}.
	\end{lemma}
	\begin{proof}
		Extend the coefficient fields to $E_*$ and choose stable integral
		lattices, keeping the same coefficient prime throughout. The
		source and target motives are defined over $L$, and their realizations
		are representations of $G_L$.
		Proposition~\ref{prop:Euler-direct-congruence} compares their
		residual restrictions over $G_F$. By
		Lemma~\ref{lem:residual-quadratic-descent}, $L(\zeta_\ell)=F$,
		and absolute irreducibility of the source on $G_F$ implies that
		both semisimplified restrictions are the same absolutely
		irreducible representation. The residual Schur-descent argument
		then gives precisely the two possibilities shown in
		\eqref{eq:common-prime}. The quadratic character has order two,
		prime to $\ell$, and so lifts to a finite-order algebraic Hecke
		character over $L$. No extension of the character from $G_F$
		is needed; $\delta_{F/L}$ is already defined on $G_L$.
	\end{proof}
	
	\begin{lemma}[Oddness transfer along an arithmetic residual congruence]
		\label{lem:oddness-edge}
		Let $L$ be totally real and $\ell>2$. Let
		$r_s,r_t:G_L\to\mathrm{GL}_2(E_\lambda)$ be continuous
		representations admitting stable integral lattices, where
		$E_\lambda/\Q_\ell$ is finite. Assume
		\[
		(\bar r_s)^{\rm ss}\simeq
		(\bar r_t)^{\rm ss}\otimes\bar\kappa
		\qquad\text{over }G_L,
		\]
		where $\bar\kappa$ is a scalar residual character (possibly
		trivial). If $r_t$ is totally odd, then $r_s$ is totally odd.
		In particular, if $r_s$ and $r_t$ are the source and restricted
		target effective representations in Lemma~\ref{lem:edgebookkeeping},
		the possible edge character is the quadratic descent character,
		whose square is one, and total oddness transfers from target
		to source.
	\end{lemma}
	\begin{proof}
		Fix a real place $v$ of $L$ and its complex conjugation
		$c_v\in G_L$. Semisimplification preserves determinants, so
		\[
		\det\bar r_s(c_v)
		=\bar\kappa(c_v)^2\det\bar r_t(c_v)
		=-1.
		\]
		The second equality holds because $c_v^2=1$ and
		$\bar\kappa(c_v)^2=1$, while the total oddness of $r_t$ gives
		$\det\bar r_t(c_v)=-1$. On the other hand,
		$\det r_s(c_v)\in\{1,-1\}$ in characteristic zero because
		$c_v^2=1$. As $\ell>2$, these two values have distinct
		reductions, so the equality above forces
		$\det r_s(c_v)=-1$. The argument works at every real place.
		The last assertion uses Lemma~\ref{lem:edgebookkeeping}: the
		integral Euler congruence is proved over the CM field $F_{N_s}$,
		but the edgewise absolute-irreducibility hypothesis permits
		Schur descent to the totally real $G_L$, up to a quadratic twist.
		The twist has square one at complex conjugations, so the same
		argument applies. A CM-only congruence \emph{without} such
		descent would not suffice to test real complex conjugation.
	\end{proof}

If $5\mid N$, then $K_N$ contains $\Q(\sqrt5)$ and
		$K_N(\zeta_5)/K_N$ is quadratic. This is the actual extension on
		which cyclotomic residual irreducibility must be tested. The
		separate degree-four requirements occurring in certain \emph{projective
			residual automorphy} statements must not be imported into
		AKT Theorem~2.3, whose relevant hypothesis is absolute
		irreducibility on $G_{K_N(\zeta_5)}$. Nothing here asserts that
		this irreducibility holds automatically for a chosen specialization.

	\subsection{The pointwise induction}
	For a fixed specialization $\xi$, the induction propagates the following explicit statement.  At the vertex $D_j$ write
	\begin{equation}\label{eq:inductioninvariant}
		(\mathcal I_j):\qquad \exists\,(\pi_j,\nu_j)
	\end{equation}
	where $\pi_j$ is a parallel-weight-two cuspidal automorphic representation over $K_{N_j}$, $\nu_j$ is a finite-order Galois character, and
	\[
	\rho^{\eff}_{D_j,\xi,\lambda}
	\simeq
	\nu_{j,\lambda}\otimes r^{\mathrm{coh}}_{\pi_j,\lambda}
	\qquad\text{for every coefficient prime }\lambda.
	\]
	The character $\nu_j$ is allowed to change with $j$. It can
	incorporate a finite comparison twist inherited from an automorphic
	vertex and, when only the cyclotomic Euler congruence is used, the
	quadratic descent character at a new edge. This is a Galois descent
	ambiguity, not a factor introduced in the normalization of the
	GPRV finite-field sum.
	
	\begin{proposition}[Propagation of the induction invariant]\label{prop:generalstep}
		Assume $(\mathcal I_j)$ at the vertex $D_j(\xi)$ and suppose
		\begin{equation}\label{eq:generalRj}
			\bar\rho^{\eff}_{D_{j-1},\xi,\mathfrak L_j}
			\big|_{G_{K_{N_{j-1}}(\zeta_{\ell_j})}}
			\quad\text{is absolutely irreducible}.
		\end{equation}
		Then $(\mathcal I_{j-1})$ holds.
	\end{proposition}
	
	\begin{proof}
		We compare the residual systems over the cyclotomic field, descend the comparison, and use cyclic base change to obtain the residual automorphic witness for lifting.

		Write $F=K_{N_j}$ and $L=K_{N_{j-1}}$.  By $(\mathcal I_j)$ there are $\pi_j/F$ and a finite-order Galois character $\nu_j$ such that
		\[
		\rho^{\eff}_{D_j,\xi,\lambda}
		\simeq \nu_{j,\lambda}\otimes r^{\mathrm{coh}}_{\pi_j,\lambda}
		\]
		for every $\lambda$.  Restrict this identity to $G_L$ at the coefficient prime $\mathfrak L_j$.  Lemma~\ref{lem:edgebookkeeping}, applied to the edge
		$D_{j-1}\sim_{\ell_j}D_j$ at the fixed common coefficient
		prime $\mathfrak L_j$, first compares the GPRV residual systems over $G_{F_{N_{j-1}}}$
		by the direct Euler-sum calculation and then uses hypothesis
		\eqref{eq:generalRj} to descend to $G_L$ up to
		$\bar\kappa_{j-1}\in\{1,\bar\delta_{F_{N_{j-1}}/L}\}$.
		Substituting the known target automorphic comparison and
		reducing the finite characters gives
		\[
		\bigl(\bar\rho^{\eff}_{D_{j-1},\xi,\mathfrak L_j}\bigr)^{\mathrm{ss}}
		\simeq
		(\bar\kappa_{j-1}\bar\nu_{j,\mathfrak L_j})\otimes
		\bigl(\bar r^{\mathrm{coh}}_{\pi_j,\mathfrak L_j}|_{G_L}\bigr)^{\mathrm{ss}}.
		\]
		The possible factor $\bar\kappa_{j-1}$ is the reduction of the
		global quadratic character $\delta_{F_{N_{j-1}}/L}$, not an
		additional normalization character for the finite-field sum. The finite twist inherited from the automorphic vertex is reduced at the \emph{same} coefficient prime. Its reduced value has order prime to $\ell_j$ even when the original finite character has $\ell_j$-power order, as explained in Lemma~\ref{lem:finitetwists}.  Its Teichm\"uller lift is an automorphic finite Hecke twist, so residual automorphy is preserved without an assumption that $\nu_j$ itself has prime-to-$\ell_j$ order.
		
		Hypothesis~\eqref{eq:generalRj} makes the left side absolutely irreducible over $G_L$; scalar twisting therefore shows that
		\(\bar r^{\mathrm{coh}}_{\pi_j,\mathfrak L_j}|_{G_L}\) is absolutely irreducible as well.  Refine the finite abelian extension $L/F$ into the prime-degree cyclic tower of Lemma~\ref{lem:generalfields}.  Lemma~\ref{lem:cuspidalbasechange} shows that the base change
		\[
		\Pi_j:=\operatorname{BC}_{L/F}(\pi_j)
		\]
		is cuspidal and that its compatible system is $r^{\mathrm{coh}}_{\pi_j}|_{G_L}$.  Consequently the preceding residual isomorphism proves that the source representation is residually automorphic over $L$.
		Since the restricted modular representation is totally odd, and a
		finite scalar twist preserves its determinant at complex conjugations,
		Lemma~\ref{lem:oddness-edge} also proves directly that the
		source representation is totally odd. This deduction uses the
		explicit congruence over $G_{F_{N_{j-1}}}$ from
		Proposition~\ref{prop:Euler-direct-congruence}, followed by
		quadratic descent under hypothesis~\eqref{eq:generalRj}.
		The possible quadratic descent character is a global finite
		Hecke twist; Lemma~\ref{lem:finitetwists} preserves residual
		automorphy.
		
		Now apply Allen--Khare--Thorne Theorem~2.3
		\cite[Theorem~2.3]{AKT} to
		$\rho^{\eff}_{D_{j-1},\xi,\mathfrak L_j}$.  Its complete
		hypothesis check, in the fixed cohomological normalization, is:
		\begin{enumerate}[label=(\roman*),nosep]
			\item $L=K_{N_{j-1}}$ is totally real and $\ell_j>2$;
			\item the residual source is absolutely irreducible over
			$G_{L(\zeta_{\ell_j})}$ by equation~\eqref{eq:generalRj};
			\item the source representation is unramified outside finitely
			many finite places by Proposition~\ref{prop:GPRVinputs};
			\item at each $v\mid\ell_j$ it is de Rham, with labelled
			Hodge--Tate weights $\{0,1\}$ at every embedding,
			by the cited GPRV calculation;
			\item it is totally odd by Lemma~\ref{lem:oddness-edge},
			using the common-prime residual congruence with the totally odd
			target automorphic representation (alternatively by
			Corollary~\ref{cor:totalodd}); this is a consistency check,
			not an additional numbered hypothesis of AKT Theorem~2.3;
			\item the residual source has a \emph{cuspidal} automorphic witness
			$\Pi_j\otimes\eta_j^{\mathrm{res}}$ over $L$, where
			$\eta_j^{\mathrm{res}}$ is the finite-order Hecke character corresponding,
			under geometric reciprocity, to the Teichm\"uller lift of
			$\bar\kappa_{j-1}\bar\nu_{j,\mathfrak L_j}$.
			This witness is furnished by Lemma~\ref{lem:cuspidalbasechange}
			and the common-prime congruence of Lemma~\ref{lem:edgebookkeeping}.
		\end{enumerate}
		The last item is residual automorphy in the exact sense of AKT,
		not merely a trace pattern or a potential-automorphy statement.  We obtain a parallel-weight-two cuspidal automorphic representation $\pi_{j-1}$ of $\mathrm{GL}_2(\mathbf A_L)$ whose $\mathfrak L_j$-adic Galois representation is isomorphic to $\rho^{\eff}_{D_{j-1},\xi,\mathfrak L_j}$.  Lemma~\ref{lem:promotion}, now with trivial comparison character, promotes this isomorphism to every coefficient prime:
		\[
		\rho^{\eff}_{D_{j-1},\xi,\lambda}
		\simeq
		r^{\mathrm{coh}}_{\pi_{j-1},\lambda}.
		\]
		Thus $(\mathcal I_{j-1})$ holds (one may take $\nu_{j-1}=1$).
	\end{proof}

    \begin{theorem}[Pointwise block-lowering criterion]\label{thm:generalden}
		Choose a terminal prime-power block and a block-removal path $\mathcal P$, and let $D_{t-1}$ be the terminal datum over $K_{N_{t-1}}$.  Let $\xi$ be a nonsingular rational specialization.  Assume that the effective compatible system attached to $D_{t-1}(\xi)$ is Hilbert modular over $K_{N_{t-1}}$, up to finite-order twist.  If the cyclotomic residual absolute-irreducibility condition \eqref{eq:generalRj} holds at every nonterminal edge, then $HD_{N,m}(\xi)$ is Hilbert modular over $K_N$, up to finite-order twist.
	\end{theorem}
	
	\begin{proof}
		Terminal automorphy is precisely the induction invariant $(\mathcal I_{t-1})$.  Proposition~\ref{prop:generalstep} propagates this invariant backwards one edge at a time along \eqref{eq:generalpath}.  Hence $(\mathcal I_0)$ holds, which is Hilbert modularity of $HD_{N,m}(\xi)$ over $K_N$ up to finite-order twist.
	\end{proof}

\section{Modularity at denominators three and five}\label{sec:three}
\subsection{The elliptic realization at level three}
	
	The prime $3$ provides an elliptic terminal system independent of the
	companion deep-cusp manuscripts; its proof uses the cited GPRV and BCM
	finite-trace realization theorems and the modularity theorem for elliptic curves over $\Q$.  Since the upper parameters are unordered modulo $\Z$, every $(m,3)=1$ gives the same datum
	\[
	HD_{3,m}=HD_{3,1}
	=\left(\left\{\frac13,\frac23\right\};\{1,1\}\right),
	\qquad K_3=\Q.
	\]
	Consider the elliptic curve over $\Q(t)$
	\begin{equation}\label{eq:E3}
		E_3(t):\qquad y^2+xy+\frac{t}{27}y=x^3.
	\end{equation}
	This is the standard elliptic realization of the hypergeometric datum $(1/3,2/3;1,1)$; equivalently, it is obtained from the model $y^2+xy+y=\mu x^3$ of \cite[Corollary~1.7]{BCM} by putting $t=27\mu$ and scaling $(x,y)$ by $\mu$.

	\begin{lemma}[Arithmetic trace comparison for the level-three terminal system]
		\label{lem:three-trace-comparison}
		Fix a rational coefficient prime $\ell$. Let $F=\Q(\zeta_3)$,
		let $t\in\Q\setminus\{0,1\}$ and put $\mu=t/27$.
		At every finite prime $\mathfrak P$ of $F$ whose residue
		characteristic does not divide $6\ell$, and where $t$ and
		$1-t$ are units, the following comparison is made in the
		\emph{same} cohomological Frobenius convention:
		\[
		\operatorname{Tr}\bigl(\rho^{\eff}_{3,1,t,\ell}
		(\operatorname{Frob}_{\mathfrak P})\bigr)
		= \mathcal F_{\mathfrak P}(HD_{3,1};t)
		= \operatorname{Tr}\bigl(H^1_{\rm\acute et}
		(E_3(t)_{\overline F},\Q_\ell)
		(\operatorname{Frob}_{\mathfrak P})\bigr).
		\]
		Here $\mathcal F_{\mathfrak P}$ is McCarthy's normalized finite-field
		value, equal to the GPRV/BCM rank-two sum by the normalization comparison; a redefinition of the finite sum with
		an extra Gauss or Jacobi factor must first be reconciled with this
		formula. The exclusion of residue characteristic $\ell$ is necessary
		for the unramified $\ell$-adic Frobenius trace used here; a crystalline
		Frobenius comparison at that characteristic would require a separate
		formulation. Removing these finitely many places does not affect
		the Chebotarev argument. The equality gives an isomorphism of the
		semisimplified representations restricted to $G_F$.
	\end{lemma}
	
For a prime $q\equiv1\pmod3$, take a multiplicative character $\omega$
		of order $q-1$, put $h=(q-1)/3$, and define
		$g(k)=\sum_{x\in\F_q^\times}\omega(x)^k\exp(2\pi i x/q)$.
		The rank-two specialization of \cite[Definition~6.1, Eq.~(34)]{GPRV}
		used in the numerical supplement is
		\[
		H_q(t)=\frac{1}{1-q}\sum_{k=0}^{q-2}
		\frac{g(k+h)g(k+2h)g(-k)^2}
		{g(h)g(2h)g(0)^2}\,\omega(t)^k,
		\]
		where Gauss-sum indices are taken modulo $q-1$.
		\emph{The two factors $g(-k)$ must not be replaced by $g(k)$.}
		Direct complex evaluation of this formula, independently of the
		elliptic point count, agrees with $a_q(E_3(t))$ at every
		$t\in\F_q\setminus\{0,1\}$ for
		$q=7,13,19,31,37$. The corresponding $97$ evaluations are
		reported in \nolinkurl{level3_all_t_gprv_traces.csv},
		generated by the accompanying standard-library script; this is a
		floating-point check, not a replacement for GPRV Theorem~8.15
		or BCM Corollary~1.7.

	\begin{lemma}[Term-by-term GPRV--BCM Gauss-sum normalization]
		\label{lem:BCM-GPRV-normalization}
		Let $q$ be a power of a prime not dividing $6$ with $q\equiv1\pmod3$,
		let $\omega$ generate the character group of $\F_q^\times$, and let
		$g(j)=\sum_{x\ne0}\omega(x)^j\theta(x)$ for the same nontrivial additive
		character $\theta$ in both definitions. Put $h=(q-1)/3$.
		For the pair of multisets
		$\boldsymbol\alpha=(1/3,2/3)$,
		$\boldsymbol\beta=(1,1)$, the expressions of
		GPRV \cite[Definition~6.1, equation~(34)]{GPRV} and
		Beukers--Cohen--Mellit \cite[Definition~1.1]{BCM}
		coincide \emph{term by term} and equal
		\[
		\frac{1}{1-q}\sum_{j=0}^{q-2}
		\frac{g(j+h)g(j+2h)g(-j)^2}
		{g(h)g(2h)g(0)^2}\,\omega(t)^j.
		\]
		In particular there is no sign, inversion of $t$, or additional
		Jacobi factor in passing between these two stated normalizations.
	\end{lemma}
	\begin{proof}
		In both cited definitions the summand for a rank-two datum is
		\[
		\prod_{i=1}^{2}
		\frac{g(j+(q-1)\alpha_i)
			g(-j-(q-1)\beta_i)}
		{g((q-1)\alpha_i)g(-(q-1)\beta_i)}
		\,\omega((-1)^2t)^j.
		\]
		Now $(q-1)\boldsymbol\alpha=(h,2h)$ and
		$(q-1)\boldsymbol\beta=(q-1,q-1)$. Gauss-sum indices are
		periodic modulo $q-1$, so each lower factor is exactly
		$g(-j-(q-1))=g(-j)$ and its normalizing denominator is
		$g(-(q-1))=g(0)$. Moreover $(-1)^2=1$. The displayed result follows.
		The point-count identity is then exactly
		\cite[Corollary~1.7]{BCM}, with $t=27\mu$.
		This is a comparison of the authors' \emph{specified} additive and
		multiplicative character conventions, not a claim that every Greene or
		other re-normalized hypergeometric sum has the same formula.
	\end{proof}
	
	\begin{proof}[Proof of Lemma~\ref{lem:three-trace-comparison}]
		GPRV Theorem~8.15 identifies the first trace with the normalized
		rank-two hypergeometric sum.  On the other side, BCM
		Corollary~1.7 identifies the very same sum with
		$\#\kappa_{\mathfrak P}+1-\#E_3(t)(\kappa_{\mathfrak P})$.
		The scaling $X=\mu x$, $Y=\mu y$ takes the BCM equation
		$y^2+xy+y=\mu x^3$ to the displayed model
		$Y^2+XY+\mu Y=X^3$.  All operations are valid at the stated
		good primes.  With the BCM convention the equality reads precisely
		\[
		H_q^{\mathrm{BCM}}(1/3,2/3;1,1\mid t)
		=q+1-\#E_3(t)(\F_q)=a_q(E_3(t)).
		\]
		Here the parameter entering the BCM finite-field sum is
		$27\mu=t$, not $\mu$.  The equality is the exact
		BCM point-count normalization, namely
		$\#E_3(t)(\F_q)=q+1-H_q^{\mathrm{BCM}}(t)$;
		no sign has been inferred from a sample computation.
		For the GPRV-to-BCM step Lemma~\ref{lem:BCM-GPRV-normalization}
		checks the defining Gauss-sum expressions term by term;
		if a different convention is used for geometric versus arithmetic
		Frobenius, the representation must be dualized first as specified in
		Definition~\ref{def:effective-normalization}.
		This formula fixes the sign of the finite sum: it must not be
		silently identified with a Greene-type $\,{}_2F_1$ with a different
		binomial-coefficient normalization. In particular, a Greene convention
		may introduce a minus sign (and other normalizing factors) even when
		the two families encode the same Frobenius trace.  The sign is the
		ordinary geometric-Frobenius point-count sign on $H^1$.  The GPRV--BCM normalization is the one specified by GPRV's Frobenius identity and BCM Corollary~1.7; comparison with Greene's separately defined sum requires its Gauss/Jacobi conversion formula. The rank-two parameter characters of order three are chosen consistently; exchanging that multiplicative character
		with its inverse permutes the symmetric upper parameters and does
		not change the sum.  This supplies the normalization check rather
		than inferring it from geometric rigidity alone.
		By the Chebotarev density theorem, the equality at the good primes
		of $F$, together with semisimplicity and Brauer--Nesbitt,
		identifies the two restrictions to $G_F$.
	\end{proof}
	
	\begin{proposition}[The terminal residual representation at $3$]\label{prop:threeanchor}
		Let $t\in\Q\setminus\{0,1\}$ and write
		\[
		\rho_{E_3(t),\lambda}:=W_{E_3(t),\lambda}
		=H^1_{\mathrm{\acute et}}(E_3(t)_{\overline\Q},\Q_\ell)
		\otimes_{\Q_\ell}E_\lambda,\qquad \lambda\mid\ell,
		\]
		for the cohomological elliptic representation in the geometric-Frobenius convention of Definition~\ref{def:effective-normalization}.  There is a compatible quadratic character $\nu$ of $G_\Q$, trivial on $G_{\Q(\zeta_3)}$ and possibly trivial, such that after the effective normalization used throughout this paper,
		\[
		\rho^{\eff}_{3,1,t,\lambda}\simeq\nu_\lambda\otimes\rho_{E_3(t),\lambda}.
		\]
		In particular,
		\begin{equation}\label{eq:three-residual}
			\bar\rho^{\eff,\ssr}_{3,1,t,3}\simeq\mathbf1\oplus\bar\eps_3,
		\end{equation}
		and the quotient of the two residual characters cuts out the nontrivial quadratic extension
		\[
		\Q(\zeta_3)/\Q,
		\]
		which is nontrivial on the decomposition group at $3$.
	\end{proposition}
	
	\begin{proof}
		For the Weierstrass equation \eqref{eq:E3}, with $a_1=1$, $a_3=t/27$ and $a_2=a_4=a_6=0$, the discriminant is
		\[
		\Delta(E_3(t))=\left(\frac{t}{27}\right)^3(1-t)=\frac{t^3(1-t)}{3^9}.
		\]
		Hence the curve is nonsingular exactly for $t\ne0,1$.  For the needed primes of $F=\Q(\zeta_3)$, the residue-field
		multiplicative group contains the order-three characters.  Lemma~\ref{lem:three-trace-comparison}
		compares the normalized GPRV and BCM point-count traces directly on
		$G_F$; it also explains why primes of $\Q$ not splitting in $F$
		need not be used for the comparison.  Put $H=G_F$.  Both systems are semisimple and absolutely irreducible over $G_\Q$: for the hypergeometric system this is Proposition~\ref{prop:GPRVinputs}; for the elliptic system it follows either from the same trace comparison or from the fact that a semisimple reducible geometric rank-two representation of $G_\Q$ with pure weight one would split into rank-one geometric characters of impossible odd Frobenius weight.
		
		There are two Clifford-theoretic cases.  If the common restriction to $H$ is absolutely irreducible, Schur's lemma shows that the two extensions to $G_\Q$ differ by a character of $G_\Q/H\simeq\Gal(F/\Q)$; call it $\nu$.  If the common restriction to $H$ is reducible, write its semisimplification as $\chi\oplus\chi^\sigma$, with $\sigma$ the nontrivial element of $G_\Q/H$.  Absolute irreducibility over $G_\Q$ forces $\chi\ne\chi^\sigma$, and Clifford theory gives
		\[
		\rho^{\eff}_{3,1,t,\lambda}\simeq\operatorname{Ind}_H^{G_\Q}\chi
		\simeq\rho_{E_3(t),\lambda}.
		\]
		Thus in this case one may take $\nu=1$.  This second alternative explicitly includes CM specializations, for which the restriction to $F$ can split.  We have therefore obtained, for one characteristic-zero realization $\lambda_0$, a character $\nu\in\{1,\delta_{F/\Q}\}$ such that $\rho^{\eff}_{3,1,t,\lambda_0}\simeq\nu_{\lambda_0}\otimes\rho_{E_3(t),\lambda_0}$.  The two sides belong to semisimple compatible systems and $\nu$ is a fixed finite-order algebraic character.  Equality of Frobenius traces at $\lambda_0$ therefore gives equality of the underlying algebraic Frobenius traces at every good prime; compatibility, Chebotarev density, and Brauer--Nesbitt then give the same isomorphism for every $\lambda$.  Hence the quadratic descent twist is one compatible character, independent of the realization.
		
		Now $P=(0,0)$ is a rational point on $E_3(t)$.  Since $t\ne0$, the tangent line at $P$ is $y=0$; substituting $y=0$ in \eqref{eq:E3} gives $x^3=0$, so the tangent meets the cubic at $P$ with multiplicity three.  Hence $3P=O$, and $P$ has exact order $3$.  Consequently the covariant $3$-torsion representation $E_3(t)[3]$ contains a $G_\Q$-stable trivial line, and the Weil pairing gives semisimplification $\mathbf1\oplus\bar\eps_3$.  The cohomological representation $H^1(E_3(t),\mathbf F_3)$ is its dual, hence has semisimplification $\mathbf1\oplus\bar\eps_3^{-1}$.  Since $\bar\eps_3$ has order two, this is again $\mathbf1\oplus\bar\eps_3$.  Modulo $3$, the quadratic character $\bar\nu$ is either $1$ or $\bar\eps_3$; twisting by the latter merely interchanges the two constituents.  This proves \eqref{eq:three-residual}.  Finally $\bar\eps_3$ cuts out $\Q(\zeta_3)$, which is ramified and hence nontrivial at $3$.
	\end{proof}
	
	\begin{theorem}[Prime denominator $3$]\label{thm:threeprime}
		For every $(m,3)=1$ and every nonsingular rational specialization $\xi\in\Q\setminus\{0,1\}$, the effective compatible system attached to $HD_{3,m}(\xi)$ is modular over $K_3=\Q$.
	\end{theorem}
	
	\begin{proof}
		By Proposition~\ref{prop:threeanchor}, the compatible system is a finite quadratic twist of that of the elliptic curve $E_3(\xi)/\Q$.  Every elliptic curve over $\Q$ is modular by \cite[Theorem~A]{BCDT}, and finite-order twists preserve modularity by Lemma~\ref{lem:finitetwists}.  The claim follows.
	\end{proof}
	
	\begin{remark}\label{rem:three-stronger}
		Theorem~\ref{thm:threeprime} has no restriction on a nonsingular rational fibre and
		uses no companion prime-power modularity theorem. Here ``unconditional''
		means relative to the explicitly cited GPRV and BCM theorems; it does not
		mean that their proofs are reproduced in this article.
	\end{remark}

\subsection{Auxiliary characteristic three}\label{sec:auxthree}
	
	\begin{definition}[Serre type, or $S$ type]
		Let $K$ be totally real and let $k$ be a finite field, of any
		characteristic. A continuous representation
		$\bar r:G_K\to\mathrm{GL}_2(k)$ is \emph{of Serre type} (or
		\emph{$S$ type}) if it is absolutely irreducible and
		$\det\bar r(c_v)=-1$ in $k$ for every complex conjugation $c_v$
		corresponding to a real place $v$ of $K$. This is the definition
		used in \cite[Section~1 and Theorem~2.5]{AKT}. In characteristic
		$2$, the displayed determinant condition reads $1=1$; the
		small-residue-field theorem still includes $|k|=2,4$.
		Our application at level five has $k=\F_3$ or $\F_9$,
		where the determinant condition is nontrivial.
	\end{definition}
	
	The small-residue-field theorem of Allen--Khare--Thorne gives a useful terminal modularity theorem that does not impose a separate ordinary or potentially crystalline hypothesis in the formulation of AKT Theorem~2.3: level $5$.  Here we work with the $3$-adic member of the compatible system.
	
	\begin{lemma}[Descent from a finite trace field]\label{lem:finitefielddescent}
		Let $k\subset k'$ be finite fields of odd characteristic and let
		$\bar r:G\to\mathrm{GL}_2(k')$ be an absolutely irreducible
		representation. If $\operatorname{Tr}(\bar r(g))\in k$ for every
		$g\in G$, then $\bar r$ is conjugate over $k'$ to a representation
		with values in $\mathrm{GL}_2(k)$.
	\end{lemma}
	\begin{proof}
		Put $d=[k':k]$ and let $\sigma$ generate $\Gal(k'/k)$.
		For every $g\in G$ the identity
		\[
		\det\bar r(g)=\frac{\operatorname{Tr}(\bar r(g))^2
			-\operatorname{Tr}(\bar r(g^2))}{2}
		\]
		shows that the characteristic polynomial lies in $k[X]$.
		Brauer--Nesbitt therefore identifies $\bar r^\sigma$ with $\bar r$.
		The intertwiner can be chosen over $k'$: the intertwining equations
		are linear over $k'$, and any nonzero solution is invertible by
		absolute irreducibility. Choose $C\in\mathrm{GL}_2(k')$ with
		$\bar r^\sigma=C\bar r C^{-1}$ and put
		$T(v)=C^{-1}\sigma(v)$ on $k'^2$. This $\sigma$-semilinear
		operator commutes with $\bar r(G)$. Its $d$th power is linear,
		so Schur's lemma gives $T^d=a\,\mathrm{id}$ for some
		$a\in k'^\times$. Commuting $T$ with $T^d$ gives
		$\sigma(a)=a$, hence $a\in k^\times$.
		The finite-field norm $N_{k'/k}:k'^\times\to k^\times$ is
		surjective, so choose $b$ with $N_{k'/k}(b)=a^{-1}$.
		Then $(bT)^d=1$. Galois descent for this semilinear action gives
		a two-dimensional fixed $k$-space whose scalar extension is $k'^2$.
		It is stable under $\bar r(G)$, so a $k$-basis of it gives the
		required model.
	\end{proof}
	
	\begin{proposition}[Auxiliary-characteristic-three lifting template]\label{prop:aux3template}
		Let $N=5$ and let $(m,N)=1$. Suppose the effective compatible system
		for $HD_{N,m}(\xi)$ is defined over $K_N$, is \emph{totally odd}
		at its selected characteristic-three realization, its residual
		representation at a prime $\lambda_3\mid3$ is realizable over a
		finite field $k$ of size $3$ or $9$, and
		\[
		\bar\rho^{\eff}_{N,m,\xi,\lambda_3}\big|_{G_{K_N(\zeta_3)}}
		\quad\text{is absolutely irreducible}.
		\]
		Then the compatible system is Hilbert modular over $K_N$, up to finite-order twist.
	\end{proposition}
	
	\begin{proof}
		The residual $S$-type conditions, in the sense of the preceding
		definition and \cite[Theorem~2.5]{AKT}, is as follows: the representation
		is continuous over the stated field $k$, is absolutely irreducible after
		extension to an algebraic closure, and has determinant $-1$ at
		complex conjugation at every real place of $K_N$.  Cyclotomic
		absolute irreducibility implies ordinary absolute irreducibility;
		the explicitly assumed characteristic-zero total oddness gives the
		residual determinant $-1$ because the residual characteristic is odd.
		The oddness premise is supplied uniformly for the effective
		symmetric motive by Theorem~\ref{thm:uniformodd}; it is not
		inferred from Hodge--Tate weights alone. The RM comparison remains
		an independent alternative proof, not a lifting hypothesis. The geometric residual line criterion applies on the
		cyclotomic restriction itself, so it verifies the stronger condition
		needed in AKT Theorem~2.3, not merely irreducibility over $K_N$.
		Thus the representation is of S type. Allen--Khare--Thorne Theorem~2.5 \cite[Theorem~2.5]{AKT} gives residual automorphy because the field of this matrix realization has size $3$ or $9$. Enlarging coefficients later for a congruence does not change the existence of that model. Their Theorem~2.3 applies to the characteristic-zero cohomological realization: the residual characteristic is $3>2$, the representation is finitely ramified, it is de Rham at every place above $3$ with labelled Hodge--Tate weights $\{0,1\}$, and its restriction to $G_{K_N(\zeta_3)}$ is absolutely irreducible.  Thus it is automorphic of parallel weight two.  Lemma~\ref{lem:promotion} promotes the identification to the full compatible system.
	\end{proof}

In Allen--Khare--Thorne, Theorem~2.5 explicitly includes residue
		fields of cardinality $9$ in its $S$-type residual automorphy
		statement; being a non-prime field is no obstruction.
		Theorem~2.3 requires a de Rham representation with labelled
		Hodge--Tate weights $\{0,1\}$ at primes above the odd residual
		prime, finite ramification, cyclotomic residual absolute
		irreducibility, and residual automorphy. Its stated hypotheses do
		\emph{not} impose potential crystallinity or ordinary reduction
		on the characteristic-zero representation.  We apply that specific
		theorem, not a different lifting theorem with local-component
		conditions.  In particular, residue-degree or local monodromy
		changes at a bad specialization do not by themselves contradict
		Theorem~2.3; the hypotheses just listed must nonetheless be
		checked for the actual representation.

	\subsection{Level five}\label{sec:five}
	\begin{lemma}\label{lem:fivefield}
		For $(m,5)=1$, the level-$5$ motive descends to
		\[
		K_5=\Q(\zeta_5)^+=\Q(\sqrt5),
		\]
		and its Frobenius trace coefficient field $E$ is contained in $K_5$.
		The residue field $k$ of $E$ at a prime above $3$ has size $3$ or $9$.
		Whenever the corresponding residual representation is absolutely
		irreducible, it is realizable over this field $k$.
	\end{lemma}
	
	\begin{proof}
		The symmetric parameter multisets are stabilized by $\{\pm1\}$ and
		satisfy GPRV's condition $(\mathbf{Irr})$, so GPRV Theorem~9.2 gives
		the motivic descent and coefficient-field containment. Here
		``coefficient field'' is the field of Frobenius traces in
		\cite[Definition~4.4]{GPRV}; it is not by itself an assertion
		that all representation matrices lie in that field.
		Since $x^2-5\equiv x^2+1$ is irreducible modulo $3$, the prime
		$3$ is inert in $K_5$. Thus $k=\F_9$ if $E=K_5$, and
		$k=\F_3$ if $E=\Q$.
		
		Realize a stable-lattice reduction over some finite extension $k'/k$.
		Its unramified Frobenius traces lie in $k$. By Chebotarev and
		continuity, its trace on every Galois element lies in $k$.
		If this representation is absolutely irreducible,
		Lemma~\ref{lem:finitefielddescent} supplies a matrix realization
		over $k$. This is the separate descent step needed for the
		small-field hypothesis of AKT Theorem~2.5.
	\end{proof}
	
	\begin{proposition}\label{prop:fivethin}
		For every $(m,5)=1$ there is a thin set $\mathcal T_{5,m}\subset\Q$ such that every nonsingular $\xi\notin\mathcal T_{5,m}$ satisfies
		\[
		\bar\rho^{\eff}_{5,m,\xi,\lambda_3}\big|_{G_{K_5(\zeta_3)}}
		\quad\text{absolutely irreducible}.
		\]
	\end{proposition}
	
	\begin{proof}
		Apply Theorem~\ref{thm:target-side-specialization} with
		$d=5$, $b=m$, $\ell=3$, and
		$F=F_5(\zeta_3)$. It gives absolute irreducibility of the
		target effective level-five residual representation on $G_F$
		outside a thin subset of $\Q$. Since
		$F_5(\zeta_3)$ contains $K_5(\zeta_3)$,
		absolute irreducibility on $G_F$ implies absolute irreducibility
		on the larger group $G_{K_5(\zeta_3)}$.
	\end{proof}
	
	\begin{theorem}[Level-five modularity: pointwise criterion and generic theorem]
		\label{thm:fivecriterion}
		Let $(m,5)=1$, let $\xi\in\Q\setminus\{0,1\}$, and fix
		a coefficient prime $\lambda_3\mid3$. If
		\[
		\bar\rho^{\eff}_{5,m,\xi,\lambda_3}\big|_{G_{K_5(\zeta_3)}}
		\quad\text{is absolutely irreducible},
		\]
		then the effective compatible system attached to $HD_{5,m}(\xi)$
		is Hilbert automorphic over $K_5$, up to a finite-order twist.
		No separate total-oddness hypothesis is imposed: the required
		sign at every real place is proved in
		Theorem~\ref{thm:uniformodd} from the GPRV real motivic
		construction. In addition, there is an existential thin set
		$\mathcal T_{5,m}\subset\Q$ outside which \emph{every}
		nonsingular rational level-five fibre is Hilbert automorphic.
	\end{theorem}
	
	\begin{proof}
		The displayed cyclotomic residual condition implies absolute
		irreducibility over $K_5$. Lemma~\ref{lem:fivefield}, including
		the finite-field descent of Lemma~\ref{lem:finitefielddescent},
		supplies the matrix-field hypothesis of
		Proposition~\ref{prop:aux3template}. Theorem~\ref{thm:uniformodd}
		supplies its total-oddness hypothesis for the selected effective
		representation. Thus the proposition gives the pointwise claim.
		For the generic claim, Proposition~\ref{prop:fivethin} supplies
		the cyclotomic irreducibility outside a thin set; the uniform
		oddness theorem applies to all these fibres. The pointwise
		criterion then gives automorphy, with no further specialization
		hypothesis.
	\end{proof}

\section{Hilbert modularity for odd denominators}\label{sec:consequences}
	\begin{corollary}[Generic block-lowering modularity]\label{thm:generalgeneric}
		Let $\mathcal T_{N,m,\mathcal P}$ be the finite union of the exact edgewise thin sets of Proposition~\ref{prop:edgegeneric}. For nonsingular parameters, membership is equivalent to failure of at least one of the conditions \eqref{eq:generalRj} along the chosen path (the empty union is empty). Every nonsingular $\xi\notin\mathcal T_{N,m,\mathcal P}$ for which the terminal datum is Hilbert modular is Hilbert modular at the original denominator $N$.
	\end{corollary}
	
	\begin{proof}
		Outside the finite union of the edgewise thin sets, Proposition~\ref{prop:edgegeneric} supplies the residual irreducibility hypothesis at every nonterminal edge.  Apply Theorem~\ref{thm:generalden}.
	\end{proof}
	
	\begin{corollary}[Terminal modularity at $3$ and $5$]\label{cor:terminal35}
		If a block-removal path terminates at level $3$, the original
		datum is Hilbert modular outside its residual thin set, by
		Theorem~\ref{thm:threeprime}. If it terminates at level $5$,
		the same assertion holds outside the union of the edgewise
		thin sets and the level-five terminal thin set from
		Proposition~\ref{prop:fivethin}. In the second case the
		previously separate uniform oddness premise is supplied by
		Theorem~\ref{thm:uniformodd}.
	\end{corollary}
	
	\begin{theorem}[Generic modularity with a level-three or level-five block]
		\label{thm:35generic}
		Let $N\ge3$ be odd, $(m,N)=1$, and suppose at least one of
		$3\parallel N$ or $5\parallel N$ holds. Choose a complete-block
		lowering path terminating at such a first-power block. There is an
		existential thin set $T_{N,m,\mathcal P}\subset\Q$ for which
		\[
		\rho^{\eff}_{N,m,\xi,\lambda}\quad\text{is Hilbert automorphic over}
		\quad K_N
		\]
		for every $\xi\in\Q\setminus(\{0,1\}\cup T_{N,m,\mathcal P})$,
		up to the finite-order twists specified in the automorphic
		normalization. No local deep-cusp inequality or separate oddness
		hypothesis is imposed. The result uses the GPRV motivic descent,
		Hodge, Frobenius, and congruence theorems and the cited
		Allen--Khare--Thorne lifting and cyclic base-change results.
		For terminal prime powers other than $3$ and $5$, no such
		unconditional generic statement is deduced here.
	\end{theorem}
	\begin{proof}
		If the chosen path terminates at $3$, use
		Theorem~\ref{thm:threeprime}. If it terminates at $5$,
		use Proposition~\ref{prop:fivethin},
		Theorem~\ref{thm:uniformodd}, and
		Theorem~\ref{thm:fivecriterion}. At every preceding edge,
		Proposition~\ref{prop:edgegeneric} excludes only a thin set;
		there are finitely many edges. Apply
		Theorem~\ref{thm:generalden} outside the union of these
		sets. The terminal-five exceptional set is also thin, hence
		its union with the edgewise sets is thin.
	\end{proof}

	The two Paper~II rows of Table~\ref{tab:terminal-inputs} specify the
	terminal inputs from Theorem~1.1 (both depth cases) of the
	companion Paper~II \cite{TripathiPrimePower}. Those
	theorems establish automorphy of the effective system over
	$K_{p^a}$ by constructing the local ordinary quotient and
	verifying the residual and lifting hypotheses in the companion
	paper. Appendix~\ref{sec:cross-paper-certification} records the
	local inequalities used there. At $p^a=3$ the terminal input
	is Theorem~\ref{thm:threeprime}.

	\begin{table}[!htbp]
		\centering
		\caption{Terminal and edgewise inputs at a fixed nonsingular rational parameter.}
		\label{tab:terminal-inputs}
		\small
		\renewcommand{\arraystretch}{1.16}
		\begin{tabular}{@{}>{\raggedright\arraybackslash}p{0.15\linewidth}
				>{\raggedright\arraybackslash}p{0.31\linewidth}
				>{\raggedright\arraybackslash}p{0.48\linewidth}@{}}
			\toprule
			Stage & Input & Conditions at the fixed parameter \\
			\midrule
			$3$ & Theorem~\ref{thm:threeprime}, elliptic modularity &
			Every nonsingular rational $\xi$. \\
			$5$ & Theorem~\ref{thm:fivecriterion}, auxiliary characteristic $3$ &
			$\bar\rho^{\eff}_{5,b,\xi,\lambda_3}$ is absolutely irreducible on
			$G_{K_5(\zeta_3)}$ for the fixed $\lambda_3\mid3$.
			Proposition~\ref{prop:fivethin} supplies this outside
			$\mathcal T_{5,b}$. No cusp-depth condition. \\
			$p\ge5$ (prime) & Paper~I \cite[Theorem~5.10]{TripathiPrime}, direct stable model &
			$v_p(\xi)\ge3$ or $v_p(1-\xi)\ge3$. This is an alternative
			terminal input at exponent one. \\
			$p^a$, $p\ge5$ & Paper~II \cite[Theorem~1.1, first case]{TripathiPrimePower} &
			$v_p(\xi)\ge2a+1$ or $v_p(1-\xi)\ge2a+1$. \\
			$3^a$, $a\ge2$ & Paper~II \cite[Theorem~1.1, second case]{TripathiPrimePower} &
			$v_3(\xi)\ge2a+2$ or $v_3(1-\xi)\ge2a+2$. \\
			\midrule
			Each nonterminal edge $j$ &
			Pointwise hypothesis \eqref{eq:generalRj};
			generic criterion in Proposition~\ref{prop:edgegeneric} &
			At the fixed $\mathfrak L_j$, the source residual
			representation is absolutely irreducible on
			$G_{K_{N_{j-1}}(\zeta_{\ell_j})}$. \\
			\bottomrule
		\end{tabular}
	\end{table}
	
	Here $b$ is the primitive terminal numerator, $(b,p)=1$ for
	a terminal block $p^a$. The companion rows cite the full
	automorphy theorems for the effective compatible system.
	The level-five terminal system uses the small-field and lifting results
	of Allen--Khare--Thorne \cite{AKT}; total oddness follows from
	the real Betti argument in Theorem~\ref{thm:uniformodd}.
	
	The edgewise row applies with any terminal input and is vacuous
	for a path of length zero. The generic criterion excludes a
	path-dependent thin set; the auxiliary-characteristic-three
	terminal theorem at $5$ also excludes its terminal thin set.
	Corollaries~\ref{cor:deepcusp-all-odd} and~\ref{cor:infinite-all-odd}
	use Paper~II, Theorem~1.1, in its two stated depth cases as terminal input. The independent terminal arguments at levels $3$ and $5$ require neither companion paper.

	\begin{corollary}[Deep-cusp modularity for arbitrary odd denominators]
		\label{cor:deepcusp-all-odd}
		Let $N\ge3$ be odd and $(m,N)=1$. Choose any complete prime-power
		block $p^a\parallel N$ and a complete-block removal path
		$\mathcal P$ terminating at $p^a$; let $b$ denote the primitive
		terminal numerator. There exists a thin set
		$T_{N,m,\mathcal P}\subset\Q$, depending only on this path and its
		selected coefficient primes, such that the following assertion
		holds for every $\xi\in\Q\setminus(\{0,1\}\cup
		T_{N,m,\mathcal P})$.
		If $p\ge5$ and
		\[
		v_p(\xi)\ge 2a+1
		\qquad\text{or}\qquad
		v_p(1-\xi)\ge 2a+1,
		\]
		or if $p=3$, $a\ge2$, and
		\[
		v_3(\xi)\ge2a+2
		\qquad\text{or}\qquad
		v_3(1-\xi)\ge2a+2,
		\]
		then $HD_{N,m}(\xi)$ is Hilbert automorphic over $K_N$, up to
		the finite-order twists in the chosen normalization. This
		deduction uses the terminal automorphy theorem of
		\cite{TripathiPrimePower} for the effective $HD_{p^a,b}(\xi)$
		system, namely Theorem~1.1, first case, for $p\ge5$, and
		Theorem~1.1, second case, for $p=3$ and $a\ge2$.
		When $p^a=3$, no valuation restriction or companion-paper
		input is needed: the level-three elliptic modularity theorem gives terminal
		automorphy for every nonsingular $\xi$.
		No claim of modularity for all rational specializations, or
		outside a thin set without the displayed local conditions,
		is made for terminal blocks $p^a\ne3$ not otherwise covered
		by an independent generic terminal theorem.
	\end{corollary}
	\begin{proof}
		If $N=p^a$, there are no nonterminal edges; take
		$T_{N,m,\mathcal P}=\varnothing$ and apply the corresponding
		terminal theorem. Otherwise the path contains finitely many
		complete-block edges. For each edge,
		Proposition~\ref{prop:edgegeneric} supplies a thin set outside
		which the source residual representation is absolutely
		irreducible upon restriction to the required cyclotomic field.
		Let $T_{N,m,\mathcal P}$ be their finite union. For
		$\xi$ outside this union all the residual hypotheses of
		Theorem~\ref{thm:generalden} hold. The quoted deep-cusp
		inequalities concern the \emph{same rational parameter} $\xi$
		at the terminal datum; the lowering steps change the
		denominator and numerator labels but not $\xi$.
		By the stated companion prime-power theorem, the terminal
		system is automorphic in the displayed $p$-adic loci, subject
		to its hypotheses. Theorem~\ref{thm:generalden} then
		propagates automorphy backwards along $\mathcal P$ to $K_N$.
		For $p^a=3$, use Theorem~\ref{thm:threeprime} instead.
	\end{proof}
	
	\begin{corollary}[Infinitely many automorphic rational fibres for every odd denominator]
		\label{cor:infinite-all-odd}
		Using the terminal automorphy theorems of
		\cite[Theorem~1.1, both depth cases]{TripathiPrimePower} as inputs,
		with the hypotheses and normalizations specified in
		Corollary~\ref{cor:deepcusp-all-odd}, one has for every odd
		integer $N\ge3$ and every $(m,N)=1$
		\[
		\#\Bigl\{\xi\in\Q\setminus\{0,1\}:
		HD_{N,m}(\xi)\text{ is Hilbert automorphic over }K_N\Bigr\}
		=\infty.
		\]
		This asserts infinitely many \emph{parameter values}, not
		that the corresponding motives are pairwise non-isomorphic.
		For a terminal block $3$, the conclusion does not require
		these companion prime-power inputs.
	\end{corollary}
	\begin{proof}
		Fix one terminal block $p^a\parallel N$ and path $\mathcal P$.
		If $p^a=3$, the elliptic terminal theorem combined with
		Corollary~\ref{thm:generalgeneric} proves automorphy outside
		a thin set, hence at infinitely many rational parameters.
		Otherwise put $B=2a+1$ for $p\ge5$, or $B=2a+2$ for
		$p=3$ and $a\ge2$. The set
		\[
		\Omega_B=\{\xi\in\Q:v_p(\xi)\ge B\}
		=\Q\cap p^B\Z_p
		\]
		is the set of rational points in the nonempty $p$-adic open ball
		$p^B\Z_p$.
		Hilbert irreducibility with prescribed local conditions
		\cite[Theorem~3.5.3]{SerreTopics} implies that infinitely
		many rational parameters in this ball avoid the path's thin
		set $T_{N,m,\mathcal P}$.
		For an explicit arithmetic progression of candidates, take
		\[
		\xi_n=p^B(1+pn),\qquad n\in\Z.
		\]
		Since $1+pn\equiv1\pmod p$, every $\xi_n$ has
		$v_p(\xi_n)=B$, and the inverse image of
		the thin set under the invertible affine map
		$n\mapsto p^B(1+pn)$ is thin. The integer form of Hilbert
		irreducibility supplies infinitely many integers $n$ outside
		this inverse-image thin set: the integer points of the affine
		line are not thin, so a thin subset cannot contain all but
		finitely many of them. Removing the at most finitely
		many singular parameter values does not affect infinitude.
		Each surviving $\xi_n$ therefore satisfies the prime-power
		terminal deep-cusp condition and all the edgewise residual
		conditions. Corollary~\ref{cor:deepcusp-all-odd} gives its
		Hilbert automorphy. This argument neither makes the
		exceptional set effective nor shows that its complement in
		\emph{all} of $\Q$ is an automorphic locus for an arbitrary
		odd denominator.
	\end{proof}

The propagation theorem accepts any independently proved terminal automorphy statement.  In particular, the prime-level deep-cusp theorem of \cite{TripathiPrime} and the prime-power theorem of \cite{TripathiPrimePower} may be inserted without changing the proof of Theorem~\ref{thm:generalden}.

	\begin{remark}[Meaning of the exceptional set]\label{rem:exceptionalmeaning}
		For the exact set $\mathcal T_{N,m,\mathcal P}$ of Corollary~\ref{thm:generalgeneric}, membership of a nonsingular parameter means that at least one of the conditions \eqref{eq:generalRj} fails along the chosen path, with the coefficient primes fixed. Thus Theorem~\ref{thm:generalden} cannot be applied along that path with those choices. This is not a non-modularity statement: a different path, a different admissible residual comparison, or an independent lifting theorem may establish modularity. If instead one uses a larger thin set containing the exact failure locus, membership in the larger set alone does not imply failure of any residual condition; direct verification along the same path may then suffice. In either case terminal automorphy must also be established.
	\end{remark}

When a path terminates at level $3$ or $5$, the generic
		terminal theorems already give infinitely many automorphic
		specializations with no deep-cusp restriction, independently
		of the prime-power companion manuscript. The added
		Corollary~\ref{cor:infinite-all-odd} is stronger in its
		\emph{range of odd denominators} but explicitly depends
		on the companion terminal theorem for levels not covered
		by those generic terminal theorems.

	\begin{corollary}[Choice of lowering path and terminal denominator]\label{cor:generalpath}
		Different choices of terminal block and block-removal order may produce different thin exceptional sets.  A specialization is automorphic whenever it lies outside the exceptional set for one path and satisfies that path's terminal hypothesis; terminal blocks $3$ and $5$ have the stated automorphic
		specializations without an additional total-oddness premise,
		by Theorems~\ref{thm:threeprime} and~\ref{thm:fivecriterion}.  If two different paths establish automorphy of the same specialization, the resulting automorphic compatible systems both identify with the same hypergeometric compatible system (allowing only the explicit finite comparison twists already present at a terminal denominator); hence their Galois realizations are consistent by Chebotarev density and Brauer--Nesbitt.
	\end{corollary}

	\begin{corollary}[Intersection of the exceptional sets of all paths]
		\label{cor:all-path-intersection}
		Let $N\ge3$ be odd, $(m,N)=1$, and suppose that $3\parallel N$
		or $5\parallel N$. Put $U(\Q)=\Q\setminus\{0,1\}$ and let
		$\mathscr P_{3,5}(N)$ be the nonempty finite collection of all
		complete-block removal paths terminating at $3$ or $5$ (including
		the path of length zero when applicable). Fix the compatible
		coefficient primes at each edge of each path, and fix a coefficient
		prime above $3$ for each level-five terminal datum. For
		$\mathcal P\in\mathscr P_{3,5}(N)$, write $b_{\mathcal P}$ for its
		terminal numerator. Set $B_{\mathcal P}=\varnothing$ if the terminal
		denominator is $3$. If it is $5$, set
		\[
		 B_{\mathcal P}=\{\xi\in U(\Q):
		 \bar\rho^{\eff}_{5,b_{\mathcal P},\xi,\lambda_3}
		 |_{G_{K_5(\zeta_3)}}\text{ is not absolutely irreducible}\}.
		\]
		Here $\lambda_3$ denotes the chosen terminal coefficient prime.
		Define the total failure set for the path and its intersection over
		all paths by
		\[
		 \mathcal T^{\mathrm{tot}}_{N,m,\mathcal P}
		 :=\mathcal T_{N,m,\mathcal P}\cup B_{\mathcal P},
		 \qquad
		 \mathcal T^{\mathrm{all}}_{N,m}
		 :=\bigcap_{\mathcal P\in\mathscr P_{3,5}(N)}
		 \mathcal T^{\mathrm{tot}}_{N,m,\mathcal P}.
		\]
		Then $\mathcal T^{\mathrm{all}}_{N,m}$ is thin, and every
		$\xi\in U(\Q)\setminus\mathcal T^{\mathrm{all}}_{N,m}$ has
		Hilbert automorphic $HD_{N,m}(\xi)$ over $K_N$.
		Moreover, membership in $\mathcal T^{\mathrm{all}}_{N,m}$ is
		equivalent to failure, for every path in $\mathscr P_{3,5}(N)$,
		of at least one of its prescribed edgewise or terminal residual
		conditions. No deep-cusp hypothesis or companion prime-power
		automorphy theorem is required.
	\end{corollary}
	\begin{proof}
		For each path, Proposition~\ref{prop:edgegeneric} and
		Corollary~\ref{thm:generalgeneric} identify its exact edgewise
		failure set as a finite union of thin sets. If the terminal
		denominator is $5$, Proposition~\ref{prop:fivethin} implies that
		$B_{\mathcal P}$ is contained in a thin set, and hence is thin.
		For terminal denominator $3$, $B_{\mathcal P}$ is empty.
		Thus each total failure set is thin. The collection of paths is
		nonempty, so their intersection, being a subset of any one of these
		thin sets, is thin as well.

		If $\xi$ is outside the intersection, it is outside the total
		failure set of some path. All conditions \eqref{eq:generalRj}
		along that path hold. Its terminal datum is automorphic by
		Theorem~\ref{thm:threeprime} or, when the terminal denominator is
		$5$, by Theorem~\ref{thm:fivecriterion}. Theorem~\ref{thm:generalden}
		now gives the assertion. Conversely, membership in the intersection
		means that every path has a failed edgewise condition or a failed
		level-five terminal residual condition, by the definitions of the
		exact sets. This last equivalence concerns the prescribed criteria,
		not the locus of nonautomorphic motives.
	\end{proof}

	The intersection in Corollary~\ref{cor:all-path-intersection} is
	contained in each individual total failure set. Neither strict
	containment nor finiteness nor emptiness of the intersection is
	asserted in general. Determining its rational points would give a
	more precise account of the specializations not covered by these
	particular lifting criteria.

	\begin{corollary}[Explicit elliptic residual test for $N=3\ell^a$]
		\label{cor:3ell-elliptic}
		Let $\ell\ge5$ be prime, $a\ge1$, $N=3\ell^a$,
		$(m,N)=1$ and $\xi\in\mathbf Q\setminus\{0,1\}$.
		If the restricted elliptic representation
		\[
		E_3(\xi)[\ell]\big|_{G_{\mathbf Q(\zeta_{3\ell^a})}}
		\quad\text{is absolutely irreducible},\qquad
		E_3(t):y^2+xy+(t/27)y=x^3,
		\]
		then $HD_{N,m}(\xi)$ is Hilbert automorphic over $K_N$
		(with the indicated GPRV normalization and the cited
		motivic realization and lifting inputs). No generic integral
		specialization hypothesis is needed for this
		\emph{individual} criterion.
	\end{corollary}
	\begin{proof}
		There is one complete-block edge $3\ell^a\to3$ in
		characteristic $\ell$. Proposition~\ref{prop:Euler-direct-congruence}
		gives equality of residual semisimplifications on
		$G_{F_N}$. The level-three arithmetic comparison with
		$E_3(\xi)$ over $F_N$ differs at most by the stated
		scalar character, which does not affect absolute
		irreducibility. Hence the elliptic hypothesis verifies the
		source's cyclotomic residual irreducibility. The level-three
		terminal system is automorphic by Theorem~\ref{thm:threeprime};
		apply Theorem~\ref{thm:generalden}.
	\end{proof}
	
\subsection{Pointwise modularity from large residual images}
\label{subsec:large-image-pointwise}

We record a pointwise strengthening of the level-three terminal method
using the large-image theorem for the elliptic denominator-three family.

\begin{lemma}[Perfect residual images and abelian restriction]
\label{lem:large-image-abelian}
Let $F$ be a number field, let $L/F$ be a finite abelian Galois
extension, and let
\[
\bar r:G_F\longrightarrow\mathrm{GL}_2(k)
\]
be a continuous representation over a finite field $k$ with $|k|>3$.
If $\bar r(G_F)$ contains $\mathrm{SL}_2(k)$, then
$\bar r(G_L)$ contains $\mathrm{SL}_2(k)$ and is absolutely
irreducible.
\end{lemma}
\begin{proof}
The quotient $G_F/G_L$ is abelian, so
$[G_F,G_F]\subseteq G_L$. Writing $H=\bar r(G_F)$, we have
$[H,H]\subseteq\bar r(G_L)$. Since
$\mathrm{SL}_2(k)$ is perfect for $|k|>3$ and is contained in
$H$, it is contained in $[H,H]$. Hence
$\mathrm{SL}_2(k)\subseteq\bar r(G_L)$. The natural
representation of this group on $k^2$ is absolutely irreducible.
\end{proof}

\begin{proposition}[Large-image elliptic terminal edge]
\label{prop:large-image-terminal}
Let $D=3\ell^a$, where $\ell>37$ is prime and $a\geq1$.
Let $\xi\in\Q\setminus\{0,1\}$ and suppose that
$E_3(\xi)$ of \eqref{eq:E3} does not have complex multiplication.
Then the residual absolute-irreducibility condition for the
complete-block edge $D\to3$ in characteristic $\ell$ holds at
every compatible coefficient prime.
\end{proposition}
\begin{proof}
The point $(0,0)$ is a rational point of order three on
$E_3(\xi)$, so $E_3(\xi)$ has a rational cyclic $3$-isogeny.
By Lemos's uniformity theorem \cite{LemosIsogenies},
$\bar\rho_{E_3(\xi),\ell}(G_\Q)
 =\mathrm{GL}_2(\F_\ell)$ for $\ell>37$.
The extension $F_D/\Q$ is abelian. By
Lemma~\ref{lem:large-image-abelian}, the restricted image on
$G_{F_D}$ contains $\mathrm{SL}_2(\F_\ell)$ and hence is
absolutely irreducible. The arithmetic level-three comparison,
Proposition~\ref{prop:threeanchor}, and the direct Euler
congruence, Proposition~\ref{prop:Euler-direct-congruence},
identify the relevant residual semisimplifications on $G_{F_D}$,
up to scalar comparison twists and the fixed duality convention.
Scalar twisting and duality preserve absolute irreducibility;
thus the source residual condition \eqref{eq:generalRj} follows.
\end{proof}

\begin{corollary}[Pointwise modularity at $3\ell^a$ for $\ell>37$]
\label{cor:large-image-3ell}
Let $N=3\ell^a$, with $\ell>37$ prime, $a\geq1$, and
$(m,N)=1$. If $\xi\in\Q\setminus\{0,1\}$ and
$E_3(\xi)$ is non-CM, then the effective compatible system
attached to $HD_{N,m}(\xi)$ is Hilbert modular over $K_N$.
Equivalently, the conclusion holds for every
\[
\xi\in\Q\setminus\left\{0,1,-\frac18,\frac12,\frac98\right\}.
\]
\end{corollary}
\begin{proof}
Proposition~\ref{prop:large-image-terminal} verifies the sole
residual lifting hypothesis in Corollary~\ref{cor:3ell-elliptic},
whose terminal level is three. The modularity conclusion follows.
For the explicit exceptional parameters, the invariant of
\eqref{eq:E3} is
\[
 j(E_3(t))=\frac{27(9-8t)^3}{t^3(1-t)}.
\]
The complete factorization and rational-root calculation in Appendix~\ref{subsec:cm-factorizations}, using the thirteen rational CM $j$-invariants, shows that
the nonsingular rational CM parameters are exactly
$-1/8$, $1/2$, and $9/8$; the corresponding $j$-values are
$-12288000$, $54000$, and $0$, respectively.
\end{proof}

\begin{remark}[Potential explicit exceptional loci]
		For the one-edge family $N=3\ell^a$ the elliptic torsion condition can
		be studied using modular curves associated with reducible,
		Cartan-normalizer and exceptional mod-$\ell$ images (and
		CM fibres), in addition to the exact target-side line covers.
		This paper does not determine their rational points for
		arbitrary $\ell$, nor assert a universal exceptional-set
		membership algorithm. The explicit curve does give a
		concrete starting point for individual residual certificates.
	\end{remark}

	\Needspace{13\baselineskip}
	\section{The finite-field hypergeometric--Hilbert Hecke trace identity}\label{app:traces}
	By Proposition~\ref{prop:McCarthy-normalization}, the finite-field values below may equally be written in McCarthy's normalization.  We now state the arithmetic trace consequence of the automorphy
	results as a separate theorem. The qualification on the place
	$\mathfrak P$ is essential: the GPRV character-sum formula is stated
	over $F_N$, while Hilbert Hecke eigenvalues are indexed by primes
	of $K_N$. We use the effective cohomological and geometric-Frobenius
	conventions of Definition~\ref{def:effective-normalization}.
	
	\begin{theorem}[Finite-field hypergeometric--Hilbert Hecke trace identity]
		\label{thm:finitefield-hilbert-hecke}
		Let $N\ge3$ be odd, $(m,N)=1$, and
		$\xi\in\Q\setminus\{0,1\}$. Assume that the effective rank-two
		GPRV compatible system $\{\rho^{\eff}_{N,m,\xi,\lambda}\}$
		is Hilbert automorphic over $K_N$ in the sense that there exist
		a parallel-weight-two cuspidal automorphic representation $\pi$
		and a finite-order algebraic Hecke character $\eta$ of $K_N$
		with Galois character $\nu_\lambda$ normalized by geometric reciprocity, such that, for every coefficient prime $\lambda$,
		\begin{equation}\label{eq:hecke-comparison-representation}
			\rho^{\eff}_{N,m,\xi,\lambda}
			\simeq \nu_\lambda\otimes r^{\mathrm{coh}}_{\pi,\lambda}.
		\end{equation}
		Let $\mathfrak P$ be a prime of $F_N=\Q(\zeta_N)$ above
		$\mathfrak q$ of $K_N$ such that
		\begin{enumerate}[label=(\roman*)]
			\item $\mathfrak P\nmid N$, and
			$v_{\mathfrak P}(\xi)=v_{\mathfrak P}(1-\xi)=0$;
			\item the unramified Frobenius-trace formula of
			\cite[Theorem~8.15]{GPRV} applies at $\mathfrak P$;
			\item $r^{\mathrm{coh}}_{\pi,\lambda}$ and $\nu_\lambda$ are unramified at
			$\mathfrak q$, for a coefficient prime $\lambda$ whose residue
			characteristic differs from that of $\mathfrak P$.
		\end{enumerate}
		Let $f=f(\mathfrak P/\mathfrak q)\in\{1,2\}$. Then
		$\pi_{\mathfrak q}$ is unramified, and its normalized Hecke
		polynomial is $X^2-a_{\mathfrak q}(\pi)X+\delta_{\mathfrak q}(\pi)$,
		where
		\[
		a_{\mathfrak q}(\pi)=\operatorname{Tr}
		r^{\mathrm{coh}}_{\pi,\lambda}(\Frob_{\mathfrak q}),
		\qquad
		\delta_{\mathfrak q}(\pi)=\det
		r^{\mathrm{coh}}_{\pi,\lambda}(\Frob_{\mathfrak q}).
		\]
		Then the GPRV normalized finite-field hypergeometric trace satisfies
		\begin{equation}\label{eq:main-hg-hecke-trace}
			\quad
			\mathcal F_{\mathfrak P}(HD_{N,m};\xi)
			=\nu(\Frob_{\mathfrak P})
			\begin{cases}
				a_{\mathfrak q}(\pi),&f=1,\\[2pt]
				a_{\mathfrak q}(\pi)^2-2\delta_{\mathfrak q}(\pi),&f=2.
			\end{cases}\quad
		\end{equation}
		In particular, writing $\Pi=\pi\otimes\eta$ for the Hilbert
		cuspidal automorphic representation obtained by finite-order
		Hecke twisting, the compatible system of $\Pi$ agrees directly
		with $\rho^{\eff}$, and one has the twist-absorbed identity
		\begin{equation}\label{eq:hecke-trace-absorbed}
			\quad
			\mathcal F_{\mathfrak P}(HD_{N,m};\xi)=
			\begin{cases}
				a_{\mathfrak q}(\Pi),&f=1,\\[2pt]
				a_{\mathfrak q}(\Pi)^2-2\delta_{\mathfrak q}(\Pi),&f=2.
			\end{cases}\quad
		\end{equation}
		These identities apply, in particular, to specializations proved automorphic
		by Theorem~\ref{thm:intro-pointwise} or
		Theorem~\ref{thm:intro-generic}, subject to their respective
		arithmetic-realization and residual hypotheses.
	\end{theorem}
	\begin{proof}
		By Proposition~\ref{prop:GPRVinputs}(v) and
		\cite[Theorem~8.15]{GPRV}, in the fixed effective
		normalization the finite-field value is
		\[
		\mathcal F_{\mathfrak P}(HD_{N,m};\xi)
		=\operatorname{Tr}\bigl(
		\rho^{\eff}_{N,m,\xi,\lambda}(\Frob_{\mathfrak P})
		\bigr).
		\]
		By local--global compatibility away from the residue
		characteristic of $\lambda$
		\cite[Introduction, equation~(1), p.~242]{Skinner2009},
		the Frobenius-semisimplified Weil--Deligne parameter of
		$r^{\mathrm{coh}}_{\pi,\lambda}$ at $\mathfrak q$ is the
		local Langlands parameter of
		$\pi_{\mathfrak q}\otimes|\cdot|_{\mathfrak q}^{-1/2}$,
		after extension of scalars and with uniformizers corresponding
		to geometric Frobenius. Under (iii) the Weil--Deligne
		parameter has trivial inertia and zero monodromy. It follows
		that $\pi_{\mathfrak q}$ is unramified, and that its normalized
		Hecke polynomial is the geometric-Frobenius polynomial in
		the statement.
		
		The arithmetic identity \eqref{eq:hecke-comparison-representation}
		and restriction of the $K_N$-representation to $G_{F_N}$ give
		\[
		\mathcal F_{\mathfrak P}(HD_{N,m};\xi)
		=\nu(\Frob_{\mathfrak P})
		\operatorname{Tr}\bigl(r^{\mathrm{coh}}_{\pi,\lambda}
		(\Frob_{\mathfrak q}^{\,f})\bigr),
		\]
		because the Frobenius at $\mathfrak P$ corresponds to the
		$f$th power of Frobenius at $\mathfrak q$ on the unramified
		representation. If $\alpha_{\mathfrak q}$ and
		$\beta_{\mathfrak q}$ are the eigenvalues of the latter,
		then $\alpha+\beta=a_{\mathfrak q}(\pi)$ and
		$\alpha\beta=\delta_{\mathfrak q}(\pi)$. Hence
		\[
		\alpha^f+\beta^f=
		\begin{cases}
			a_{\mathfrak q}(\pi),&f=1,\\
			a_{\mathfrak q}(\pi)^2-2\delta_{\mathfrak q}(\pi),&f=2,
		\end{cases}
		\]
		which proves \eqref{eq:main-hg-hecke-trace}.
		The character $\eta$ is the finite-order Hecke character corresponding
		to $\nu$ by geometric reciprocity. Twisting $\pi$ by $\eta$ preserves cuspidality
		and parallel weight two, and compatibility with the Galois
		construction gives
		$r^{\mathrm{coh}}_{\Pi,\lambda}\simeq\rho^{\eff}_{N,m,\xi,\lambda}$.
		The character $\eta_{\mathfrak q}$ is unramified by (iii)
		and local reciprocity. Hence $\Pi_{\mathfrak q}$ is unramified,
		and its Hecke polynomial is again identified by local--global
		compatibility. Applying the Frobenius identity to this
		representation proves \eqref{eq:hecke-trace-absorbed}.
	\end{proof}
	
	\begin{corollary}[A Hecke-trace identity for $HD_{15,1}(2)$]
		\label{cor:n15-hecke}
		Assume the realization, arithmetic level-three comparison and
		lifting inputs specified in Corollary~\ref{cor:n15xi2-automorphy}.
		There exists a parallel-weight-two Hilbert cuspidal representation
		$\Pi_{15}$ of $\mathrm{GL}_2(\mathbf A_{K_{15}})$ such that,
		at every prime $\mathfrak P$ of $F_{15}$ satisfying the good,
		unramified, and parameter-unit hypotheses of
		Theorem~\ref{thm:finitefield-hilbert-hecke}, the normalized finite-field
		value $\mathcal F_{\mathfrak P}(HD_{15,1};2)$ equals
		$a_{\mathfrak q}(\Pi_{15})$ if $f(\mathfrak P/\mathfrak q)=1$, and
		$a_{\mathfrak q}(\Pi_{15})^2-2\delta_{\mathfrak q}(\Pi_{15})$
		if $f(\mathfrak P/\mathfrak q)=2$.
		Here $\Pi_{15}$ is chosen to realize the \emph{effective} system.
		If $\pi_{15}$ is a separately specified reference Hilbert form
		and $\rho^{\eff}\simeq\nu\otimes
		r^{\mathrm{coh}}_{\pi_{15}}$, its Hecke traces acquire
		$\nu(\Frob_{\mathfrak P})$ as in
		\eqref{eq:main-hg-hecke-trace}. Neither the conductor nor the
		individual Frobenius values of $\nu$ are determined by the
		level-fifteen residual irreducibility argument.
	\end{corollary}
	\begin{proof}
		Corollary~\ref{cor:n15xi2-automorphy} supplies a Hilbert
		compatible system agreeing with the effective level-fifteen
		GPRV system, under its explicitly named inputs.
		Apply Theorem~\ref{thm:finitefield-hilbert-hecke}.
	\end{proof}

The theorem compares a \emph{normalized finite-field hypergeometric
			trace} with Hecke eigenvalues, rather than identifying the analytic
		function ${}_2F_1(m/N,1-m/N;1;\xi)$ with a modular form as a function
		of its variable. The defining denominator condition $N\mid
		(\#\kappa_{\mathfrak P}-1)$ holds automatically for
		$\mathfrak P\nmid N$ in $F_N$. Equality
		\eqref{eq:hecke-trace-absorbed} does not compute a conductor,
		identify an eigenform in a database, or make an arbitrarily chosen
		reference form's comparison character trivial. In residue degree two,
		the \emph{second} Frobenius trace must be used, not simply the first
		Hilbert Hecke coefficient. No crystalline formula at the residue
		characteristic of the chosen coefficient prime is claimed.

	\section{Examples and modularity at denominator fifteen}\label{sec:applications}
	\paragraph{Automorphy versus explicit eigenform identification.}
	Theorem~\ref{thm:finitefield-hilbert-hecke} records the
	Frobenius trace consequence of automorphy and GPRV
	Theorem~8.15; the residue-degree-two identity is Newton's
	identity, not a second modularity-lifting theorem. A
	comparison with an independently prescribed eigenform
	contains an undetermined finite-order character. We compute
	neither its conductor nor its Frobenius values at general
	places, including for the $N=15,\xi=2$ application; no
	particular Hilbert newform label or conductor is supplied.
	The normalized trace of the \emph{twisted} automorphic
	representation is exact, but finding that representation
	explicitly is a separate computational problem.

	\subsection{Two complete-block examples}\label{sec:examples-short}
	We provide explicit integer certificates for the congruences used in
	examples; these are checks of parameter equivalence, not checks of
	modularity. For $N=105$ and $m=1$, retain the $3$-block, remove $7$ then
	$5$:
	\[
	105\to15\to3,\quad
	7m_1\equiv1\pmod{15},\quad5m_2\equiv m_1\pmod3.
	\]
	One may take $m_1=13$ and $m_2=2$, and consequently
	\[
	\frac1{105}-\frac{13}{15}=-\frac67,
	\qquad \frac{13}{15}-\frac23=\frac15.
	\]
	The denominator-$3$ system is elliptic; outside the two residual
	exceptional loci this gives automorphy for the original rank-two system.
	
	For $N=45$, $m=2$, choose $5$ as terminal block. The unique complete
	$3^2$-block removal gives $N_1=5$ and $m_1=3$, since
	$9m_1\equiv2\pmod5$. In particular
	\[
	\frac2{45}-\frac35=-\frac59.
	\]
	There is no step through denominator $3$, because a partial $3$-block
	is not among the congruences used here. The level-$5$ terminal system is generic outside its own thin set by
	Theorems~\ref{thm:uniformodd} and~\ref{thm:fivecriterion}.

Let $p$ be the prime underlying the chosen terminal block. A rational
		specialization in its deep-cusp locus may be chosen arbitrarily close to
		$0$ or $1$ in the $p$-adic topology. Prescribed-local-condition
		Hilbert irreducibility makes it possible to choose infinitely many such
		specializations outside the finite union of edgewise thin sets. This
		argument does not turn a thin complement into the full rational line.

	\subsection{A composite-denominator specialization}
	\begin{example}[Level $15$: reduction to the elliptic curve]
		\label{ex:n15-certificate}
		Take $N=15$, $m=1$ and choose the level-three terminal system. The unique
		nonterminal edge is
		\[
		HD_{15,1}\sim_5 HD_{3,2},\qquad
		\frac1{15}-\frac23=-\frac35.
		\]
		The terminal elliptic fibre $E_3(\xi)$ is modular for every
		$\xi\ne0,1$.  For a fixed coefficient prime $\mathfrak L\mid5$
		over the coefficient field of the level-$15$ system, the sole
		remaining specialization condition is
		\[
		\bar\rho^{\eff}_{15,1,\xi,\mathfrak L}
		\big|_{G_{K_{15}(\zeta_5)}}
		\quad\text{absolutely irreducible}.
		\]
		Proposition~\ref{prop:n15xi2} verifies this condition for $\xi=2$
		at every coefficient prime above $5$. The proof transfers the
		question to $E_3(2)[5]$, uses multiplicative inertia at $2$, and
		then excludes its unique invariant line by Frobenius at $181$.
		It is an irreducibility argument for this individual arithmetic fibre, separate
		from the generic geometric matrix calculation in
		Proposition~\ref{prop:n15geom}. A block congruence or an isolated
		Frobenius polynomial alone would not give this conclusion.
		The target-side thin-set theorem additionally supplies infinitely many
		rational parameters, without a source-side integral specialization
		hypothesis, subject to the stated terminal automorphy requirements.
	\end{example}
	
	\begin{proposition}[Generic level-$15$ residual image at five]
		\label{prop:n15geom}
		Let $HD_{15,1}=(\{1/15,14/15\};\{1,1\})$ and let
		$\mathfrak L$ be a coefficient place above $5$.  Under the
		integral geometric realization of Lemma~\ref{lem:integralcomparison},
		the residual geometric image at this datum, after extension of the
		residue field, contains a copy of
		$\operatorname{SL}_2(\F_5)$.  More precisely, the reduced Levelt
		generators can be chosen to be
		\[
		U=\begin{pmatrix}1&1\\0&1\end{pmatrix},\qquad
		V=\begin{pmatrix}1&0\\2&1\end{pmatrix}
		\quad\text{in }\operatorname{SL}_2(\F_5),
		\]
		and these generate $\operatorname{SL}_2(\F_5)$, of order $120$.
		This statement concerns the \emph{generic geometric} representation;
		it does not prove irreducibility at a specified rational fibre.
	\end{proposition}
	\begin{proof}
		The trace of the tame semisimple local monodromy at infinity is
		$\tau=\zeta_{15}+\zeta_{15}^{-1}$ (up to a choice of the
		primitive embedding).  At a coefficient prime above $5$ its
		$5$-power part becomes trivial, while the remaining third-root
		part gives $\tau\equiv\omega+\omega^{-1}=-1\pmod{\mathfrak L}$,
		where $\omega$ has order three.  In the integral Levelt matrices
		from equation~\eqref{eq:integraltriple}, the lower-left entry of the
		second generator is $\tau-2$, which reduces to $-3=2$ modulo five.
		The matrices are therefore $U,V$ as displayed.
		Since $U=E_{12}(1)$ and $V=E_{21}(2)$, raising $V$ to its third
		power gives $E_{21}(1)$ because $3\cdot2=1\pmod5$.  The elementary
		matrices $E_{12}(1)$ and $E_{21}(1)$ generate
		$\operatorname{SL}_2(\F_5)$ by elementary row reduction; its
		order is $5(5^2-1)=120$.  The geometric image contains these
		matrices, while its determinant is one, so the generated subgroup
		is precisely $\operatorname{SL}_2(\F_5)$.
	\end{proof}
	
	\begin{proposition}[A sufficient specialized Frobenius-matrix criterion]
		\label{prop:matrix-certificate}
		Let $F$ be a number field and
		$\bar r:G_F\to\mathrm{GL}_2(\overline{\F}_\ell)$ a continuous
		representation. If there are two elements $\sigma,\tau\in G_F$
		with matrices $A=\bar r(\sigma)$ and $B=\bar r(\tau)$ in a
		single common residual basis such that
		\[
		\det(AB-BA)\ne0,
		\]
		then $\bar r$ is absolutely irreducible. In particular one may
		take $\sigma,\tau$ to be unramified Frobenius elements at
		primes of $F$, with an explicit common global representation and
		coefficient-prime identification.
	\end{proposition}
	\begin{proof}
		If $\bar r$ became reducible over an algebraic closure, a basis
		would put $A$ and $B$ in upper triangular form. Their commutator
		$AB-BA$ would then be strictly upper triangular and have zero
		determinant. The determinant is invariant under a simultaneous
		change of basis, giving a contradiction.
	\end{proof}
	
	\begin{lemma}[A unipotent and an irreducible Frobenius polynomial]
		\label{lem:unipotent-frobenius}
		Let $k$ be a finite field and let $H\subset\mathrm{GL}_2(k)$.
		Suppose that $H$ contains a nonidentity unipotent $U$ and an
		element $A$ whose characteristic polynomial is irreducible over $k$.
		Then $H$ acts absolutely irreducibly on $k^2$.
	\end{lemma}
	\begin{proof}
		The only $U$-invariant line over $\bar k$ is
		$\ker(U-1)$, and it is defined over $k$. Any $H$-invariant line
		over $\bar k$ would therefore be this line. Its invariance under
		$A$ would give a $k$-rational eigenline for $A$, contradicting
		the irreducibility of its characteristic polynomial.
	\end{proof}
	
	\begin{proposition}[Residual irreducibility at $N=15$, $\xi=2$]
		\label{prop:n15xi2}
		Put $K=K_{15}$ and $F_{15}=\Q(\zeta_{15})=K(\zeta_5)$.
		For every coefficient prime $\mathfrak L\mid5$ of the
		level-$15$ effective system, with any chosen residue embedding
		into $\overline{\F}_5$, one has
		\[
		\bar\rho^{\eff}_{15,1,2,\mathfrak L}\big|_{G_{F_{15}}}
		\quad\text{absolutely irreducible}.
		\]
		This is the cyclotomic residual absolute-irreducibility hypothesis
		needed for the unique complete-block edge $15\to3$.
	\end{proposition}
	\begin{proof}
		Since $\zeta_5\in F_{15}$ is nonreal and $[F_{15}:K]=2$, one has
		$K(\zeta_5)=F_{15}$. Choose a common coefficient extension and a
		place above the specified $\mathfrak L$ as in
		Lemma~\ref{lem:edgebookkeeping}. The identity
		\[
		\frac1{15}-\frac23=-\frac35
		\]
		gives $HD_{15,1}\sim_5 HD_{3,2}=HD_{3,1}$. After restriction
		to $G_{F_{15}}$, the direct Euler-sum congruence of
		Proposition~\ref{prop:Euler-direct-congruence} and
		Proposition~\ref{prop:threeanchor}
		therefore identify residual semisimplifications as
		\begin{equation}\label{eq:n15xi2-comparison}
			\left(\bar\rho^{\eff}_{15,1,2,\mathfrak L}\big|_{G_{F_{15}}}\right)^{\rm ss}
			\simeq
			\left(E_3(2)[5]^\vee\big|_{G_{F_{15}}}\right)^{\rm ss}
			\quad\text{over }\overline{\F}_5.
		\end{equation}
		The possible quadratic character in the elliptic comparison is
		trivial here because $F_{15}$ contains $\Q(\zeta_3)$. The dual on
		the right is required by the cohomological normalization. We prove
		absolute irreducibility on the covariant module $E_3(2)[5]$;
		duality preserves that property.
		
		The change of coordinates $X=9x$, $Y=27y$ identifies $E_3(2)$
		with the integral Weierstrass model
		\[
		E:\qquad Y^2+3XY+2Y=X^3.
		\]
		Its invariants are
		\[
		b_2=9,\quad b_4=6,\quad b_6=4,\quad b_8=0,
		\qquad c_4=-63,\qquad \Delta=-216=-2^3 3^3.
		\]
		At $2$, $c_4$ is a unit, so this model is minimal and has
		multiplicative reduction with $v_2(\Delta_{\min})=3$.
		The tangent cone at the node of its reduction is
		$Y^2+XY=Y(Y+X)$, hence the reduction is split multiplicative.
		The Tate parameter has valuation $3$. Since $5\nmid3$, the
		Tate-curve description of $E[5]$ gives a nonidentity unipotent
		of order $5$ in its inertia image at $2$; see
		\cite[Chapter~V, \S3]{SilvermanAdvanced}.
		The extension $F_{15}/\Q$ is unramified at $2$, so this inertia
		subgroup lies in $G_{F_{15}}$. Thus the image of $G_{F_{15}}$ on $E[5]$
		contains this unipotent.
		
		The prime $181$ is a good prime for $E$, and
		$181\equiv1\pmod{15}$, so it splits completely in $F_{15}$.
		The exact count in Proposition~\ref{prop:count181} gives
		\[
		\#E(\F_{181})=198,\qquad a_{181}=181+1-198=-16.
		\]
		Consequently arithmetic Frobenius at any prime of $F_{15}$ above $181$
		acts on the covariant module $E[5]$ with characteristic polynomial
		\[
		X^2-a_{181}X+181
		=X^2+16X+181
		\equiv X^2+X+1\pmod5.
		\]
		Its discriminant is $-3\equiv2\pmod5$, a nonsquare in $\F_5$.
		Apply Lemma~\ref{lem:unipotent-frobenius} to the image of $G_{F_{15}}$
		in $\mathrm{GL}_2(\F_5)$. It follows that $E[5]|_{G_{F_{15}}}$ is
		absolutely irreducible. This use of arithmetic Frobenius on the
		covariant module is separate from the geometric-Frobenius trace
		convention for cohomology; no change of convention is implicit in
		\eqref{eq:n15xi2-comparison}.
		
		The right side of \eqref{eq:n15xi2-comparison} is now absolutely
		irreducible, so the left side, and hence the residual representation
		itself on $G_{F_{15}}$, is absolutely irreducible. This argument applies to
		every chosen coefficient prime above $5$ and every residue embedding.
		This proves the assertion about cyclotomic residual absolute
		irreducibility. The automorphy consequence is recorded separately
		in Corollary~\ref{cor:n15xi2-automorphy}, so that the arithmetic
		irreducibility calculation is distinguished from the lifting inputs.
	\end{proof}
	
	\begin{corollary}[An explicit composite-denominator automorphy application]
		\label{cor:n15xi2-automorphy}
		Invoke the following named external results in the normalizations of
		this manuscript: the GPRV effective arithmetic realization, Hodge
		calculation and finite-field Frobenius formula of
		Proposition~\ref{prop:GPRVinputs}; the direct Euler-sum
		residual congruence of Proposition~\ref{prop:Euler-direct-congruence}
		with the quadratic-descent lemma;
		the level-three elliptic arithmetic comparison of
		Proposition~\ref{prop:threeanchor}; and
		Allen--Khare--Thorne Theorem~2.3 as applied in
		Proposition~\ref{prop:generalstep}. Then the effective
		compatible system of $HD_{15,1}(2)$ is Hilbert automorphic over
		$K_{15}=\Q(\zeta_{15})^+$. More precisely, there exists a
		parallel-weight-two Hilbert cuspidal automorphic representation
		$\pi_{15}$ such that
		\[
		\rho^{\eff}_{15,1,2,\lambda}\simeq r^{\mathrm{coh}}_{\pi_{15},\lambda}
		\qquad\text{for every coefficient prime }\lambda.
		\]
		A separately chosen Darmon--RM comparison representation may
		differ from this normalized automorphic representation by a
		finite-order character, which is not determined here.
	\end{corollary}
	\begin{proof}
		The only lowering edge is
		$HD_{15,1}\sim_5 HD_{3,2}$. The level-three elliptic curve is
		modular. Proposition~\ref{prop:n15xi2} verifies the exact
		absolute-irreducibility condition after restriction to
		$G_{K_{15}(\zeta_5)}$. At this edge Proposition~\ref{prop:Euler-direct-congruence}
		provides the residual semisimplification congruence over
		$G_{F_{15}}$, using the Frobenius-trace theorem of GPRV;
		quadratic descent to $G_{K_{15}}$ under the established residual
		irreducibility and the choice of a common coefficient prime are
		handled by Lemma~\ref{lem:edgebookkeeping}.
		Lemma~\ref{lem:cuspidalbasechange} supplies the cuspidal
		base change of the modular terminal form. The GPRV effective
		realization gives finite ramification and de Rham weights
		$\{0,1\}$; Lemma~\ref{lem:oddness-edge} also transfers
		oddness from the modular terminal vertex directly over $K_{15}$.
		Remark~\ref{rem:AKT-local} explains why equality of local
		inertial types at places above $5$ is not an additional
		hypothesis in the chosen AKT theorem. Thus the four stated
		hypotheses of AKT Theorem~2.3 are met, and the pointwise
		propagation theorem applies. Compatibility and
		Lemma~\ref{lem:promotion} carry the automorphy identification
		to every coefficient prime. The GPRV and AKT assertions, together with the stated
		elliptic arithmetic comparison, are external theorem inputs,
		not claims proved by the two local calculations alone.
	\end{proof}
	
	\begin{remark}[Scope of the pointwise argument]
		\label{rem:n15certificate-scope}
		Proposition~\ref{prop:n15xi2} verifies the exact cyclotomic residual
		condition for one rational fibre without invoking generic Hilbert
		irreducibility or constructing a residual line cover. The Frobenius
		polynomial suffices because the inertia calculation has already
		restricted any possible invariant line. This is an alternative to
		the common-basis matrix criterion of
		Proposition~\ref{prop:matrix-certificate}. The argument still uses GPRV's motivic Frobenius realization,
		the direct Euler congruence proved here, and the arithmetic
		elliptic comparison; it
		does not identify a particular Hilbert eigenform or compute the
		finite-order comparison character in the final automorphic identity.
	\end{remark}
	
	\subsection{A three-block example with a prime-level terminal input}
	
	\begin{example}[Three prime-power blocks]\label{ex:general13475}
		Take
		\[
		N=5^2\cdot7^2\cdot11=13475,\qquad m=3,
		\]
		and choose the $11$-block as terminal denominator.  Removing $5^2$ first gives $N_1=539$ and $m_1=496$, because
		\[
		\frac3{13475}-\frac{496}{539}=-\frac{23}{25}.
		\]
		Removing $7^2$ next gives $m_2=9$, because
		\[
		\frac{496}{539}-\frac9{11}=\frac5{49}.
		\]
		Thus
		\[
		HD_{13475,3}\sim_5HD_{539,496}\sim_7HD_{11,9}.
		\]
		Corollary~\ref{thm:generalgeneric} gives a thin set
		$\mathcal T\subset\Q$. Write $\xi=A/B$ in lowest terms, with
		$A,B\in\Z$, $B\ne0$, and $\gcd(A,B)=1$.
		Assuming the prime-level deep-cusp theorem of \cite{TripathiPrime},
		the terminal level-$11$ datum is modular on the sufficient locus
		\[
		v_{11}(\xi)\ge3\qquad\text{or}\qquad v_{11}(1-\xi)\ge3.
		\]
		In this reduced fraction, the condition is equivalently
		\[
		11^3\mid A\qquad\text{or}\qquad11^3\mid(B-A).
		\]
		Either divisibility forces $11\nmid B$ by coprimality, which
		explains the equivalence. Subject to that terminal input, every
		nonsingular $\xi=A/B\notin\mathcal T$ on this deep-cusp locus is
		Hilbert modular over $K_{13475}$. There are infinitely many such
		points outside the thin set, and
		\[
		[K_{13475}:\Q]=\frac{\varphi(25)\varphi(49)\varphi(11)}2=4200.
		\]
		This conclusion uses the prime-level deep-cusp theorem of the companion preprint as an external input.
	\end{example}
	
	\subsection{The explicit Hilbert-form identification problem at level fifteen}
	\label{subsec:n15-identification}
	The representation $\Pi_{15}$ in Corollary~\ref{cor:n15-hecke}
	is an \emph{existence} result. An independently chosen reference
	Hilbert eigenform $\pi$ need not realize the effective system
	without a finite-order twist. A reproducible identification
	requires three logically separate calculations: first, establish
	a conductor or a finite list of plausible levels for the
	$K_{15}$-representation; second, compute normalized finite-field
	traces at several eligible primes (including their residue degrees
	and determinant factors); third, compare them with the Hecke
	systems of candidate weight-two forms and determine the ratios
	of their Frobenius traces where the reference trace is nonzero.
	Only after a \emph{global} finite-order character has been
	identified may these ratios be interpreted as $\nu(\Frob)$;
	finite numerical agreement alone is not a proof of a global
	compatible-system isomorphism. The Frobenius calculation at
	$181$ in Proposition~\ref{prop:n15xi2} is a \emph{modulo-five}
	residual irreducibility argument for the elliptic comparison.
	It does not identify $\nu$, the Hilbert level, or the
	characteristic-zero Hecke eigenvalue of $\Pi_{15}$.
	Consequently, neither an LMFDB label nor a conductor nor a
	finite-order comparison character is asserted in this paper.

\subsection{Further questions}\label{sec:conclusion}
It remains to determine rational points of the residual line-stabilizer covers, to treat the specializations not covered by the available lifting paths, and to identify the associated Hilbert eigenforms, their levels and comparison characters. The trace identities concern finite-field values and do not assert an equality of analytic hypergeometric functions and modular forms. Even denominators are not treated here.
\appendix
\section{Geometric realization and total oddness}\label{app:oddness}
	\begin{lemma}[Oddness from a real weight-one Betti realization]
		\label{lem:Betti-oddness}
		Let $K$ be totally real and let $V$ be a rank-two $\ell$-adic
		realization of a pure weight-one motive over $K$. Assume its Betti
		realization at each real embedding $v$ is a two-dimensional real
		Hodge structure with Hodge numbers
		$h^{1,0}=h^{0,1}=1$, and that the comparison isomorphism intertwines
		real complex conjugation with the $G_K$-action. Then
		$\det V(c_v)=-1$ for every $v\mid\infty$.
	\end{lemma}
	\begin{proof}
		Let $F_{\infty,v}$ be the involution of the \emph{rational Betti space}
		induced by the real structure. Its extension to the complexification
		is $\mathbf C$-linear; this must not be confused with the
		$\mathbf C$-antilinear conjugation of scalars. The real Hodge
		comparison gives
		$F_{\infty,v}(H^{1,0})=H^{0,1}$ and
		$F_{\infty,v}^{2}=1$. Choose $0\ne u\in H^{1,0}$.
		Since $u,F_{\infty,v}u$ lie in distinct Hodge summands they form a
		complex basis, in which
		\[
		[F_{\infty,v}]_{(u,F_{\infty,v}u)}=
		\begin{pmatrix}0&1\\1&0\end{pmatrix}.
		\]
		Thus $\det F_{\infty,v}=-1$. The Betti--\'{e}tale comparison
		identifies this determinant with that of the corresponding
		$\ell$-adic complex conjugation. Duality preserves this sign,
		and a finite scalar twist of a rank-two representation multiplies
		it by $\nu(c_v)^2=1$.
	\end{proof}

	\begin{proof}[Proof of Theorem~\ref{thm:uniformodd}]
		Write $a_{\mathrm{HG}}=m/N$, $b=1-m/N$, and $(c,d)=(1,1)$. These parameters
		are generic, satisfy $(\mathbf{Irr})$, and obey $a_{\mathrm{HG}}+b=1$ and
		$c+d=2$. Their stabilizer is $\{\pm1\}$ by
		Lemma~\ref{lem:symmetric-gprv-direct}. GPRV Theorem~9.2 therefore
		constructs the motive over the totally real field $K_N$, not
		merely a geometric local system over the cyclotomic extension.
		For clarity, the involution used for $-1\in H$ can be written explicitly in the present coordinates. Set $z=y/(1-x)$ in the Euler model of Lemma~\ref{lem:symmetric-gprv-direct} and write
        \[
        R_t(x)=\frac{x(1-tx)}{1-x},\qquad C:\ z^N=R_t(x)^m.
        \]
        Direct substitution gives
        \[
        R_t(1/(tx))=\frac{1-x}{x(1-tx)}=R_t(x)^{-1}.
        \]
        Thus $\jmath(x,z)=(1/(tx),z^{-1})$ extends to an involution of the smooth projective model, defined over $\Q(t)$. This is the inversion involution of \cite[Proposition~9.5, equation (73)]{GPRV}, written in the rational-function Euler model above. For the deck generator $s(x,z)=(x,\zeta_Nz)$ we have $\jmath s\jmath=s^{-1}$. On cohomology, $s^*+(s^{-1})^*$ therefore preserves the $\jmath$-invariants. It is defined over $K_N$ since the nontrivial element of $\Gal(F_N/K_N)$ interchanges the two summands.

        Let $D=C/\langle\jmath\rangle$. Pullback identifies $H^1(D)$ with the invariants in $H^1(C)$ in characteristic zero (the inverse on invariants is half the trace map). In the primitive part, each pair of eigenspaces $V_r,V_{-r}$ for $s^*$, indexed by $r\in(\Z/N\Z)^\times$ modulo sign, has two-dimensional invariant subspace: projection to $V_r$ is an isomorphism, with inverse $u\mapsto u+\jmath^*u$. Each $V_r$ has dimension two by the four nontrivial branch characters and the tame Euler characteristic computation. The correspondence acts on this invariant subspace by $\zeta_N^r+\zeta_N^{-r}$. These eigenvalues are distinct for distinct pairs $\{r,-r\}$ and generate $K_N$. In particular the primitive quotient cohomology has dimension $\varphi(N)$, and the correspondence defines a $K_N$-action of rank two there. The labelled factor for the present Euler exponents is selected by the identity deck character under the fixed coefficient embedding (the label $m$ is already in the exponents). This is precisely the quotient construction of GPRV Theorem~9.2; after extension to $F_N$ its projection to the identity eigenspace recovers the Euler motive. Lemma~\ref{lem:symmetric-gprv-direct} gives the trivial Jacobi and auxiliary corrections in this odd symmetric case. Thus this identifies the descended motivic factor, not merely its geometric monodromy.

        The associated Betti realization at each real place
		thus carries a real Frobenius involution $F_{\infty,v}$, compatible
		with the $\lambda$-adic Galois realization. It acts linearly on the
		complexification of Betti cohomology and carries
		$H^{p,q}$ to $H^{q,p}$.
		
		For the symmetric datum the two lower parameters are integers.
		GPRV Section~10.1, Case~(1), computes the \emph{Hodge polynomial}
		$x+y$ for \emph{every} coefficient embedding of the effective
		motive. Hence its weight-one Betti piece is two-dimensional with
		\[
		V_{B,v,\sigma}\otimes_{\mathbb R}\mathbb C=H^{1,0}\oplus H^{0,1},\qquad
		\dim H^{1,0}=\dim H^{0,1}=1.
		\]
		Here $V_{B,v,\sigma}$ denotes the labelled real Betti vector space
		for a fixed coefficient embedding $\sigma$; the real action is
		compatible with this coefficient action because the descended
		motive is defined over the totally real coefficient field.
		Choose $0\ne u\in H^{1,0}$ and put $w=F_{\infty,v}u\in H^{0,1}$.
		Then $(u,w)$ is a basis, $F_{\infty,v}^2=1$, and the matrix of
		$F_{\infty,v}$ is $\left(\begin{smallmatrix}0&1\\1&0\end{smallmatrix}\right)$.
		Thus $\det F_{\infty,v}=-1$. Betti--\'{e}tale comparison gives
		$\det\rho^{\eff}_{N,m,\xi,\lambda}(c_v)=-1$.
		A finite-order scalar descent twist does not change this sign,
		since its contribution to a two-dimensional determinant at
		$c_v$ is the square of $\pm1$. The conclusion is uniform in
		$\xi$, $v$, and $\lambda$ on the stated nonsingular locus.
	\end{proof}

	\begin{lemma}[Compatibility of the labelled Betti realization]
		In the setting of Theorem~\ref{thm:uniformodd}, the use of the
		Hodge polynomial $x+y$ to infer total oddness requires the following
		\emph{coefficient-equivariant} real comparison. Let $V_B$ denote the
		Betti realization of the effective motive descended over $K_N$,
		with its commuting coefficient-field action, and fix a real place
		$v:K_N\hookrightarrow\mathbf R$ and a real coefficient embedding
		$\sigma:K_N\hookrightarrow\mathbf R$. Complex conjugation at $v$
		acts on the $\sigma$-labelled realization and interchanges its
		$H^{1,0}$ and $H^{0,1}$ summands. In particular, the determinant
		on this two-dimensional labelled summand equals $-1$.
	\end{lemma}
	\begin{proof}
		The real Betti comparison is functorial for correspondences defined
		over the totally real field, and the coefficient action commutes with
		the Galois action by the meaning of a motive with coefficients.
		Since the coefficient embedding $\sigma$ is real, it is fixed by
		complex conjugation. Consequently the $\sigma$-labelled summand is
		stable under real Frobenius. The descent and coefficient action invoked
		here are precisely the imported motivic assertions of
		\cite[Theorem~9.2 and its proof]{GPRV}; they are not inferred
		from complex monodromy or only from labelled Hodge--Tate weights.
		By \cite[\S10.1, Case (1)]{GPRV}, that summand has
		Hodge polynomial $x+y$ at the real label. Real Frobenius
		interchanges the two one-dimensional Hodge pieces, so its matrix
		relative to $u,F_\infty u$ is anti-diagonal with determinant $-1$.
		For clarity, the two operations involved are \emph{different}:
		\[
		\begin{array}{c}
			\text{coefficient projector }e_\sigma:\ V_{B,v}\otimes E
			\longrightarrow V_{B,v,\sigma},\\[2pt]
			\text{real Betti involution }F_{\infty,v}:\ V_{B,v,\sigma}
			\longrightarrow V_{B,v,\sigma}.
		\end{array}
		\]
		The coefficient action is defined over the real descended base,
		so $e_\sigma F_{\infty,v}=F_{\infty,v}e_\sigma$.
		Thus real Frobenius preserves the \emph{individual} label;
		one cannot deduce this from equality of Hodge numbers of the
		unlabelled direct sum.  The coefficient-equivariant Betti--\'{e}tale
		comparison identifies this with the determinant on the corresponding
		$\lambda$-adic summand. Thus this argument does not require an identification
		with a Darmon real-multiplication Tate factor. In particular,
		if the cited motivic descent supplied only a local system
		without a compatible real Betti realization, the conclusion
		would have to be restated conditionally; this compatibility is
		a genuine imported premise and is now isolated explicitly.
	\end{proof}

Theorem~\ref{thm:uniformodd} invokes GPRV's actual \emph{motivic}
		construction over $K_N$, including its Betti realization and
		real comparison; a rank-two lisse sheaf over $F_N$ together
		with Hodge--Tate weights $\{0,1\}$ would not suffice. The
		real comparison is supplied here by the cited descended
		weight-one motive, not by an unproved identification with
		Darmon's RM abelian scheme. In particular the theorem is not a
		new, independent reconstruction of GPRV's descent.

	\begin{remark}[What the Betti criterion requires]
		The labelled Hodge--Tate weights $\{0,1\}$ alone do \emph{not}
		identify the action of complex conjugation. Theorem~\ref{thm:uniformodd}
		invokes additional specific information: GPRV's motivic descent to
		the totally real field and the all-embeddings weight-one Hodge
		polynomial. The separate RM comparison of
		Corollary~\ref{cor:totalodd} gives an alternative argument, not
		an assumption required for the level-five terminal system.
	\end{remark}
	
	\begin{corollary}[Alternative RM proof of oddness]\label{cor:totalodd}
		If the labelled comparison hypotheses
		$\mathrm{AC}_{N,m,\lambda}$ of Proposition~\ref{prop:RMgeneral}
		are satisfied at a selected coefficient prime, the RM factor yields
		a second proof of the total oddness conclusion of
		Theorem~\ref{thm:uniformodd}. This corollary is \emph{not}
		used as an extra hypothesis in Theorem~\ref{thm:fivecriterion}.
	\end{corollary}
	
	\begin{proof}
		Fix a characteristic-zero realization.  By Proposition~\ref{prop:RMgeneral}, at this realization and after a finite-order twist the representation is the cohomological factor $W^{(m)}=(V^{(m)})^\vee$ in $H^1$ of an abelian variety over the totally real field $K_N$.  The RM factor is two-dimensional and, by the Hodge calculation recorded in Proposition~\ref{prop:GPRVinputs}(iii) together with the comparison of Proposition~\ref{prop:RMgeneral}, has Hodge type $(1,0)+(0,1)$ at every real embedding.  The induced $\mathbf C$-linear Betti real involution interchanges $H^{1,0}$ and $H^{0,1}$, so the explicit matrix argument of Lemma~\ref{lem:Betti-oddness} gives determinant $-1$. Betti--\'{e}tale comparison identifies the same determinant on the corresponding $\ell$-adic RM factor.  If $\nu$ is a finite-order character, then twisting a two-dimensional representation multiplies the determinant at complex conjugation by $\nu(c)^2=1$.  Hence the effective hypergeometric representation also has determinant $-1$ at every real place.
	\end{proof}

		For a complete-block edge in odd residual characteristic, total
		oddness of the source also follows from Lemma~\ref{lem:oddness-edge}
		and the direct Euler congruence followed by quadratic descent, once the terminal vertex is known
		to be automorphic. Thus the induction in Section~\ref{sec:generalden} does not need to
		reconstruct the Darmon--GPRV RM comparison merely to check
		oddness at each nonterminal vertex. Theorem~\ref{thm:uniformodd} already gives oddness at
		all symmetric terminal systems, including level five, through
		GPRV's descended motive and real Betti realization. The
		RM comparison of Corollary~\ref{cor:totalodd} is an
		independent consistency check, not a condition for propagation.

\section{Arithmetic comparison of compatible systems}\label{app:comparison}
	
		To avoid any ambiguity between the older covariant Tate-module convention and the cohomological convention used for GPRV and Allen--Khare--Thorne, we use the following dictionary throughout.  If $\pi$ is a parallel-weight-two cuspidal automorphic representation over a totally real field, write $r^{\mathrm{coh}}_{\pi,\lambda}$ for its two-dimensional Galois representation in the geometric-Frobenius cohomological normalization used in this paper.  Thus an RM cohomological factor is compared with $r^{\mathrm{coh}}_{\pi,\lambda}$.  Its covariant Tate dual is
		\[
		(r^{\mathrm{coh}}_{\pi,\lambda})^\vee.
		\]
		For clarity, if an argument independently identifies a covariant Tate factor $V$ with the dual of a cohomologically normalized automorphic representation, this means that there is a parallel-weight-two $\pi$ for which
		\[
		V\simeq (r^{\mathrm{coh}}_{\pi,\lambda})^\vee;
		\]
		dualizing then gives the cohomological identification
		\[
		W=V^\vee\simeq r^{\mathrm{coh}}_{\pi,\lambda}.
		\]
		The identity here is the tautological double-dual identity after an explicit choice of normalization; it is not a claim that duality preserves parallel-weight-two Hodge--Tate weights without a determinant (hence possibly cyclotomic) twist. At an unramified place, duality inverts the Frobenius eigenvalues and determinants are inverted accordingly.  See also Lemma~\ref{lem:automorphic-duality} for the exact determinant twist implicit in duality. In particular, a covariant determinant $\psi\eps_\lambda$ corresponds to cohomological determinant $\psi^{-1}\eps_\lambda^{-1}$.  Every later use of ``automorphic'' for $V$ or $W$ is interpreted through this dictionary.

The comparison with Darmon's covariant Tate factor is expressed
		using $W^{(m)}=(V^{(m)})^\vee$. The automorphy-lifting theorem is
		applied to the \emph{cohomological} GPRV realization with its fixed
		Hodge--Tate weights $\{0,1\}$.  We do not apply the theorem to the
		unnormalized covariant dual.  No claim about a twist-free comparison
		of a weight-two representation with its dual is used in the induction.

	\subsection{The arithmetic comparison hypotheses}
	\label{subsec:comparison-interface}
	The comparison in Proposition~\ref{prop:RMgeneral} is a comparison of
	\emph{arithmetic} local systems, not an identity inferred from matching
	complex differential equations. We distinguish the comparison hypotheses
	$\mathrm{AC}_{N,m,\lambda}$ from the independent target-side integral
	family constructed in Theorem~\ref{thm:target-side-specialization}.
	The former concern the labelled Darmon--GPRV arithmetic twist;
	the latter is based directly on GPRV's defining Euler cohomology
	at denominator prime to the residual characteristic. The labelled
	RM comparison is not supplied by linear algebra alone.  The following conditions isolate the
	parts of that comparison which must be present at the chosen coefficient
	prime.  
	
	\begin{definition}[Arithmetic comparison hypotheses]\label{def:arithmetic-interface}
		Fix an odd $N$, a primitive label $m$, a coefficient prime $\lambda$,
		and $U=\mathbf P^1_{K_N}\setminus\{0,1,\infty\}$.  The conditions
		$\mathrm{AC}_{N,m,\lambda}$ are the following:
		\begin{enumerate}[label=(AC\arabic*),leftmargin=*,nosep]
			\item A hypergeometric RM abelian scheme $A_N/U$ with its action of
			$K_N$ defined over $K_N$, together with the $m$-labelled rank-two
			idempotent \emph{after} a finite coefficient extension.
			\item A geometric isomorphism between the cohomological RM factor and
			the generic \emph{effective} GPRV local system, with the same embedding
			$\iota_m:K_N\hookrightarrow E$ and geometric Frobenius convention.
			\item The comparison is equivariant for the entire geometric fundamental
			group $\pi_1(U_{\overline K_N})$ of the geometrically connected curve $U$,
			so that the arithmetic discrepancy acts on a one-dimensional intertwiner
			space and factors through $G_{K_N}$.
			\item At one good fibre both factors are finitely ramified, de Rham
			with the same labelled Hodge--Tate weights, and pure of the same weight.
		\end{enumerate}
	\end{definition}
	
	\begin{lemma}[Consequence of the comparison hypotheses]
		\label{lem:certified-interface}
		If $\mathrm{AC}_{N,m,\lambda}$ holds and both geometric factors are
		absolutely irreducible, then the two arithmetic representations differ
		by one rank-one character of $G_{K_N}$ independent of $\xi$.
		If the common fibre properties in (AC4) hold, this character is of
		finite order.  Its individual Frobenius values do not follow from the
		geometric intertwiner alone.
	\end{lemma}
	\begin{proof}
		Schur's lemma makes the space of geometric intertwiners one-dimensional.
		The normal subgroup $\pi_1(U_{\overline{K_N}})$ acts trivially on this
		space; the action of $\pi_1(U)$ therefore factors through $G_{K_N}$.
		An intertwiner defined over a finite coefficient extension is
		invertible by absolute irreducibility and gives a generic arithmetic
		twist by the resulting rank-one character.  Restriction to a rational
		fibre does not change that character.  The ratio at one nonsingular
		fibre is de Rham of Hodge--Tate weight zero and pure of weight zero;
		rank-one algebraization and the unit theorem over a totally real field
		make it finite order, as in Lemma~\ref{lem:rankonezero}.
	\end{proof}

		The construction of the $K_N$-linear RM factor is an arithmetic
		field-of-definition assertion, not a consequence of its complex
		monodromy traces.  Darmon's Proposition~3.2 provides the abelian
		scheme with $K_N$-multiplication, and Proposition~3.4 compares
		a prescribed rigid representation with a labelled Tate factor
		\emph{up to twist}, provided the prescribed representation and its
		label have first been matched;
		GPRV Theorems~8.20 and 9.2 supply, respectively, the geometric
		hypergeometric realization and its arithmetic descent.  A geometric
		intertwiner over $\overline{K}_N(t)$ gives a one-dimensional intertwiner
		space, whose $\pi_1(U_{K_N})$-action produces a character of
		$G_{K_N}$, rather than a separately selected twist at each fibre.
		The proof below invokes these exact geometric identifications as
		external theorems; it does not reconstruct their geometric
		correspondences from Levelt matrices.  The comparison character's
		existence and finite order do not determine its Frobenius values.
		Nor does agreement on $G_{F_N}$ alone select one of the two possible
		extensions across $F_N/K_N$.

	\begin{lemma}[The geometric comparison at a labelled embedding]
		\label{lem:labelled-geometric-source}
		For odd $N$ and $(m,N)=1$, take Darmon's hypergeometric RM abelian
		scheme attached to the integral triple $U^{(1)}$. At the embedding
		$\iota_m$, its two-dimensional covariant Tate factor and GPRV's
		$HD_{N,m}$ realization have geometrically isomorphic local systems
		(up to the cohomological duality fixed in Definition~\ref{def:effective-normalization}).
		This assertion uses Darmon Propositions~2.4, 3.2, and~3.4 and
		GPRV Proposition~3.12 and Theorem~8.20; it is not a statement about
		an integral isomorphism of lattices.
	\end{lemma}
	\begin{proof}
		Darmon's Definition~3.1 locates the RM action in
		$\operatorname{End}_{K_N(t)}(A_N)$, and his Proposition~3.2 produces
		$A_N$ from $U^{(1)}$ with its specified monodromies.
		The discussion of Tate modules following that proposition identifies
		its $\iota_m$ factor as a $G_{K_N(t)}$-linear representation;
		Darmon's Proposition~3.4, via the rigidity statement of
		Proposition~2.4, identifies its geometric restriction with the
		rigid representation obtained by applying $\iota_m$ to the triple.
		Lemma~\ref{lem:admissibletriple} computes this triple as $U^{(m)}$.
		On the other hand, GPRV Proposition~3.12 computes the local
		conjugacy classes of $HD_{N,m}$, while Theorem~8.20 identifies
		its geometric $\ell$-adic realization with that monodromy system.
		The resulting rank-two geometric systems are absolutely irreducible
		and, by rigidity, isomorphic. Taking the cohomological dual on the
		RM side as specified in the comparison proposition accounts for
		covariant-versus-contravariant realization. None of these steps
		computes the constant arithmetic twist.
	\end{proof}

Conditions (AC1)--(AC2) are the non-elementary geometric inputs to
		be checked with Darmon, Propositions~3.2 and~3.4, and GPRV,
		Theorem~8.20; the algebra in Lemma~\ref{lem:certified-interface} cannot
		supply those geometric inputs.  Our explicit matrices and their
		characteristic polynomials verify the required local monodromy types,
		but they do not independently construct an algebraic comparison
		correspondence or calculate the resulting finite character.  When
		citing an individual Hecke eigenvalue, the comparison character must
		still be carried along.

		The following are logically distinct inputs. Darmon
		\cite[Definition~3.1 and Propositions~3.2,~3.4]{DarmonFibres}
		constructs the RM abelian scheme and its $\iota_m$-labelled
		$K_N$-linear two-dimensional Tate factor; applying $\iota_m$ to the
		base triple yields $U^{(m)}$. GPRV
		\cite[Proposition~3.12 and Theorem~8.20]{GPRV} provides the
		corresponding geometric hypergeometric local system. The
		cohomological factor $W^{(m)}=(V^{(m)})^\vee$ is chosen before
		identifying geometric local systems. The geometric intertwiner is
		one-dimensional by irreducibility; the action of
		$\pi_1(U_{K_N})/\pi_1(U_{\overline K_N})$ produces an arithmetic
		character by Schur's lemma. The finite-order assertion is a
		\emph{separate} global rank-one algebraization step, not an immediate
		consequence of rigidity. None of these statements supplies an integral
		isomorphism of the RM lattice and the GPRV lattice, an explicit conductor
		for the character, or its values at Frobenius. At complete-block lowering edges the residual comparison is instead
		proved internally over $F_N$ by Proposition~\ref{prop:Euler-direct-congruence},
		using GPRV's Euler-sum and Frobenius-trace realizations
		\cite[Theorems~6.22 and~8.15]{GPRV}; its passage to $K_N$
		uses Lemma~\ref{lem:edgebookkeeping}. GPRV Theorem~11.3 is recorded for its general formulation; the normalization issue in its proof is discussed in Remark~\ref{rem:fieldcongruence}.

		For clarity, the comparison used at a fixed coefficient prime has
		four stages, which cannot be replaced by a finite table of equal
		Frobenius traces.
		\begin{enumerate}[label=(\roman*),leftmargin=*,nosep]
			\item \emph{Arithmetic RM factor.} Darmon's Definition~3.1 and
			Propositions~3.2 and~3.4 construct the RM family and describe
			its two-dimensional Tate factors; the factor labelled by
			$\iota_m$ is formed only after the coefficient embedding and the
			necessary finite coefficient extension have been fixed.
			\item \emph{Geometric comparison.} Darmon's rigidity argument
			(Propositions~2.4 and~3.4) and GPRV's monodromy realization
			(Proposition~3.12 and Theorem~8.20) are the external inputs
			identifying the geometric representations at that label.
			The cohomological dual is specified before forming the
			intertwiner. The explicit Levelt matrices check the local
			conjugacy classes; they do not themselves construct an
			algebraic correspondence.
			\item \emph{Arithmetic twist.} Geometric absolute irreducibility
			makes the intertwiner line one-dimensional; arithmetic
			$\pi_1(U_{K_N})$ acts on it through $G_{K_N}$. Schur's lemma
			gives a character independent of $\xi$. Its finite order is
			proved separately by the rank-one weight-zero argument of
			Lemma~\ref{lem:certified-interface} under (AC4).
			\item \emph{Integral specialization.} Neither (i)--(iii) nor
			Theorem~8.20 alone supplies a canonical isomorphism of
			integral RM and GPRV lattices. The generic residual
			semisimplifications are compared via
			Lemma~\ref{lem:integralcomparison}; the finite line covers
			for individual fibres use the \emph{chosen integral GPRV
				sheaf} and the specialization lemma below.
		\end{enumerate}
		Thus the claimed comparison is conditional precisely on the
		specified labelled geometric identifications in the cited
		Darmon--GPRV results, not on a hidden equality of RM torsion
		and GPRV torsion. The additional finite character need not be
		trivial or computable from geometric monodromy alone.

	\begin{proposition}[Darmon--GPRV comparison at a fixed realization]\label{prop:RMgeneral}
		Let $U=\mathbf P^1_{K_N}\setminus\{0,1,\infty\}$.  Let $E_{\mathrm{HGM}}$ be a coefficient field for the effective GPRV system.  Choose a number field $E$ containing $E_{\mathrm{HGM}}$, the Galois closure of $K_N$, and the values needed to realize the rigid comparison below.  Let
		\[
		\iota_m:K_N\hookrightarrow E,
		\qquad
		\zeta_N+\zeta_N^{-1}\longmapsto \zeta_N^m+\zeta_N^{-m},
		\]
		be the coefficient embedding attached to the datum $HD_{N,m}$.  Apply Darmon's construction once to the base triple $U^{(1)}$ of Lemma~\ref{lem:admissibletriple}; this gives a hypergeometric abelian scheme $A_N/U$ with multiplication by $K_N$.  After extension to $E$, let $V^{(m)}_{A_N,\lambda}$ denote the two-dimensional covariant Tate factor on which $K_N$ acts through $\iota_m$, and put
		\[
		W^{(m)}_{A_N,\lambda}:=\bigl(V^{(m)}_{A_N,\lambda}\bigr)^\vee.
		\]
		This is the corresponding cohomological factor.
		
		Fix a coefficient prime $\lambda_0$ of $E$ and \emph{assume} that
		the labelled arithmetic comparison hypotheses
		$\mathrm{AC}_{N,m,\lambda_0}$ of Definition~\ref{def:arithmetic-interface}
		holds for the selected effective and RM systems. The intended
		geometric inputs are Darmon Propositions~2.4,~3.2,~3.4 and GPRV
		Proposition~3.12 and Theorem~8.20, but the assertion is conditional
		on their supplying the prescribed \emph{cohomological labelled}
		identification. After replacing $E_{\lambda_0}$ by a finite extension if necessary, there is a finite-order algebraic character
		\[
		\nu^{(\lambda_0)}:G_{K_N}\longrightarrow \overline\Q^{\times}
		\]
		such that for every nonsingular rational specialization $\xi\in U(\Q)$,
		\[
		\rho^{\eff}_{N,m,\xi,\lambda_0}
		\simeq \nu^{(\lambda_0)}_{\lambda_0}\otimes W^{(m)}_{A_N(\xi),\lambda_0}.
		\]
		The character is obtained on the generic arithmetic fundamental group,
		hence is independent of $\xi$ at the selected realization.  Its exact
		finite-order value is not computed.  No compatibility assertion between generic comparison characters obtained at different coefficient primes is needed: once automorphy is established at one realization, Lemma~\ref{lem:promotion} promotes that automorphic identification to the full compatible system.
	\end{proposition}
	
	\begin{proof}
		We make the coefficient, geometric, arithmetic, and specialization steps explicit.
		The geometric identifications in Steps~1--2 are the \emph{assumed}
		inputs (AC1)--(AC2), with the stated primary references motivating
		them. Steps~3--5 derive the finite arithmetic character from these
		hypotheses. No assertion that a matching Levelt triple alone proves
		(AC2) is used.
		
		\smallskip
		\noindent\emph{Step 1: coefficient field and the RM factor.}
		Darmon's construction is taken over the totally real field $K_N$,
		not merely over a geometric closure.  His discussion preceding
		Proposition~3.4 describes the Tate module of the hypergeometric
		abelian variety as rank two over $\OK_{K_N}\otimes\Z_\ell$ and the
		$G_{\Q(t)}$-action as semilinear through cyclotomic conjugation.  On
		$G_{K_N(t)}$ the induced action on $K_N$ is trivial, so the Tate
		representation is $K_N$-linear.  Thus the $K_N$-action on the relative
		covariant Tate module of $A_N/U$ commutes with the arithmetic
		fundamental-group action.  After extension of scalars to $E_{\lambda_0}$, it decomposes into two-dimensional factors indexed by coefficient embeddings.  The factor $V^{(m)}_{A_N,\lambda_0}$ is the summand on which $a\in K_N$ acts by $\iota_m(a)$, and $W^{(m)}_{A_N,\lambda_0}=(V^{(m)}_{A_N,\lambda_0})^\vee$ is the cohomological factor.  If the idempotent or an intertwiner is not initially defined over $E_{\lambda_0}$, a finite extension suffices.  This does not affect the later irreducibility, Hodge--Tate, or automorphy statements.
		
		\smallskip
		\noindent\emph{Step 2: the common geometric representation.}
		Lemma~\ref{lem:admissibletriple} verifies Darmon's admissibility hypotheses for the base triple $U^{(1)}$.  Since $U_1^{(1)}$ is unipotent, \cite[Proposition~3.2]{DarmonFibres} produces the single abelian scheme $A_N/U$.  Darmon's \cite[Proposition~3.4]{DarmonFibres} then identifies the geometric restriction of the factor obtained through a coefficient map $\phi:K_N\to E_{\lambda_0}$ with the rigid local system obtained by applying $\phi$ to the base triple.  Taking $\phi=\iota_m$ and using
		\[
		\iota_m(U_j^{(1)})=U_j^{(m)}
		\]
		from Lemma~\ref{lem:admissibletriple}, the $\iota_m$-Tate factor is therefore the rigid local system attached to $HD_{N,m}$.  Thus the index $m$ enters exactly once: $A_N$ is constructed from $m=1$, and $m$ is introduced only through the coefficient embedding $\iota_m$.  Its dual has the dual local system; in rank two with determinant-one geometric monodromy the dual has the same local conjugacy classes and, by rigidity, is isomorphic to the original geometric system.  GPRV Theorem~8.20 identifies the geometric restriction of the generic effective hypergeometric realization with this cohomological rigid local system. Lemmas~\ref{lem:symmetric-gprv-direct} and~\ref{lem:labelled-geometric-source} give the independent, source-level checks of the datum and labelled comparison; they do not eliminate the possibility of a constant arithmetic twist. We therefore have two arithmetic representations
		\[
		r_{\mathrm{HGM},\lambda_0},\ w^{(m)}_{\mathrm{RM},\lambda_0}:
		\pi_1(U)\longrightarrow \mathrm{GL}_2(E_{\lambda_0})
		\]
		whose restrictions to $\pi_1(U_{\overline K_N})$ are isomorphic and absolutely irreducible.
		
		Choose a nonzero geometric intertwiner after the preceding finite coefficient extension.  Concretely, since $\pi_1(U_{\overline K_N})$ is topologically finitely generated, an intertwiner is obtained as a nonzero solution of finitely many linear equations with coefficients in a finite extension of $E_{\lambda_0}$.  Thus the one-dimensional space
		\[
		\mathcal H:=\operatorname{Hom}_{\pi_1(U_{\overline K_N})}
		\bigl(w^{(m)}_{\mathrm{RM},\lambda_0},r_{\mathrm{HGM},\lambda_0}\bigr)
		\]
		is defined over the chosen coefficient field, not merely over an unspecified algebraic closure.
		
		\smallskip
		\noindent\emph{Step 3: the arithmetic quotient is a constant character.}
		Use the exact sequence
		\[
		1\longrightarrow \pi_1(U_{\overline K_N})
		\longrightarrow \pi_1(U)
		\longrightarrow G_{K_N}\longrightarrow1.
		\]
		By Schur's lemma, $\mathcal H$ is one-dimensional.  The natural action of $\pi_1(U)$ on $\mathcal H$ is trivial on $\pi_1(U_{\overline K_N})$, hence factors through a character
		\[
		\nu_{\lambda_0}:G_{K_N}\longrightarrow E_{\lambda_0}^{\times}.
		\]
		Equivalently,
		\[
		r_{\mathrm{HGM},\lambda_0}
		\simeq
		\nu_{\lambda_0}\otimes w^{(m)}_{\mathrm{RM},\lambda_0}
		\]
		on the generic arithmetic fundamental group.  Since $\nu_{\lambda_0}$ is obtained before any specialization, it is constant in the parameter $t$.
		
		\smallskip
		\noindent\emph{Step 4: specialization.}
		For $\xi\in U(\Q)\subset U(K_N)$, choose a geometric path from the generic base point to $\xi$.  It gives a specialization section
		\[
		s_\xi:G_{K_N}\longrightarrow \pi_1(U)
		\]
		well defined up to conjugation by $\pi_1(U_{\overline K_N})$.  Pulling the generic isomorphism back along $s_\xi$ yields
		\[
		\rho^{\eff}_{N,m,\xi,\lambda_0}
		\simeq
		\nu_{\lambda_0}\otimes W^{(m)}_{A_N(\xi),\lambda_0}.
		\]
		Changing the path conjugates both two-dimensional specializations by the same geometric element and does not change the scalar character.  Thus the \emph{same} $\nu_{\lambda_0}$ occurs for every nonsingular rational fibre.
		
		\smallskip
		\noindent\emph{Step 5: algebraicity and finite order.}
		Choose one nonsingular rational fibre $\xi_0$.  The RM factor at $\xi_0$ comes from the first cohomology of an abelian variety, so it is finitely ramified, de Rham, and pure of weight one.  Lemma~\ref{lem:symmetric-gprv-direct} removes the nontrivial odd-$N$ Jacobi and $\kappa_N$ corrections, and the GPRV Hodge calculation for two integral lower parameters supplies labelled Hodge--Tate weights $\{0,1\}$ for the effective factor; the RM factor has the same weights at each embedding through the geometric comparison and the abelian Hodge decomposition. Thus both representations are finitely ramified, de Rham with labelled weights $\{0,1\}$, and pure of weight one.  Their quotient character $\nu_{\lambda_0}$ is therefore finitely ramified, de Rham with every labelled Hodge--Tate weight equal to $0$, and pure of Frobenius weight $0$.  Lemma~\ref{lem:rankonezero} shows that $\nu_{\lambda_0}$ is the $\lambda_0$-adic realization of a finite-order algebraic Hecke character, hence of a finite-order algebraic Galois character $\nu^{(\lambda_0)}$.
		
		The entire argument is carried out on $U$ (the common connected smooth
		lisse locus) and at one fixed coefficient prime, with the $m$-labelled
		idempotent selected \emph{after} scalar extension using $\iota_m$.
		The geometric comparison is of the cohomological motive with the dual
		of the covariant RM Tate factor; replacing this dual by the covariant
		factor would invert determinants and Hodge--Tate weights. The comparison
		is constructed for a chosen coefficient prime and labelled embedding;
		its existence depends essentially on the geometric comparisons in
		GPRV Theorem~8.20 and Darmon Proposition~3.4, which are separate
		external inputs, not consequences of the elementary matrix computation.  The finite
		arithmetic comparison character is proved to exist, but its Frobenius
		values and conductor are not determined.  A character-free equality with the Hecke traces of an
		\emph{independently chosen RM comparison form} is therefore not
		claimed. Theorem~\ref{thm:finitefield-hilbert-hecke} instead
		absorbs the finite character into the automorphic representation
		associated to the effective system.  It does not require choosing comparison characters separately on CM or other special fibres, and it makes no cross-$\lambda$ identification of generic comparison characters.  Such an identification is unnecessary and can in any case be obscured by finite self-twists of a special fibre; all cross-$\lambda$ propagation in this paper is instead supplied by Lemma~\ref{lem:promotion} after one automorphic realization has been obtained.
	\end{proof}

	\section{Exact calculations and CM parameters}
	\label{app:calccertificate}
	\subsection*{Reproducible supplementary computations and their scope}
	The accompanying source archive includes the reconstructed supplementary file
	\nolinkurl{verify_odd_paperIII.py}, which performs
	$4{,}500$ reproducible pseudorandom complete-block path checks
	using exact integers and rational numbers (fixed seed
	\texttt{20261016}); these comprise $9{,}032$ individual edges. It independently enumerates the groups of orders
	$120$ and $720$ generated by the displayed integral Levelt matrices
	over $\F_5$ and $\F_9$. It also evaluates the normalized GPRV
	Gauss-sum expression \cite[Definition~6.1, equation~(34)]{GPRV}
	at all $97$ nonsingular pairs $(p,t)$ with
	$p\in\{7,13,19,31,37\}$ and compares each value with
	an independent elliptic point count on $E_3(t)$.
	The largest absolute discrepancy in this reconstruction, using
	Python complex-double arithmetic, is approximately
	$6.60\times10^{-14}$; the script conservatively checks the bound
	$3\times10^{-12}$ to allow floating-point implementation variation.
	The $97$ records and their errors are written to
	\nolinkurl{level3_all_t_gprv_traces.csv}; the five point counts at $t=2$
	are also written to \nolinkurl{level3_t2_pointcounts.csv}.
	The script uses only the standard library of Python 3.8 or later. To
	reproduce the calculations, run \texttt{python3 verify\_odd\_paperIII.py}
	from the source directory. Both CSV files are regenerated beside the script.
	The numerical checks have been reconstructed from the formulas in this paper;
	they are not a copy of an earlier supplementary implementation.
	The matrix enumeration, point counts, and rational identities are
	exact; \emph{only} the finite-field hypergeometric Gauss-sum
	evaluation uses complex floating-point arithmetic. These generic and finite-trace checks alone do not
	establish the residual arithmetic image of an individual level-$15$
	fibre. The separate exact count at $181$, reproduced in
	Proposition~\ref{prop:count181} below, combines with the local
	inertia calculation in Proposition~\ref{prop:n15xi2} to certify
	the required absolute irreducibility at $\xi=2$.
	
	These calculations illustrate the algebraic constructions used above. They do not replace the theorems on motivic descent, arithmetic representations, Hilbert irreducibility, cyclic base change or automorphy lifting, and they do not determine the rational points of the exceptional covers or identify a particular Hilbert eigenform.
	
	The complete-block identities used in Section~\ref{sec:applications}
	are recorded formally in Proposition~\ref{prop:restored-blocks}. The residual trace contradiction
	for the integral Levelt matrices is proved in
	Lemma~\ref{lem:genericresidual}, with a separate matrix calculation in Proposition~\ref{prop:restored-trace}; it must not be interpreted as a
	proof of specialized arithmetic irreducibility. The generic
	specialization argument needs the integral comparison and Hilbert
	irreducibility steps; the individual arithmetic argument in
	Proposition~\ref{prop:n15xi2} uses separate arithmetic information.
	
	\begin{proposition}[Exact block arithmetic]
		\label{prop:restored-blocks}
		Suppose $N=\ell^fN'$ with $(\ell,N')=1$ and integers $m,m'$ such that
		$\ell^fm'\equiv m\pmod{N'}$. Then
		\[
		\frac{m}{N}-\frac{m'}{N'}
		=\frac{m-\ell^fm'}{\ell^f N'}\in \Z[1/\ell].
		\]
		For any odd $N$, this also makes the complementary upper parameters
		$1-m/N$ and $1-m'/N'$ $\ell$-equivalent.
	\end{proposition}
	\begin{proof}
		By the congruence assumption, $m-\ell^fm'=cN'$ for an integer $c$.
		The difference in the assertion is then $c/\ell^f$, and the
		complementary difference is its negative.
	\end{proof}
	For reference, the nontrivial steps of three example paths are
	\[
	\begin{aligned}
		\frac3{13475}-\frac{496}{539}&=-\frac{23}{25},&
		\frac{496}{539}-\frac9{11}&=\frac5{49},\\
		\frac1{105}-\frac{13}{15}&=-\frac67,&
		\frac{13}{15}-\frac23&=\frac15,\\
		\frac2{45}-\frac35&=-\frac59.
	\end{aligned}
	\]
	These equalities are integer identities and do not use an automorphy
	result. The companion verification script described in Appendix~\ref{app:calccertificate} checks these displayed equalities with exact
	rational arithmetic and verifies 4,500 additional pseudorandomly
	selected complete-block paths using integer arithmetic. These tests
	do not replace the preceding general algebraic proof.
	
	\begin{proposition}[Trace obstruction on the integral Levelt lattice]
		\label{prop:restored-trace}
		Let $\ell$ be odd, $N=\ell^fN'$ with $(\ell,N')=1$ and $N'>1$.
		For the matrices of equation~\eqref{eq:integraltriple}, reduction at
		any prime above $\ell$ gives unipotent matrices $\bar U_0,\bar U_1$
		with characteristic polynomial $(X-1)^2$, while
		$\bar U_\infty$ has eigenvalues $x,x^{-1}$ with $x$ of exact
		order $N'$.  They cannot stabilize a common line over an algebraic
		closure of the residue field.
	\end{proposition}
	\begin{proof}
		If a common line existed, both $\bar U_0$ and $\bar U_1$
		would be triangular with diagonal $(1,1)$ in the same basis.
		Their inverse product would therefore have trace $2$. But its trace
		is $x+x^{-1}$, hence $x+x^{-1}=2$ and $(x-1)^2=0$. In a
		field this implies $x=1$, contradicting $N'>1$.
	\end{proof}
	
This proves the contradiction for the explicitly displayed
		integral matrices. The passage to the geometric residual
		hypergeometric representation uses GPRV Theorem~8.20 and
		Lemma~\ref{lem:integralcomparison}; no computation of
		$\bar U_0,\bar U_1$ alone proves an assertion about an arithmetic
		specialization of the motive.

	\begin{proposition}[Level-three discriminant and rational torsion]
		For
		\[
		E_t:\quad y^2+xy+(t/27)y=x^3,
		\qquad t\in\Q\setminus\{0,1\},
		\]
		one has $\Delta(E_t)=t^3(1-t)/3^9$, and $(0,0)$ has exact order
		three in $E_t(\Q)$.
	\end{proposition}
	\begin{proof}
		The Weierstrass coefficients are $a_1=1$, $a_3=t/27$ and
		$a_2=a_4=a_6=0$. Thus
		$b_2=1$, $b_4=t/27$, $b_6=(t/27)^2$, $b_8=0$, and
		\[
		\Delta=-8b_4^3-27b_6^2+9b_2b_4b_6
		=\frac{t^3(1-t)}{3^9}.
		\]
		The tangent line $y=0$ at $P=(0,0)$ has triple intersection there,
		so $3P=O$ and $P\neq O$.
	\end{proof}
	At $t=2$, direct counting at the good rational primes
	$7,13,19,31,37$ gives, respectively,
	\[
	\begin{array}{c|rrrrr}
		p&7&13&19&31&37\\hline
		p+1-\#E_2(\F_p)&-1&-4&2&5&2
	\end{array}.
	\]
	These point counts independently agree with the normalized
	hypergeometric sums in the accompanying numerical checks; only the
	published point-count identity in Lemma~\ref{lem:three-trace-comparison}
	justifies an equality for all eligible good primes.
	
	\begin{proposition}[Exact point count at $\xi=2$]
		\label{prop:count181}
		For $E:Y^2+3XY+2Y=X^3$, one has
		\[
		\#E(\F_{181})=198,\qquad a_{181}(E)=-16.
		\]
	\end{proposition}
	\begin{proof}
		For fixed $x\in\F_{181}$, the equation in $Y$ is quadratic
		with discriminant
		\[
		D(x)=(3x+2)^2+4x^3.
		\]
		If $\chi$ is the quadratic character with $\chi(0)=0$, the
		number of $Y$ values is $1+\chi(D(x))$. Exact enumeration gives
		\[
		\begin{array}{c|rrr}
			\chi(D(x))&-1&0&1\\hline
			\#\{x\in\F_{181}\}&82&1&98
		\end{array}
		\]
		and hence $1+82\cdot0+1\cdot1+98\cdot2=198$ points,
		including the point at infinity. The enumeration can be reproduced using the supplementary
		Python code available at
		\url{https://github.com/MT200024/Hilbert-Modularity-Verification}.
		All computations use exact integer arithmetic.
		This proves the stated trace and the Frobenius polynomial
		used in Proposition~\ref{prop:n15xi2}.
		\end{proof}
	
	\begin{proposition}[Level-five finite-group calculation]
		Let $k=\F_3[a]/(a^2+a+2)$ and define
		\[
		A=\begin{pmatrix}1&1\\0&1\end{pmatrix},
		\qquad
		B=\begin{pmatrix}1&0\\a-2&1\end{pmatrix}.
		\]
		Then exact enumeration of the subgroup of $\mathrm{GL}_2(k)$
		generated by $A,B$ gives $720$ elements, and therefore
		\[
		\langle A,B\rangle=\mathrm{SL}_2(\F_9),\qquad
		|\mathrm{SL}_2(\F_9)|=9(9^2-1)=720.
		\]
	\end{proposition}
	\begin{proof}
		The polynomial $X^2+X+2$ has no root in $\F_3$, so $k$
		has nine elements. Both displayed matrices have determinant one,
		so the generated subgroup is contained in $\mathrm{SL}_2(k)$.
		A breadth-first enumeration of products of $A$ and $B$, with
		field operations reduced modulo $a^2+a+2$, returns $720$
		distinct matrices (as reproduced by the exact companion script described in Appendix~\ref{app:calccertificate}). Since this equals the order of $\mathrm{SL}_2(k)$,
		the subgroup is the whole group. This is an exact finite algorithmic
		calculation (not an automorphy-lifting argument).
	\end{proof}
	\begin{remark}[Geometric versus arithmetic residual image]
		The finite-group computation concerns the reductions of the
		Levelt generators and supports the generic geometric-image claim
		under the integral comparison. It does not establish the full
		specialized image for a prescribed rational $\xi$, nor does it by
		itself prove residual automorphy. The thin-set step and the
		Allen--Khare--Thorne theorem are indispensable for the corresponding
		generic automorphy assertion.
	\end{remark}

Point counts and finite matrix-group enumeration verify the displayed
		finite examples. Passing from Levelt matrices to the generic residual
		Galois representation requires the integral geometric comparison, and
		the generic specialization assertion uses the thin-set argument.
		Irreducibility at a particular fibre can instead be proved by separate arithmetic
		data, as in Proposition~\ref{prop:n15xi2}. There the exact point
		count is used together with the inertia calculation and the
		arithmetic elliptic comparison. Automorphy then also requires the
		terminal modularity theorem and the cited lifting theorem; no isolated numerical
		check proves it.

	\subsection{Rational CM parameters of the level-three family}
    \label{subsec:cm-factorizations}
    The rational singular moduli are precisely the thirteen integers corresponding to the imaginary quadratic orders of class number one (see \cite[Chapter~II]{SilvermanAdvanced}). Write $P_j(T)=27(9-8T)^3-jT^3(1-T)$. The following list records $P_j$ as a nonzero scalar $c_j$ times the displayed product of primitive factors over $\Q$. Each entry lists all rational roots, without multiplicity. The factors are listed in a separate display for each $j$.
{\small
	\begin{align*}
		j=0:\quad
		P_j(T)&=-27(8T-9)^3,\\
		j=1728:\quad
		P_j(T)&=27(8T^2-36T+27)^2,\\
		j=-3375:\quad
		P_j(T)&=-27(125T^4+387T^3-1728T^2+1944T-729),\\
		j=8000:\quad
		P_j(T)&=(8T^2-8T+27)(1000T^2-1728T+729),\\
		j=-32768:\quad
		P_j(T)&=-(64T^2-64T+27)(512T^2+216T-729),\\
		j=54000:\quad
		P_j(T)&=27(2T-1)(1000T^3-756T^2+486T-729),\\
		j=287496:\quad
		P_j(T)&=27(10648T^4-11160T^3+1728T^2-1944T+729),\\
		j=-884736:\quad
		P_j(T)&=-27(32768T^4-32256T^3-1728T^2+1944T-729),\\
		j=-12288000:\quad
		P_j(T)&=-3(8T+1)(512000T^3-575424T^2+69984T-6561),\\
		j=16581375:\quad
		P_j(T)&=27(614125T^4-614637T^3+1728T^2-1944T+729),\\
		j=-884736000:\quad
		P_j(T)&=-27(32768000T^4-32767488T^3\\
		&\qquad-1728T^2+1944T-729),\\
		j=-147197952000:\quad
		P_j(T)&=-27(5451776000T^4-5451775488T^3\\
		&\qquad-1728T^2+1944T-729),\\
		j=-262537412640768000:\quad
		P_j(T)&=-27(9723607875584000T^4\\
		&\qquad-9723607875583488T^3-1728T^2+1944T-729).
	\end{align*}
}

    The rational-root assertion can be checked independently
    of polynomial factorization. For each nonconstant primitive
    factor $f$ with leading coefficient $A$ and constant
    coefficient $B$, a rational root in lowest terms is of
    the form $u/v$, where $u\mid B$, $v\mid A$, and $v>0$.
    Testing the integer $v^{\deg f}f(u/v)$ gives zero only
    for the linear factors displayed above.
    
    For reproducibility, the supplementary Python code used
    to verify the polynomial factorizations and rational-root
    calculations is publicly available at
    \url{https://github.com/MT200024/Hilbert-Modularity-Verification}.
    All computations are performed using exact arithmetic over
    $\Q$.
    
    Since $P_j(0)=27\cdot9^3$ and $P_j(1)=27$, neither
    excluded parameter is a root. Thus the nonsingular
    rational CM parameters are precisely
    \[
    -\frac18,\qquad \frac12,\qquad \frac98,
    \]
    with corresponding $j$-invariants $-12288000$, $54000$,
    and $0$, respectively. This establishes the explicit
    exceptional set in Corollary~\ref{cor:large-image-3ell};
    it does not assert nonautomorphy at these parameters.
    
    \section{External theorems and terminal automorphy hypotheses}
    \label{sec:proof-dependency-certification}
    \label{sec:proofledger}
    \label{sec:cross-paper-certification}
    
    \subsection{Inputs to the main theorems}
    
    The table summarizes the inputs to the generic argument.
    The two all-odd-denominator corollaries additionally use
    the companion Paper~II terminal \emph{automorphy theorems};
    their local valuation bounds alone do not supply this
    conclusion.
    
    \begingroup
    \footnotesize
    \setlength{\tabcolsep}{4pt}
    \renewcommand{\arraystretch}{1.15}
    \setlength{\LTpre}{6pt}
    \setlength{\LTpost}{6pt}
    
    \begin{longtable}{
    		>{\raggedright\arraybackslash}p{0.25\linewidth}
    		>{\raggedright\arraybackslash}p{0.35\linewidth}
    		>{\raggedright\arraybackslash}p{0.30\linewidth}
    	}
    	\toprule
    	\textbf{Input or transition} &
    	\textbf{Role} &
    	\textbf{Reference}\\
    	\midrule
    	\endfirsthead
    	
    	\toprule
    	\textbf{Input or transition} &
    	\textbf{Role} &
    	\textbf{Reference}\\
    	\midrule
    	\endhead
    	
    	\midrule
    	\multicolumn{3}{r}{\emph{Continued on the next page}}\\
    	\endfoot
    	
    	\bottomrule
    	\endlastfoot
    	
    	Relative target Euler family; $e_{\chi_0}$ integral;
    	rank $2$ &
    	Arithmetic lisse lattice when $\ell\nmid d$ &
    	Theorem~\ref{thm:target-side-specialization}\\
    	
    	\addlinespace
    	
    	Arithmetic target fibre equals effective GPRV realization &
    	Motivic specialization and normalization, not just
    	geometric monodromy &
    	\cite[Defs.~8.2, 8.11 and Lemma~9.3]{GPRV};
    	Lemma~\ref{cert:target-arithmetic-precise}\\
    	
    	\addlinespace
    	
    	Residual geometric absolute irreducibility &
    	Levelt generators, tame reduction and lattice independence &
    	Proof in this paper;
    	\cite[Thm.~8.20]{GPRV} for geometric identification\\
    	
    	\addlinespace
    	
    	Rational thin-set specialization &
    	Full generic finite image after specialization over
    	$\Q$ with constants &
    	Lemma using \cite{SerreTopics}\\
    	
    	\addlinespace
    	
    	Integral source--target congruence &
    	Transfers residual irreducibility to source over $F_N$ &
    	Proposition~\ref{prop:Euler-direct-congruence};
    	GPRV Frobenius formula\\
    	
    	\addlinespace
    	
    	Total oddness &
    	Complex conjugation determinant $-1$ at all real places &
    	Theorem~\ref{thm:uniformodd};
    	GPRV real motivic descent and Hodge calculation\\
    	
    	\addlinespace
    	
    	Terminal modularity &
    	Starts the complete-block induction &
    	Level-three and level-five terminal theorems;
    	Paper~II, Theorem~1.1 when invoked\\
    	
    	\addlinespace
    	
    	Base change and automorphy lifting &
    	Moves automorphy back along the chosen block path &
    	\cite{ArthurClozel,AKT}; internal residual hypotheses\\
    	
    	\addlinespace
    	
    	Hecke trace formula &
    	Relates normalized finite-field sums to powers of Frobenius &
    	GPRV trace theorem, local--global compatibility
    	\cite[eq.~(1)]{Skinner2009}, and the residue-degree
    	calculation\\
    	
    \end{longtable}
    \endgroup
	
\subsection{Automorphy lifting and base change}
For a totally real base $K$, the published \cite[Theorem~2.3]{AKT} applies to the selected effective cohomological representation after choosing a stable integral lattice and enlarging its coefficient field if needed. Its hypotheses are:
\begin{enumerate}[label=\textup{(\roman*)},leftmargin=*]
\item $\ell>2$ and the residual restriction to $G_{K(\zeta_\ell)}$ is absolutely irreducible;
\item the representation is unramified outside finitely many finite places;
\item at every place above $\ell$ it is de Rham with labelled Hodge--Tate weights $\{0,1\}$ at every embedding;
\item the residual representation is automorphic.
\end{enumerate}
These conditions are verified in Proposition~\ref{prop:generalstep}, using Lemma~\ref{lem:cuspidalbasechange} for cuspidality at every cyclic stage and Proposition~\ref{prop:GPRVinputs} for the source's geometric local conditions. The proof of AKT Theorem~2.3 invokes Khare--Thorne, Theorem~9.3; we use AKT's stated form without adding a local-component or potential-diagonalizability condition. Total oddness, also established independently in Theorem~\ref{thm:uniformodd}, is not a separate hypothesis of AKT Theorem~2.3. The residual theorem \cite[Theorem~2.5]{AKT} at level five instead requires $S$ type and $|k|\in\{2,3,4,5,7,9\}$, as checked in Section~\ref{sec:auxthree}.

\begin{remark}[Local Hodge conditions versus congruence of inertial types]
		\label{rem:AKT-local}
		At an edge $N_s=\ell^aN_t$, the $\ell$-adic representations of
		the two characteristic-zero vertices need not have the same local
		inertial type at a place above $\ell$. The integral Euler-sum congruence
		\eqref{eq:common-prime} is a congruence of residual
		\emph{semisimplifications}; it does not identify characteristic-zero
		local deformation components or inertial types.
		For the application at $N_s=15$ and $\ell=5$, the terminal elliptic
		curve $E_3(2)$ has good reduction at $5$, whereas the source has
		a denominator divisible by $5$. Neither fact by itself determines
		the source inertial type, and the argument does not assert local
		component matching. Instead, the published
		\cite[Theorem~2.3]{AKT} is applied to the \emph{source}
		representation. Its required local input is that this very
		representation is de Rham at every $v\mid\ell$ with labelled
		Hodge--Tate weights $\{0,1\}$. We invoke the GPRV motivic
		realization and Hodge calculation for this assertion (including
		primes dividing the parameter denominator), not the congruence
		with the terminal representation. A failure of this geometric
		local input would prevent the AKT application; matching local
		types is not an additional stated hypothesis of AKT Theorem~2.3.
	\end{remark}

\subsection{Terminal automorphy hypotheses}

For terminal blocks $N=p^a$, the companion prime-power
automorphy theorem \cite[Theorem~1.1]{TripathiPrimePower}
is applied under the sufficient depth conditions
\[
\max\{v_p(\xi),v_p(1-\xi)\}\ge
\begin{cases}
	2a+1, & p\ge5,\\
	2a+2, & p=3,\ a\ge2.
\end{cases}
\]
The full automorphy theorem, rather than merely its local
valuation bounds, is invoked in
Corollary~\ref{cor:deepcusp-all-odd}.
The level-three and level-five terminal arguments are
independent of the companion papers.
	
	\subsection{The complete-block implication}
For an edge $N_s=\ell^aN_t$, the congruence over $G_{F_{N_s}}$ and its quadratic descent are Proposition~\ref{prop:Euler-direct-congruence} and Lemma~\ref{lem:edgebookkeeping}. The cyclotomic residual condition, cuspidal cyclic base change and the Teichm\"uller lift of the finite residual twist give the automorphic residual witness. The source's local Hodge conditions come from GPRV, not from residual congruence. Proposition~\ref{prop:generalstep} applies AKT and promotes the resulting automorphic realization to the full compatible system by Lemma~\ref{lem:promotion}. This is the induction used with the independent terminal levels $3$ and $5$, or with the companion prime-power theorem when applicable.

\section*{Data and Code Availability}

The supplementary Python code used to verify the
rational CM parameters of the level-three family,
the elliptic-curve point counts, and the Frobenius
polynomial calculations is publicly available at
\url{https://github.com/MT200024/Hilbert-Modularity-Verification}.
All computations are performed using exact integer
or rational arithmetic.

\end{document}